\documentclass{article}

\usepackage{PRIMEarxiv}

\usepackage[utf8]{inputenc}
\usepackage[T1]{fontenc}
\usepackage{xcolor}
\definecolor{darkgreen}{rgb}{0.0, 0.4, 0.0}
\definecolor{darkred}{rgb}{0.6, 0.0, 0.0}
\usepackage[colorlinks=true,linkcolor=darkgreen,citecolor=darkgreen,urlcolor=darkred]{hyperref}
\usepackage{url}
\usepackage{booktabs}
\usepackage{amsfonts}
\usepackage{nicefrac}
\usepackage{microtype}
\usepackage{graphicx}
\graphicspath{{media/},{figures/}}
\usepackage{amsmath}
\usepackage{amssymb}
\usepackage{mathtools}
\usepackage{libertine}
\usepackage{libertinust1math}
\usepackage{dsfont}
\usepackage{todonotes}
\usepackage{cite}
\newcommand{\new}[1]{#1}
\newcommand{\mb}[1]{\begin{mdframed}[style=mb]#1\end{mdframed}}   %

\usepackage{url}
\usepackage{xcolor}
\colorlet{RED}{red}
\usepackage{tikz}
\usetikzlibrary{calc}

\usepackage{amsthm}
\theoremstyle{plain}
\newtheorem{theorem}{Theorem}
\newtheorem{lemma}[theorem]{Lemma}
\newtheorem{corollary}[theorem]{Corollary}
\newtheorem{proposition}[theorem]{Proposition}

\newtheorem{definition}{Definition}
\newcounter{algocounter}

\theoremstyle{definition}

\newtheorem{remark}{Remark}

\NewDocumentCommand{\bs}{m}{\left[ #1 \right]}

\NewDocumentCommand{\R}{}{\mathbf{R}}

\NewDocumentCommand{\N}{}{\mathbf{N}}

\NewDocumentCommand{\ind}{}{\mathds{1}}

\NewDocumentCommand{\Prob}{}{\mathds{P}}
\NewDocumentCommand{\E}{}{\mathds{E}}

\NewDocumentCommand{\defeq}{}{\coloneq}

\NewDocumentCommand{\norm}{m}{\left\lVert #1 \right\rVert}

\NewDocumentCommand{\minimize}{}{\text{minimize }}

\NewDocumentCommand{\overall}{}{\text{over all }}

\let\olddisplayopen\[
\let\olddisplayclose\]

\RenewDocumentCommand{\[}{}{%
  \begin{equation}\begin{aligned}%
}
\RenewDocumentCommand{\]}{}{%
  \end{aligned}\end{equation}%
}

\NewDocumentCommand{\inner}{mm}{\langle #1, #2 \rangle}

\NewDocumentCommand{\filt}{m}{\Sigma_{#1}}

\NewDocumentCommand{\samplesize}{m}{\tau_{#1}}

\NewDocumentCommand{\optstep}{}{\eta^*}

\DeclareMathOperator{\Var}{Var}

\NewDocumentCommand{\oracleG}{}{\mathcal{G}}

\newcommand{\PL}{Polyak-\L{}ojasiewicz}

\usepackage{tikz}
\usepackage[framemethod=TikZ]{mdframed}
\newlength{\mbsep}
\newcommand{\mbserif}{\fill (-0.4pt,2.0pt) .. controls (-0.4pt,0.75pt) and (-0.7pt,0.5pt) .. (-1.6pt,0.34pt)
  -- (-2.0pt,0.12pt) -- (-2.0pt,-0.14pt) -- (-1.85pt,-0.185pt) -- (0pt,0pt) -- (3.05pt,-0.305pt) -- (3.2pt,-0.26pt)
  -- (3.2pt,0pt) -- (2.4pt,0.26pt) .. controls (0.9pt,0.5pt) and (0.4pt,0.75pt) .. (0.4pt,2.6pt) -- cycle;}
\newcommand{\mbstem}[2]{\fill ($#1+(-0.4pt,0)$) rectangle ($#2+(0.4pt,0)$);}
\newcommand{\mbtop}{\begin{scope}[shift={(O|-P)}, yscale=-1]\mbserif\end{scope}}
\newcommand{\mbbot}{\begin{scope}[shift={(O)}]\mbserif\end{scope}}
\mdfdefinestyle{mb}{hidealllines=true, leftmargin=-\mbsep, innerleftmargin=\mbsep, rightmargin=0pt, innerrightmargin=0pt,
  innertopmargin=2pt, innerbottommargin=2pt, skipabove=\topsep, skipbelow=\topsep, backgroundcolor=white,
  singleextra={\mbstem{(O)}{(O|-P)}\mbtop\mbbot},
  firstextra={\mbstem{(O)}{(O|-P)}\mbtop},
  middleextra={\mbstem{(O)}{(O|-P)}},
  secondextra={\mbstem{(O)}{(O|-P)}\mbbot}}
\newcommand{\mbcorner}{\fill (0.3pt,2.2pt) -- (0.3pt,2.15pt) .. controls (0.3pt,0.9pt) and (0.9pt,0.35pt) .. (2.1pt,0.35pt)
  -- (2.1pt,0pt) -- (1.1pt,0pt) .. controls (0.33pt,0pt) and (-0.3pt,0.63pt) .. (-0.3pt,1.4pt) -- (-0.3pt,2.2pt) -- cycle;}
\newcommand{\serifrule}{\par\nointerlineskip\noindent\begin{tikzpicture}[baseline=0pt]
  \begin{scope}[shift={(0,0.3pt)}]
  \fill (0,0) .. controls (0,0.06pt) and (0.5pt,0.3pt) .. (1.4pt,0.3pt) .. controls (2.6pt,0.3pt) and (4pt,0.175pt) .. (7pt,0.175pt)
    -- (\linewidth-7pt,0.175pt) .. controls (\linewidth-4pt,0.175pt) and (\linewidth-2.6pt,0.3pt) .. (\linewidth-1.4pt,0.3pt)
    .. controls (\linewidth-0.5pt,0.3pt) and (\linewidth,0.06pt) .. (\linewidth,0)
    .. controls (\linewidth,-0.06pt) and (\linewidth-0.5pt,-0.3pt) .. (\linewidth-1.4pt,-0.3pt)
    .. controls (\linewidth-2.6pt,-0.3pt) and (\linewidth-4pt,-0.175pt) .. (\linewidth-7pt,-0.175pt)
    -- (7pt,-0.175pt) .. controls (4pt,-0.175pt) and (2.6pt,-0.3pt) .. (1.4pt,-0.3pt)
    .. controls (0.5pt,-0.3pt) and (0,-0.06pt) .. (0,0) -- cycle;
  \end{scope}
  \end{tikzpicture}\par\nointerlineskip}
\newcommand{\serifbox}[2]{\begin{tikzpicture}[baseline=(sb.base)]
  \node[inner sep=\fboxsep, outer sep=0pt] (sb) {\begin{minipage}{#1}#2\end{minipage}};
  \fill ($(sb.south west)+(-0.3pt,1.4pt)$) rectangle ($(sb.north west)+(0.3pt,-1.4pt)$);
  \fill ($(sb.south east)+(-0.3pt,1.4pt)$) rectangle ($(sb.north east)+(0.3pt,-1.4pt)$);
  \fill ($(sb.south west)+(1.1pt,0)$) rectangle ($(sb.south east)+(-1.1pt,0.35pt)$);
  \fill ($(sb.north west)+(1.1pt,-0.35pt)$) rectangle ($(sb.north east)+(-1.1pt,0)$);
  \begin{scope}[shift={(sb.south west)}]\mbcorner\end{scope}
  \begin{scope}[shift={(sb.south east)}, xscale=-1]\mbcorner\end{scope}
  \begin{scope}[shift={(sb.north west)}, yscale=-1]\mbcorner\end{scope}
  \begin{scope}[shift={(sb.north east)}, xscale=-1, yscale=-1]\mbcorner\end{scope}
\end{tikzpicture}}
\colorlet{mbgray}{black}\colorlet{mbred}{black}   %
\newtheoremstyle{mbplain}{\topsep}{\topsep}{\itshape}{}{\bfseries}{.}{5pt plus 1pt minus 1pt}%
  {\thmname{#1}\thmnumber{ #2}\thmnote{ {\mdseries(#3)}}}
\newtheoremstyle{mbdefinition}{\topsep}{\topsep}{\normalfont}{}{\bfseries}{.}{5pt plus 1pt minus 1pt}%
  {\thmname{#1}\thmnumber{ #2}\thmnote{ {\mdseries(#3)}}}
\theoremstyle{mbplain}
\newtheorem{mbcorollary}[theorem]{Corollary}

\theoremstyle{mbdefinition}
\newtheorem{mbremark}[remark]{Remark}
\surroundwithmdframed[style=mb]{mbremark}   %

\title{A Stochastic Gradient Method\\ with Self-Piloted Sample Sizes}

\author{
  Bogdan Jastrz\k{e}bski \\
  Faculty of Mathematics and Information Science \\
  Warsaw University of Technology \\
  Warsaw, Poland \\
  \texttt{bogdan.jastrzebski.dokt@pw.edu.pl} \\
}

\hypersetup{pdftitle={A Stochastic Gradient Method with Self-Piloted Sample Sizes}, pdfauthor={Bogdan Jastrzebski}}

\begin{document}

\maketitle

\begin{abstract}
An alternative to ensuring convergence of the stochastic gradient method by a diminishing step size is to decrease the variance of the gradient estimate by drawing more samples. This paper introduces a stochastic gradient method, SP-SGD, in which this variance is selected adaptively by the self-piloted principle: it is set from past observations before new samples are drawn, so every estimate is conditionally unbiased and its variance follows the observed gradient norms. Previous approaches increase the number of samples by a prescribed schedule or choose it by a statistical test on the samples just drawn; the convergence analyses of the latter assume an unbiased estimate with variance of the order of the squared gradient norm, which no such test can guarantee, or rest on a growing prescribed minimum number of samples. The convergence of SP-SGD is instead proved directly, without a prescribed minimum number of samples or an oracle that no statistical test can realize. The constructive proof determines the step size $(1-\gamma)/L$ that maximizes the guaranteed decrease, independent of the \PL{} (PL) constant, and establishes linear convergence in the number of updates under the PL condition and an $\mathcal{O}(1/K)$ ergodic rate for smooth nonconvex functions. The expected number of samples is of the order of the lower bound for smooth functions, and under the PL condition of the order of SGD with a step tuned to the PL constant. A stopping rule based on the selected variance terminates almost surely under the PL condition and bounds the expected suboptimality of the returned point. The method is tested numerically, and several extensions are outlined.
\end{abstract}


\section{Introduction}
\label{sec:introduction}

The analysis of stochastic gradient descent (SGD), going back to Robbins and Monro~\cite{robbins1951stochastic} and central to modern machine learning~\cite{nemirovski2009robust,bottou2018optimization,gower2019sgd,lai2003stochastic}, relies on diminishing step sizes under persistent stochastic noise.
A diminishing step size averages the noise out, and this one mechanism is robust to noise, nonsmoothness and poor conditioning at once; in the regime dominated by noise, no refinement of the method improves its oracle complexity~\cite{arjevani2023lower}.
The tools of deterministic optimization, such as step sizes derived from the smoothness constant, stopping tests, acceleration and proximal steps, therefore lose much of their purpose under noise, and the method is run on a fixed budget with a step-size schedule tuned by hand.
Can the noise be handled in a way that keeps these tools useful?

An alternative is to keep the step size constant and reduce the noise instead, by drawing more samples as the iterates approach a solution.
To address persistent noise, prior work has explored controlling gradient precision along the optimization path.
The selection of sample sizes can be done a priori independently of the data via predetermined growth schedules~\cite{smith2017don,friedlander2012hybrid}, or adaptively based on the observed data~\cite{byrd2012sample,bollapragada2018adaptive,de2017big,balles2017coupling}.
Data-dependent methods typically seek to satisfy a relative variance bound for a stochastic gradient oracle $G$:
\begin{equation}
\label{eq:relative_variance_bound}
    (\forall x) \quad \E\bs{ \norm{G(x, \xi) - Df(x)}^2 } \le \gamma \norm{Df(x)}^2,
\end{equation}
for some $\gamma \in (0, 1)$, a condition analysed by Polyak~\cite{polyak1987introduction} and in the theory of inexact oracles~\cite{daspremont2008smooth,devolder2014first}.
The condition holds in some settings, such as randomized direction methods, where the sampling noise scales with the gradient norm.
Under~\eqref{eq:relative_variance_bound}, constant step sizes, linear rates and stopping tests carry over from gradient descent.
The question is whether a method that chooses its sample size from the data can guarantee this condition.

When the sample size is decided by a test on the sample itself, however, condition~\eqref{eq:relative_variance_bound} cannot be guaranteed (Proposition~\ref{prop:covariance_bias_identity}).
This impossibility reflects a phenomenon well known in classical sequential analysis and statistics~\cite{wald1947sequential,anscombe1952large,siegmund1985sequential,chow1971great}.
When the batch size is determined by a test on the samples at the current point~\cite{byrd2012sample,bollapragada2018adaptive,de2017big}, it becomes a stopping time with respect to these samples, breaking the martingale difference property and inducing selection bias~\cite{wald1947sequential,siegmund1985sequential}.
Lower bounds for estimating a mean with relative precision~\cite{bahadur1956nonexistence,dagum2000optimal} point the same way: near a zero mean, a test that stops in finite time stops on noise with positive probability, and the variance relative to the squared mean does not vanish.
Consequently, in-step adaptive sampling cannot satisfy the relative-error condition~\eqref{eq:relative_variance_bound}, which the authors themselves note cannot be evaluated directly, forcing them to substitute empirical sample statistics instead~\cite{byrd2012sample,bollapragada2018adaptive}.
The difficulty is not specific to sample sizes: a method that looks at the data, decides on it and then uses the same data changes the distribution of what it uses, so the theory of inexact gradients does not carry over to the stochastic setting, and analyses either assume the exact test or prescribe a growing minimum sample size.
How can a method choose its accuracy from the data without distorting the data it uses?

Choosing the sample size from observations already made is not new. Implementations of the norm and inner-product tests carry the sample size over from the previous iteration and enlarge it after a test on a pilot sample at the current point~\cite{byrd2012sample,bollapragada2018adaptive}, or set the next sample size from the statistics of the current sample~\cite{beiser2023adaptive,lau2026adadagrad}; their authors present them as approximations of an algorithm analysed under the exact test. Rules based on past information have also been proposed, either without a convergence theorem~\cite{balles2017coupling} or with a guarantee that follows from a cap on the sample size and holds whatever the adaptive part does~\cite{ji2020history}. In none of these does the guarantee follow from the adaptive rule itself. A rule from which it does, the self-piloted stochastic gradient method (SP-SGD), is introduced here together with its analysis. The name refers to two-stage sampling~\cite{stein1945two}, in which a pilot sample estimates the variance that sets the size of the main sample: in SP-SGD the batch of each step is the pilot for the next, so the tolerance of every oracle call is predicted from past observations and fixed before new samples are drawn. Every oracle call is therefore conditionally unbiased given the past, and no test on the current sample is made. The step size, the number of updates and samples, and the stopping rule with its guarantee all follow from the analysis of this rule. Preliminary experiments suggest that classical methods, such as proximal and momentum steps, regain their utility in this setting (Appendix~\ref{sec:appendix_extensions}).

\paragraph{Contributions.}
The results are the following.
\begin{enumerate}
    \setlength{\itemsep}{0pt}
    \item The limitation of in-step tests is stated as an impossibility result (Proposition~\ref{prop:covariance_bias_identity}): a test that terminates cannot guarantee~\eqref{eq:relative_variance_bound}, and the decision to stop biases the estimate.
    \item The self-piloted stochastic gradient method (SP-SGD) is introduced: the tolerance of each oracle call is set from past observations, so every call is conditionally unbiased (Lemma~\ref{lem:zero_correlation}) and the variance of the estimate is not bounded away from zero.
    \item A proof device matched to this rule is introduced, with which the convergence of SP-SGD follows from a simple descent argument. With a constant step size that maximizes the guaranteed decrease, SP-SGD attains an $\mathcal{O}(1/K)$ ergodic rate for the expected squared gradient norm on smooth functions (Theorem~\ref{thm:composite_descent}) and linear convergence in the number of updates under the \PL{} condition without knowledge of the \PL{} constant (Theorem~\ref{thm:pl_convergence}).
    \item The sample complexity is of the order of the lower bound for smooth functions and of tuned SGD under the \PL{} condition, for the algorithm as run, without a batch schedule (Section~\ref{sec:samples}).
    \item A stopping rule based on the tolerance terminates almost surely under the \PL{} condition and bounds the expected suboptimality of the returned iterate (Section~\ref{sec:adaptive_stopping}).
    \item A similar argument applies to terminating stochastic subroutines, such as inner minimization, which suggests the self-piloted principle, an accuracy fixed before the call, for methods that call other methods (Section~\ref{sec:broader_impact}).
    \item Extensions without analysis, each stated as an algorithm and evaluated numerically: curvature adaptation, proximal and Riemannian steps, momentum, a locally adapted variance level, an exact-penalty method for constraints, a plug-in log-likelihood for latent variable models, and \new{in-step tests with an error floor set by the tolerance} (Appendix~\ref{sec:appendix_extensions}).
\end{enumerate}

\newpage
\subsection{Related Work}
\label{subsec:related_work}

The literature is grouped by how the accuracy of a gradient estimate is chosen: by a test on the sample itself, by a prescribed schedule, or from past information.

\paragraph{In-step tests, analysed as exact tests.} The norm test~\cite{byrd2012sample}, the inner-product test~\cite{bollapragada2018adaptive} and big-batch SGD~\cite{de2017big} enlarge the sample at the current iterate until an empirical test passes; sequential sampling at the current iterate is also studied for stochastic recursions~\cite{hashemi2014adaptive}. The tests have been carried over to quasi-Newton~\cite{bollapragada2018progressive}, constrained and composite~\cite{xie2024constrained,beiser2023adaptive}, and adaptive step-size methods~\cite{ostroukhov2025adabatchgrad,lau2026adadagrad}. Their convergence theorems assume that the exact test, with the true gradient, holds at every iteration, and the authors state the gap: the implemented algorithm is ``only an approximation of the algorithm analyzed''~\cite{beiser2023adaptive}, the theorems are stated for the exact variance tests while the implementation uses approximate tests that ``are not explicitly verified''~\cite{lau2026adadagrad}, and inexact test implementations ``sometimes resulted in non-convergence''~\cite{ostroukhov2025adabatchgrad}. Proposition~\ref{prop:covariance_bias_identity} shows that the gap is structural. Several of these implementations choose the next sample size from the statistics of the current one~\cite{byrd2012sample,beiser2023adaptive,lau2026adadagrad}, which is the lagged design analysed here; the analysis of that design as it is run is what has been missing.

\paragraph{Probabilistically accurate estimates.} Trust-region and line-search frameworks with random models~\cite{chen2018stochastic,blanchet2019convergence,cartis2018global,paquette2020stochastic} require the estimates to be accurate, relative to the trust-region radius or the step, with a fixed probability conditionally on the past, and adjust the radius or step by success tests on estimated function values; their sample complexity has been bounded~\cite{jin2024sample}. SP-SGD uses no function values and no acceptance test: the accuracy is a variance tolerance set directly from the observed gradient, and the guarantees hold in expectation under a second-moment bound.

\paragraph{Prescribed schedules.} Geometrically increasing sample sizes give linear rates when the growth is matched to the problem~\cite{friedlander2012hybrid}; the efficiency of sampling rates in stochastic recursions is characterized in~\cite{pasupathy2018sampling}, and increasing batches without replacement match the rate of gradient descent on finite sums~\cite{zhou2018new}. Increasing the batch can also replace decaying the step~\cite{smith2017don}. A schedule fixes its rate in advance; when the rate must match an unknown contraction factor, a mismatch either wastes samples or slows convergence. SP-SGD sets the rate from the observed progress.

\paragraph{Large-batch training.} In deep learning, the largest batch that can be used without loss of sample efficiency has been related to a gradient noise scale, the trace of the per-sample gradient covariance divided by the squared norm of the gradient; it grows during training, and batch sizes adjusted to it gave efficiency gains~\cite{mccandlish2018empirical}. Large language models are trained with a batch size increased over the first part of training~\cite{brown2020language}.

\mb{With the oracle realized by mini-batches, the batch of SP-SGD is a fixed multiple of the noise scale at the previous iterate, set from the observed gradients, and the results of Section~\ref{sec:samples} bound the number of samples it draws.}

\paragraph{Rules based on past information.} CABS~\cite{balles2017coupling} sets the next batch size from estimates of the total gradient variance and of the objective value, assuming that the optimal value is close to zero, without a convergence theorem; its authors avoid the squared gradient norm in the denominator because of a feedback in which larger batches make the estimated norm smaller and the next batch larger. SP-SGD keeps this feedback, and its analysis covers it. Sievert et al.~\cite{sievert2019improving} analyse a batch size inversely proportional to the suboptimality of the current point, computed from the exact objective and a known optimal value, and count the evaluation of this rule as free. AbaSGD~\cite{ji2020history} and its ADMM analogue~\cite{jin2026stochastic} set the batch from a window of past gradients or steps and cap it at a size of the order of the gradient variance divided by the target accuracy; their sample bounds follow from the cap. A related ergodic argument appears in the proof for AbaSGD~\cite[App.~I]{ji2020history}. ASTRO-DF~\cite{shashaani2018astro} samples sequentially at the current point of a derivative-free trust-region method and proves almost-sure convergence with a prescribed floor on the sample size. Alfarra et al.~\cite{alfarra2020adaptive} learn a batch size from stored per-sample gradient norms in finite sums, with the PL constant and the target accuracy as inputs.

\paragraph{Inexact oracles, stopping and complexity.} First-order methods with inexact oracles~\cite{daspremont2008smooth,devolder2014first} and inexact proximal-gradient methods~\cite{schmidt2011convergence} allow errors that are bounded or decrease at prescribed rates; inexact proximal point methods use summable errors~\cite{rockafellar1976monotone}, relative-error criteria~\cite{solodov1999hybrid} or geometrically decreasing accuracies~\cite{lin2015universal}. Time-uniform high-probability stopping certificates for fixed-batch SGD require sub-Gaussian noise~\cite{aolaritei2025stopping}; the guarantee of Section~\ref{sec:adaptive_stopping} assumes only a second-moment bound and holds in expectation. Sample complexity is compared with the lower bound for stochastic first-order methods~\cite{arjevani2023lower} and, under PL, with SGD under PL~\cite{karimi2016linear}. Variance-reduced methods~\cite{johnson2013accelerating,defazio2014saga,lei2020adaptivity} exploit finite-sum structure, which the oracle used here does not have; retrospective approximation~\cite{newton2025retrospective} is a two-loop sample-path method of a different family, and the name is unrelated.

\subsection{Notation}
\label{subsec:notation}

Let $\N$ denote the natural numbers, $\R^d$ the Euclidean space with standard inner product $\inner{\cdot}{\cdot}$ and norm $\norm{x} \defeq \sqrt{\inner{x}{x}}$, and $[k] \defeq \{0, \dots, k-1\}$ with $[0] \defeq \emptyset$ the discrete initial segments.
For continuously differentiable $f: \R^d \to \R$, its gradient is denoted by $Df(x)$, and its infimal value by $f^* \defeq \inf_{x \in \R^d} f(x) > -\infty$.
Random variables are denoted by uppercase letters (iterates $X_k$, gradient queries $G_k$, error vectors $E_k$), and conditional expectation relative to sub-$\sigma$-algebra $\filt{k}$ is denoted by $\E[\,\cdot \mid \filt{k}]$.
Finally, $(x)^+ \defeq \max(x, 0)$ for $x \in \R$, and $\N_{\ge 1} \defeq \N \setminus \{0\}$.

\mb{\new{A bar in the left margin marks the parts that extend the results to the adaptive-sampling case, in which the oracle is realized by mini-batches (Remark~\ref{rem:minibatch_realization}), or compare them with the sample counts of other methods.}}

\section{Problem Formulation}
\label{sec:problem_formulation}

Consider the unconstrained optimization problem:
\begin{equation}
\label{eq:intro_problem}
    \minimize \quad f(x) \quad \overall x \in \R^d.
\end{equation}

Assume that the objective $f\colon \R^d \to \R$ satisfies the following conditions:
\begin{enumerate}
    \renewcommand{\theenumi}{A\arabic{enumi}}
    \renewcommand{\labelenumi}{\textbf{A\arabic{enumi}.}}
    \setlength{\itemsep}{0pt}\setlength{\parskip}{0pt}\setlength{\parsep}{0pt}
    \item \label{ass:smoothness} $L$-smoothness:
    \[
        (\exists L > 0) \ (\forall x, y \in \R^d) \quad \norm{Df(x) - Df(y)} \le L \norm{x - y},
    \]
    \item \label{ass:bounded_below} Boundedness from below:
    \[
        f^* \defeq \inf_{x \in \R^d} f(x) > -\infty.
    \]
    \item \label{ass:pl_condition} $\mu$-\PL{} inequality:
    \[
        (\exists \mu \in (0, L]) \ (\forall x \in \R^d) \quad \frac{1}{2} \norm{Df(x)}^2 \ge \mu (f(x) - f^*),
    \]
\end{enumerate}
Under $L$-smoothness, $f$ satisfies the global descent lemma:
\begin{equation}
\label{eq:smoothness_quadratic_bound}
    (\forall x, y \in \R^d) \quad f(y) \le f(x) + \inner{Df(x)}{y - x} + \frac{L}{2} \norm{y - x}^2.
\end{equation}
\noindent Let $\xi\colon \N \times \Omega \to \Xi$ be a sequence of i.i.d.\ random variables, and define $\filt{k} \defeq \sigma(\xi_0, \dots, \xi_{k-1})$.
Stochastic queries are formalized via an abstract controlled oracle:

\begin{definition}[Controlled Gradient Oracle]
\label{def:controlled_oracle}
A measurable mapping $\oracleG\colon \R^d \times (0, \infty) \times \Xi \to \R^d$ is a \emph{controlled gradient oracle} for $f$ if
\begin{align}
    (\forall x \in \R^d) \ (\forall \tau \in (0, \infty)) \quad & \E\bs{ \oracleG(x, \tau, \xi) } = Df(x), \label{eq:oracle_unbiased} \\
    (\forall x \in \R^d) \ (\forall \tau \in (0, \infty)) \quad & \E\bs{ \norm{\oracleG(x, \tau, \xi) - Df(x)}^2 } \le \tau. \label{eq:oracle_variance}
\end{align}
\end{definition}

The parameter $\tau$ is the tolerance of the call, and its inverse $1/\tau$ is called the precision throughout the paper.

\begin{mbremark}[Realization via Mini-Batch Sampling]
\label{rem:minibatch_realization}
The oracle of Definition~\ref{def:controlled_oracle} can be realized, for instance, by mini-batch sampling: drawing $B \ge \lceil \sigma^2 / \tau \rceil$ samples achieves $\Var(G) \le \sigma^2/B \le \tau$, making the tolerance an assignable budget $\tau \in (0, \infty)$. {Here $g(x, \zeta)$ is an unbiased estimate of $Df(x)$ computed from one sample $\zeta$, $G$ is the average of $B$ independent copies, and
\[
    (\forall x \in \R^d) \quad \E\bs{ \norm{g(x, \zeta) - Df(x)}^2 } \le \sigma^2
\]
is the standard bounded-variance assumption~\cite{ghadimi2013stochastic}. The cost of the oracle call is $B$ samples. When $\sigma^2$ is not known and an estimate is used instead, the effect is quantified in Remark~\ref{rem:misspecified}.}
\new{A single bound $\sigma^2$ suits problems in which the variance of the samples does not decrease much as the iterates converge, so that $\sigma^2$ remains a reasonably tight bound: the variance of a single sample stays bounded away from zero near the solution. This is the situation analysed here. When the variance does decrease near the solution, as for heavily overparameterized models, a fixed $\sigma^2$ overestimates it and the batches are larger than necessary. The method extends to an estimate of $\sigma^2$ from the observed samples (Appendix~\ref{subsec:ext_unknown_variance}); the simpler version is kept here.}
\end{mbremark}

\subsection{Limits of In-Step Sampling}
\label{subsec:selection_bias}
\label{subsec:relative_variance_fallacy}
\label{subsec:hierarchy_numerics}

The relative variance bound~\eqref{eq:relative_variance_bound} gives linear convergence under the Polyak--\L{}ojasiewicz condition and $\mathcal{O}(1/K)$ ergodic rates with constant step sizes~\cite{polyak1987introduction,friedlander2012hybrid}.
Because the true gradient $Df(X_k)$ is unobservable, in-step adaptive batching algorithms~\cite{byrd2012sample,bollapragada2018adaptive} enlarge the sample at the current iterate until an empirical test passes.
Near stationary points this fails in two ways: the procedure stops on noise with positive probability, which leaves a variance floor, and the decision to stop depends on the sample, which biases the estimate.

\begin{proposition}[Limits of In-Step Sampling]
\label{prop:covariance_bias_identity}
\label{prop:variance_floor}
Let $Y \colon \N \times \Omega \to \R^d$ be i.i.d.\ with expected value $\mu \in \R^d$, natural filtration $\mathcal{F}_m \defeq \sigma(Y|_{[m]})$, and let $N$ be a stopping time, with $G_N \defeq (1/N)\sum_{i \in [N]} Y_i$, and let $\Prob_\mu$ and $\E_\mu$ denote probability and expectation when the expected value is $\mu$. Then the following three conditions are contradictory:
\begin{subequations}\label{eq:all_conditions}
\begin{align}
  & (\forall \mu \in \R^d \setminus \{0\}) \quad \Prob_\mu(N < \infty) = 1, \label{cond:1a} \\
  & (\exists \gamma < 1) \ (\forall \mu \in \R^d) \quad \E_\mu[ \norm{G_N - \mu}^2 \ind\{N < \infty\} ] \le \gamma \norm{\mu}^2, \label{cond:1b} \\
  & (\forall m \in \N) \ (\forall A \in \mathcal{F}_m) \ (\forall \mu_0 \in \R^d \setminus \{0\}) \quad \Prob_0(A) = 0 \iff \Prob_{\mu_0}(A) = 0, \label{cond:1c}
\end{align}
\end{subequations}
and if $\E_\mu[N] < \infty$, the estimation bias satisfies:
\begin{equation}
\label{eq:covariance_bias_identity}
    \E_\mu[G_N] - \mu = -\frac{1}{\E_\mu[N]} \mathrm{Cov}_\mu(N, G_N).
\end{equation}
\end{proposition}
\begin{proof}
\new{Suppose that~\eqref{cond:1a}--\eqref{cond:1c} hold. By~\eqref{cond:1b} at $\mu = 0$, $\E_0[\norm{G_N}^2\ind\{N < \infty\}] \le 0$, so for every $m \in \N$ the event $\{N = m\} \cap \{G_m \neq 0\} \in \mathcal{F}_m$ has $\Prob_0$-probability $0$, and by~\eqref{cond:1c} also $\Prob_\mu$-probability $0$ for every $\mu \neq 0$. With~\eqref{cond:1a}, $G_N = 0$ $\Prob_\mu$-almost surely, and for $\mu \neq 0$
\begin{align*}
    \norm{\mu}^2 &= \E_\mu\bs{ \norm{G_N - \mu}^2\ind\{N < \infty\} } \tag*{($G_N = 0$ and $N < \infty$, $\Prob_\mu$-a.s.)} \\
    &\le \gamma\norm{\mu}^2, \tag*{\eqref{cond:1b}}
\end{align*}
which contradicts $\gamma < 1$. For the bias, if $\E_\mu[N] < \infty$,
\begin{align*}
    \E_\mu[N]\,\mu &= \E_\mu\Big[\sum_{i \in [N]} Y_i\Big] \tag*{(Wald's identity~\cite{wald1947sequential})} \\
    &= \E_\mu[N G_N] \tag*{(definition of $G_N$)} \\
    &= \E_\mu[N]\,\E_\mu[G_N] + \mathrm{Cov}_\mu(N, G_N),
\end{align*}
and dividing by $\E_\mu[N]$ gives~\eqref{eq:covariance_bias_identity}.}
\end{proof}

Applied to gradient estimation, where the expected value $\mu$ is the true gradient, Proposition~\ref{prop:covariance_bias_identity} shows that a procedure that samples at the current iterate until a test on the sample passes cannot guarantee the relative variance bound~\eqref{eq:relative_variance_bound} for all gradients, if it terminates for every non-zero gradient and the noise distributions are mutually absolutely continuous.
Condition~\eqref{cond:1a} asks for termination whenever the gradient is non-zero; condition~\eqref{cond:1b} is the relative variance bound assumed by the analyses of in-step methods; and condition~\eqref{cond:1c}, mutual absolute continuity, means that the noise distributions for different gradients give positive probability to the same events, so that no finite sample tells them apart with certainty.

Intuitively, at a stationary point where the true gradient is zero, the relative variance bound requires drawing an infinite number of samples with probability one.
Stopping rules used in practice trade termination speed against certainty, and stop on noise with positive probability.
Stopping on noise leaves a variance that does not vanish relative to $\norm{Df}^2$ near stationarity, and stopping on favourable fluctuations correlates the sample size with the estimate, which biases it by~\eqref{eq:covariance_bias_identity}.
The proposition does not exclude rules that may fail to terminate, noise for which~\eqref{cond:1c} fails, such as noise with bounded support, or guarantees that hold only with high probability; it shows that the exact condition~\eqref{eq:relative_variance_bound}, as assumed in the analyses of in-step tests, cannot hold for an implementable test.
Bias and the variance floor are the obstacles to proving convergence for the algorithm as run, in particular linear rates in the number of updates.

The argument is not specific to gradient estimation. It applies to any procedure that terminates on a test of its own output, such as an iterative solver of a subproblem called by an outer method. Such a solver cannot guarantee an accuracy relative to a quantity that may vanish, and an outer method that requires this accuracy is analysed for a solver that cannot be implemented (Section~\ref{sec:broader_impact} and Appendix~\ref{subsec:subroutine_appendix}).

\newpage
\section{Self-Piloted SGD}
\label{sec:lyapunov_foundations}

SP-SGD sets the tolerance of each oracle call from the past only.
Below, the algorithm is stated, its oracle calls are shown to be conditionally unbiased, and the analysis is developed.

\subsection{Precision Allocation and Unbiasedness}
\label{subsec:retrospective_principle_intro}
\label{subsec:zero_correlation}

Algorithm~\ref{alg:retrospective_control} states the method.
SP-SGD does not test the samples of a step to decide how many to draw; it computes the tolerance $\samplesize{k+1}$ of the next call from the estimate $G_k$ of the current one.
The pair $(X_{k+1}, \samplesize{k+1})$ is therefore \mbox{$\filt{k+1}$-measurable}, fixed before the oracle is called at step $k+1$, and independent of the noise $\xi_{k+1}$ of that call.

\begin{center}
\serifbox{\dimexpr0.5\linewidth-2\fboxsep-2\fboxrule\relax}{
\renewcommand{\arraystretch}{1.1}
\textbf{Alg.~1: Self-Piloted SGD (SP-SGD)}
\refstepcounter{algocounter}%
\label{alg:retrospective_control}
\label{alg:pilot_control}
\label{def:retrospective_control}
\label{def:pilot_control}
\vspace{1mm}\serifrule\vspace{3.5mm}
\begin{equation*}
\begin{aligned}
    G_k &\defeq \oracleG(X_k, \samplesize{k}, \xi_k) \\[1.6mm]
    X_{k+1} &\defeq X_k - \eta G_k \\[0.4mm]
    \samplesize{k+1} &\defeq \frac{\gamma}{1+\gamma} \left( \norm{G_k}^2 + \samplesize{k} \right)
\end{aligned}
\end{equation*}
\vspace{0.5mm}
\noindent where
\vspace{1mm}

\hspace{1em}\begin{tabular}{@{}l@{\quad}l}
    $\eta > 0$ & constant step size \\
    $\gamma \in (0, 1)$ & feedback parameter \\
    $X_0 \in \R^d$ & initial iterate \\
    $\samplesize{0} > 0$ & initial variance tolerance \\
    $\oracleG$ & controlled gradient oracle (Definition~\ref{def:controlled_oracle})
\end{tabular}
\vspace{1mm}
}
\end{center}

\begin{lemma}[Properties of the Estimator]
\label{lem:zero_correlation}
\label{lem:estimator_properties}
Let $X_k$ and $\samplesize{k}$ be generated by Algorithm~\ref{alg:retrospective_control}. Then $(X_k, \samplesize{k})$ is $\filt{k}$-measurable for every $k \in \N$, and the oracle evaluations $G_k = \oracleG(X_k, \samplesize{k}, \xi_k)$ satisfy:
\begin{equation}
\label{eq:cond_unbiased_lem}
\begin{aligned}
    (\forall k \in \N) \quad & \E\bs{ G_k \;\middle\vert\; \filt{k} } = Df(X_k), \\
    (\forall k \in \N) \quad & \E\bs{ \norm{G_k}^2 \;\middle\vert\; \filt{k} } \le \norm{Df(X_k)}^2 + \samplesize{k}, \\
    (\forall k \in \N) \quad & \E\bs{ \inner{Df(X_k)}{E_k} \;\middle\vert\; \filt{k} } = 0,
\end{aligned}
\end{equation}
where $E_k \defeq G_k - Df(X_k)$ is the estimation error vector.
\end{lemma}
\begin{proof}
Since $(X_k, \samplesize{k})$ is $\filt{k}$-measurable, noise satisfies $\xi_k \perp \filt{k}$.
By Definition~\ref{def:controlled_oracle}, $\E[E_k \mid \filt{k}] = 0$ and $\E[\|E_k\|^2 \mid \filt{k}] \le \samplesize{k}$.
Expanding $\|G_k\|^2 = \|Df(X_k) + E_k\|^2$ yields orthogonality $\E[\langle Df(X_k), E_k \rangle \mid \filt{k}] = 0$ and the second moment bound.
\end{proof}

By Lemma~\ref{lem:zero_correlation} every estimate of the run is conditionally unbiased. The tolerance can take any positive value, so the variance of the estimates can become arbitrarily small without breaking this independence.

The previous tolerance enters the update as an inertia term.
Since $\norm{G_k}^2 \ge 0$, the tolerance cannot drop to zero in a single step: $\samplesize{k+1} \ge (\gamma/(1+\gamma))\samplesize{k}$, which bounds the increase of the precision per step.

\subsection{The Tolerance-Augmented Lyapunov Function}
\label{subsec:potential}

Both convergence results below use one construction, called here the \emph{tolerance-augmented Lyapunov function}.

\begin{center}
\serifbox{\dimexpr0.5\linewidth-2\fboxsep-2\fboxrule\relax}{
\textbf{Tolerance-augmented Lyapunov function}
\vspace{1mm}\serifrule\vspace{1mm}
\begin{equation*}
    V_k \defeq U_k + w\,\samplesize{k}, \qquad w > 0,
\end{equation*}
where $U_k$ is the Lyapunov function of the deterministic method; for gradient descent, $U_k = f(X_k) - f^*$.
\vspace{1mm}
}
\end{center}

This is the natural choice for an analysis that mirrors the deterministic one. A deterministic method is analysed through a Lyapunov function of its state $X_k$. The state of SP-SGD is the pair $(X_k, \samplesize{k})$, and the tolerance is meant to vanish as the iterates approach stationarity. The deterministic Lyapunov function is therefore kept, and the tolerance is added to it with a weight $w$. The weight is not fixed in advance: it is chosen inside each proof to give the strongest descent, in Theorem~\ref{thm:composite_descent} so that the error terms cancel, and in Theorem~\ref{thm:pl_convergence} so that both parts of $V_k$ contract at the same rate. Section~\ref{subsec:exp_theory} shows empirically that the step size and the rates derived from this Lyapunov function predict the observed behaviour of the method.

\subsection{Ergodic Gradient Convergence}
\label{subsec:composite_descent}
\label{subsec:one_step_descent}

The theoretical analysis begins on $L$-smooth objectives, establishing an ergodic diminishing rate for the gradient norm under self-piloted variance control.

\begin{theorem}[Ergodic Gradient Convergence]
\label{thm:composite_descent}
\label{thm:trajectory_amortization}
\label{lem:composite_descent}
Let Assumptions~\ref{ass:smoothness} and~\ref{ass:bounded_below} hold.
Let $X_k$ and $\samplesize{k}$ be generated by Algorithm~\ref{alg:retrospective_control} with feedback parameter $\gamma \in (0, 1)$ and step size $\optstep \defeq (1 - \gamma)/L$.
Then
\begin{equation}
\label{eq:ergodic_rate_smooth}
    (\forall K \in \N_{\ge 1}) \quad \frac{1}{K} \sum_{k=0}^{K-1} \E[\norm{Df(X_k)}^2] \le \frac{2 L (f(X_0) - f^*) + (1 - \gamma^2)\samplesize{0}}{(1 - \gamma) K}.
\end{equation}
\end{theorem}
\begin{proof}
For any step size $\eta > 0$ and potential weight $w > 0$, define $V_k \defeq f(X_k) - f^* + w \samplesize{k}$.
Taking conditional expectation under $L$-smoothness gives:
\begin{align*}
    \E\bs{ V_{k+1} \;\middle\vert\; \filt{k} } 
    &= \E\bs{ f(X_{k+1}) - f^* + w \frac{\gamma}{1+\gamma} \left( \norm{G_k}^2 + \samplesize{k} \right) \;\middle\vert\; \filt{k} } \\
    &\le \E\bs{ f(X_k) - f^* - \eta \inner{Df(X_k)}{G_k} + \left( \frac{L \eta^2}{2} + \frac{w \gamma}{1+\gamma} \right) \norm{G_k}^2 + \frac{w \gamma}{1+\gamma} \samplesize{k} \;\middle\vert\; \filt{k} } \\
    &= f(X_k) - f^* - \eta \norm{Df(X_k)}^2 + \left( \frac{L \eta^2}{2} + \frac{w \gamma}{1+\gamma} \right) \E\bs{ \norm{G_k}^2 \;\middle\vert\; \filt{k} } + \frac{w \gamma}{1+\gamma} \samplesize{k}.
\end{align*}
By Definition~\ref{def:controlled_oracle} and Lemma~\ref{lem:zero_correlation}, $\E[\norm{G_k}^2 \mid \filt{k}] \le \norm{Df(X_k)}^2 + \samplesize{k}$.
Since $L \eta^2/2 + w \gamma/(1+\gamma) > 0$, substituting this upper bound preserves the inequality:
\begin{align*}
    \E\bs{ V_{k+1} \;\middle\vert\; \filt{k} }
    &\le f(X_k) - f^* - \left( \eta - \frac{L \eta^2}{2} - \frac{w \gamma}{1+\gamma} \right) \norm{Df(X_k)}^2 + \left( \frac{L \eta^2}{2} + \frac{2 w \gamma}{1+\gamma} \right) \samplesize{k} \\
    &= V_k - \phi(\eta) \norm{Df(X_k)}^2 + \delta \samplesize{k},
\end{align*}
where $\phi(\eta) \defeq \eta - L \eta^2/2 - w \gamma/(1+\gamma)$ and $\delta \defeq L \eta^2/2 + 2 w \gamma/(1+\gamma) - w$.
To remove the $\samplesize{k}$ term, equating $\delta = 0$ yields:
\[
    \frac{L \eta^2}{2} + \frac{2 w \gamma}{1+\gamma} - w = 0, \quad \text{or equivalently} \quad w \left( 1 - \frac{2\gamma}{1+\gamma} \right) = \frac{L \eta^2}{2}, \quad \text{which yields} \quad w(\eta) \defeq \frac{L \eta^2}{2} \frac{1+\gamma}{1-\gamma}.
\]
Because $w > 0$, stability requires $1 - \gamma > 0$, which holds for all $\gamma \in (0, 1)$.
Substituting $w(\eta)$ into the gradient descent progress functional defines:
\[
    \phi(\eta) \defeq \eta - \frac{L \eta^2}{2} - \frac{w(\eta)\gamma}{1+\gamma} = \eta - \frac{L \eta^2}{2} \left( 1 + \frac{\gamma}{1 - \gamma} \right) = \eta - \frac{L \eta^2}{2(1 - \gamma)}.
\]
Maximizing the guaranteed progress $\phi(\eta)$ via $\phi'(\eta^*) = 0$ yields $\eta^* = (1 - \gamma)/L$.
Evaluating at $\eta^*$ yields the optimal progress and potential weight:
\[
    \phi(\eta^*) = \frac{1 - \gamma}{2L}, \quad w^* = w(\eta^*) = \frac{L (\eta^*)^2}{2} \frac{1+\gamma}{1-\gamma} = \frac{1 - \gamma^2}{2L},
\]
establishing the single-step descent inequality:
\begin{equation}
\label{eq:balanced_lyapunov_drift}
    \E\bs{ V_{k+1} \;\middle\vert\; \filt{k} } \le V_k - \frac{1 - \gamma}{2 L} \norm{Df(X_k)}^2.
\end{equation}
Taking total expectation and telescoping over $k = 0, \dots, K-1$:
\begin{equation}
\label{eq:telescoping_sum}
    \frac{1 - \gamma}{2 L} \sum_{k=0}^{K-1} \E\bs{ \norm{Df(X_k)}^2 } \le V_0 - \E[V_K] \le V_0 = f(X_0) - f^* + \frac{1 - \gamma^2}{2 L} \samplesize{0}.
\end{equation}
Multiplying by $2 L/((1 - \gamma) K)$ yields~\eqref{eq:ergodic_rate_smooth}.
\end{proof}

\begin{corollary}[Number of updates, smooth functions]
\label{cor:updates_smooth}
Under Assumptions~\ref{ass:smoothness} and~\ref{ass:bounded_below} and the hypotheses of Theorem~\ref{thm:composite_descent}, for $\varepsilon > 0$ let
\begin{equation*}
    K \defeq \inf\{k \in \N \mid \norm{Df(X_k)}^2 \le \varepsilon\}.
\end{equation*}
Then
\begin{equation}
\label{eq:updates_smooth}
    \E[K] \le \frac{2L(f(X_0) - f^*) + (1 - \gamma^2)\samplesize{0}}{(1-\gamma)\varepsilon}.
\end{equation}
\end{corollary}
\begin{proof}
\begin{align*}
    \E[K] = \sum_{k \ge 0}\Prob(K > k) &\le \frac{1}{\varepsilon}\sum_{k \ge 0}\E\bs{ \norm{Df(X_k)}^2 } \tag*{($\norm{Df(X_k)}^2 > \varepsilon$ on $\{K > k\}$, Markov)} \\
    &\le \frac{2L(f(X_0) - f^*) + (1 - \gamma^2)\samplesize{0}}{(1-\gamma)\varepsilon}. \tag*{(\eqref{eq:telescoping_sum} with $K \to \infty$)}
\end{align*}
\end{proof}

The number of updates has the order $L(f(X_0) - f^*)/\varepsilon$ of deterministic gradient descent.

\subsection{Linear Convergence under PL Condition}
\label{subsec:pl_convergence}

Under the \PL{} condition (\ref{ass:pl_condition}), the negative squared gradient norm in Theorem~\ref{thm:composite_descent} directly bounds function suboptimality, upgrading ergodic decay to linear convergence in updates.

\begin{theorem}[Linear Convergence in the Number of Updates under PL]
\label{thm:pl_convergence}
Let Assumptions~\ref{ass:smoothness}, \ref{ass:bounded_below} and~\ref{ass:pl_condition} hold with $\mu \le L$.
Let $X_k$ and $\samplesize{k}$ be generated by Algorithm~\ref{alg:retrospective_control} with feedback parameter $\gamma \in (0, 1)$ and $\mu$-agnostic step size $\optstep \defeq (1 - \gamma)/L$.
Then
\begin{equation}
\label{eq:pl_linear_rate}
    (\forall k \in \N) \quad \E\bs{ f(X_k) - f^* } \le \rho^k \left( f(X_0) - f^* + w \samplesize{0} \right),
\end{equation}
where the contraction factor $\rho$ and potential weight $w$ satisfy:
\begin{equation}
\label{eq:pl_rate_bound}
\begin{aligned}
    \rho &\le 1 - \frac{(1 - \gamma)(1 - \sqrt{\gamma})}{\kappa} < 1, \\
    w &\le \frac{1 - \gamma^2}{2L} \min\left( \frac{\kappa + \gamma}{\kappa - 1}, \ \frac{2}{\sqrt{\gamma}} \right),
\end{aligned}
\end{equation}
with condition number $\kappa \defeq L/\mu \ge 1$.
In particular, $w$ is finite for all $\gamma \in (0, 1)$ and all $\kappa \in [1, +\infty)$.
\end{theorem}
\begin{proof}
For any step size $\eta > 0$ and potential weight $w > 0$, define $V_k \defeq f(X_k) - f^* + w \samplesize{k}$.
Taking conditional expectation under $L$-smoothness and Assumption~\ref{ass:pl_condition} gives:
\begin{align*}
    \E\bs{ V_{k+1} \;\middle\vert\; \filt{k} } 
    &= \E\bs{ f(X_{k+1}) - f^* + w \samplesize{k+1} \;\middle\vert\; \filt{k} } \\
    &\le \E\bs{ f(X_k) - f^* - \eta \inner{Df(X_k)}{G_k} + \left( \frac{L \eta^2}{2} + \frac{w \gamma}{1+\gamma} \right) \norm{G_k}^2 + \frac{w \gamma}{1+\gamma} \samplesize{k} \;\middle\vert\; \filt{k} } \\
    &= f(X_k) - f^* - \eta \norm{Df(X_k)}^2 + \left( \frac{L \eta^2}{2} + \frac{w \gamma}{1+\gamma} \right) \E\bs{ \norm{G_k}^2 \;\middle\vert\; \filt{k} } + \frac{w \gamma}{1+\gamma} \samplesize{k} \\
    &\le f(X_k) - f^* - \left( \eta - \frac{L \eta^2}{2} - \frac{w \gamma}{1+\gamma} \right) \norm{Df(X_k)}^2 + \left( \frac{L \eta^2}{2} + \frac{2 w \gamma}{1+\gamma} \right) \samplesize{k} \\
    &\le \underbrace{\left( 1 - 2\mu \left( \eta - \frac{L \eta^2}{2} - \frac{w \gamma}{1+\gamma} \right) \right)}_{\rho_f(w)} \big( f(X_k) - f^* \big) + \underbrace{\left( \frac{L \eta^2}{2w} + \frac{2\gamma}{1+\gamma} \right)}_{\rho_\tau(w)} w \samplesize{k}.
\end{align*}

To achieve geometric contraction $\E[V_{k+1} \mid \filt{k}] \le \rho(\eta) V_k$, equating both contraction coefficients $\rho_f(w) = \rho_\tau(w)$ yields the quadratic equation:
\begin{equation}
    1 - 2\mu \left( \eta - \frac{L \eta^2}{2} - \frac{w \gamma}{1+\gamma} \right) = \frac{L \eta^2}{2w} + \frac{2\gamma}{1+\gamma},
\end{equation}
or equivalently, using $1 - 2\gamma/(1+\gamma) = (1-\gamma)/(1+\gamma)$ and multiplying by $w(1+\gamma)$:
\begin{equation}
\label{eq:pl_w_quadratic}
    2\mu\gamma w^2 + \big( 1 - \gamma - 2(1+\gamma)\mu\eta + (1+\gamma)\mu L \eta^2 \big) w - \frac{(1+\gamma)L \eta^2}{2} = 0.
\end{equation}
Defining the linear coefficient:
\begin{equation}
\label{eq:pl_B_eta}
    B(\eta) \defeq 1 - \gamma - 2(1+\gamma)\mu\eta + (1+\gamma)\mu L \eta^2,
\end{equation}
the unique positive root is given by:
\begin{equation}
\label{eq:pl_w_eta}
    w(\eta) \defeq \frac{-B(\eta) + \sqrt{B(\eta)^2 + 4\mu\gamma(1+\gamma)L\eta^2}}{4\mu\gamma},
\end{equation}
which defines the exact contraction factor:
\begin{equation}
\label{eq:pl_rho_eta}
    \rho(\eta) \defeq \frac{L \eta^2}{2w(\eta)} + \frac{2\gamma}{1+\gamma}.
\end{equation}
Minimizing $\rho(\eta)$ over $\eta > 0$ yields the known-$\mu$ optimal step size:
\begin{equation}
\label{eq:pl_optimal_eta}
    \eta^*(\mu) = \frac{2(1 - \gamma)}{\big(L + (1+\gamma)\mu\big) + \sqrt{\big(L - (1+\gamma)\mu\big)^2 + 4(1+\gamma)\mu L\gamma}}.
\end{equation}
In the limit $\mu \to 0$, which requires no knowledge of $\mu$, the step size becomes the $\mu$-agnostic $\eta \defeq (1 - \gamma)/L$.
The upper bounds on the contraction factor $\rho$ and potential weight $w$ are derived as follows:
\begin{list}{}{\leftmargin=1.5em\labelwidth=0pt\labelsep=0pt\itemindent=0pt\topsep=4pt\itemsep=6pt}
    \item \textbf{Upper Bound on the Contraction Factor $\rho$:} Evaluating~\eqref{eq:pl_rho_eta}, rationalizing the denominator of $1/w(\eta)$, completing the square under the radical, and applying $\sqrt{A^2 + B^2} \le A + B$:
    \begin{align*}
        \rho\left(\frac{1-\gamma}{L}\right) &= \frac{2\gamma}{1+\gamma} + \frac{1-\gamma}{2(1+\gamma)}\left( 1 - (1+\gamma)^2 \frac{\mu}{L} + \sqrt{\left[ 1 - (1-\gamma^2)\frac{\mu}{L} \right]^2 + \left[ 2(1+\gamma)\sqrt{\gamma}\frac{\mu}{L} \right]^2} \right) \\
        &\le \frac{2\gamma}{1+\gamma} + \frac{1-\gamma}{2(1+\gamma)}\left( 1 - (1+\gamma)^2 \frac{\mu}{L} + 1 - (1-\gamma^2)\frac{\mu}{L} + 2(1+\gamma)\sqrt{\gamma}\frac{\mu}{L} \right) \\
        &= \frac{2\gamma}{1+\gamma} + \frac{1-\gamma}{2(1+\gamma)}\left( 2 - 2(1+\gamma)(1 - \sqrt{\gamma})\frac{\mu}{L} \right) \\
        &= \frac{2\gamma + 1 - \gamma}{1+\gamma} - (1 - \gamma)(1 - \sqrt{\gamma})\frac{\mu}{L} \\
        &= 1 - \frac{(1 - \gamma)(1 - \sqrt{\gamma})}{\kappa} < 1.
    \end{align*}

    \item \textbf{Upper Bound on the Potential Weight $w$:} Evaluating the unique positive root from~\eqref{eq:pl_w_eta} and applying $\sqrt{A^2 + B^2} \le A + B^2/(2A)$:
    \begin{align*}
        w\left(\frac{1-\gamma}{L}\right) &= \frac{1-\gamma}{4\mu\gamma} \left( \sqrt{\left[ 1 - (1-\gamma^2)\frac{\mu}{L} \right]^2 + \left[ 2(1+\gamma)\sqrt{\gamma}\frac{\mu}{L} \right]^2} - \left( 1 - (1+\gamma)^2 \frac{\mu}{L} \right) \right) \\
        &\le \frac{1-\gamma}{4\mu\gamma} \left( 1 - (1-\gamma^2)\frac{\mu}{L} + \frac{2(1+\gamma)^2 \gamma (\mu/L)^2}{1 - (1-\gamma^2)\frac{\mu}{L}} - 1 + (1+\gamma)^2 \frac{\mu}{L} \right) \\
        &= \frac{1-\gamma}{4\mu\gamma} \left( 2\gamma(1+\gamma)\frac{\mu}{L} + \frac{2(1+\gamma)^2 \gamma (\mu/L)^2}{1 - (1-\gamma^2)\frac{\mu}{L}} \right) \\
        &= \frac{1-\gamma^2}{2L} \left( 1 + \frac{(1+\gamma)\mu}{L - (1-\gamma^2)\mu} \right) \\
        &\le \frac{1-\gamma^2}{2L} \left( 1 + \frac{(1+\gamma)\mu}{L - \mu} \right) \tag*{($(1-\gamma^2)\mu \le \mu$)} \\
        &= \frac{1-\gamma^2}{2L} \left( \frac{\kappa + \gamma}{\kappa - 1} \right).
    \end{align*}
    This establishes the first branch in~\eqref{eq:pl_rate_bound} for $\kappa > 1$.
    For the second branch, $w$ increases with $\mu$: by the implicit function theorem applied to~\eqref{eq:pl_w_quadratic},
    \begin{equation*}
        Dw(\mu) = \frac{2(1+\gamma)\, w(\mu)\, \phi(w(\mu))}{\sqrt{B(\eta)^2 + 4\mu\gamma(1+\gamma)L\eta^2}}, \qquad \phi(w) \defeq \eta - \frac{L\eta^2}{2} - \frac{w\gamma}{1+\gamma},
    \end{equation*}
    which is positive, since $\rho_f(w) = 1 - 2\mu\phi(w) = \rho$ at the root, so $\phi(w) = (1-\rho)/(2\mu) > 0$ by the bound on $\rho$. Hence the value of $w$ at $\kappa = 1$ bounds it for every $\kappa \ge 1$. At $\mu = L$, $B((1-\gamma)/L) = -\gamma(1-\gamma)(2+\gamma) < 0$, and
    \begin{align*}
        w\left(\frac{1-\gamma}{L}\right) &= \frac{1-\gamma}{4L} \left( 2 + \gamma + \sqrt{(2+\gamma)^2 + \frac{4(1+\gamma)}{\gamma}} \right) \\
        &\le \frac{1-\gamma^2}{L\sqrt{\gamma}} = \frac{1-\gamma^2}{2L}\left(\frac{2}{\sqrt{\gamma}}\right),
    \end{align*}
        which is finite for all $\gamma \in (0, 1)$. Taking the minimum of both bounds establishes~\eqref{eq:pl_rate_bound}.
\end{list}
The last inequality of the first display applies Assumption~\ref{ass:pl_condition} to $-\phi(w)\norm{Df(X_k)}^2$, which requires $\phi(w) \ge 0$; at the root, $\phi(w) = (1-\rho)/(2\mu) > 0$ by the bound on $\rho$.
Hence with contraction factor $\rho \defeq \rho((1-\gamma)/L)$ and balancing weight $w \defeq w((1-\gamma)/L)$, the potential drift satisfies $\E[V_{k+1} \mid \filt{k}] \le \rho V_k$.
Telescoping over $k$ iterations and using $f(X_k) - f^* \le V_k$:
\begin{equation}
    \E\bs{ f(X_k) - f^* } \le \E[V_k] \le \rho^k V_0 = \rho^k \left( f(X_0) - f^* + w \samplesize{0} \right),
\end{equation}
which completes the proof.
\end{proof}

\begin{corollary}[Simultaneous Linear Vanishing of Variance under PL]
\label{cor:pl_variance_vanishing}
Under Assumptions~\ref{ass:smoothness}, \ref{ass:bounded_below} and~\ref{ass:pl_condition} and the hypotheses of Theorem~\ref{thm:pl_convergence}, the expected variance tolerance $\samplesize{k}$ contracts linearly to zero in the number of updates at the identical rate $\rho$:
\begin{equation}
\label{eq:pl_tau_linear_rate}
    (\forall k \in \N) \quad \E\bs{ \samplesize{k} } \le \frac{\rho^k}{w} \left( f(X_0) - f^* + w \samplesize{0} \right).
\end{equation}
\end{corollary}
\begin{proof}
Because $f(X_k) - f^* \ge 0$, the potential satisfies $V_k \defeq f(X_k) - f^* + w \samplesize{k} \ge w \samplesize{k}$ for all $k \ge 0$.
Taking total expectation and dividing the potential contraction $\E[V_k] \le \rho^k V_0$ by $w$ gives~\eqref{eq:pl_tau_linear_rate}.
\end{proof}

\begin{corollary}[Number of updates, PL functions]
\label{cor:updates_pl}
Under Assumptions~\ref{ass:smoothness}, \ref{ass:bounded_below} and~\ref{ass:pl_condition} and the hypotheses of Theorem~\ref{thm:pl_convergence}, and for $\varepsilon > 0$ let
\begin{equation*}
    K \defeq \inf\{k \in \N \mid f(X_k) - f^* \le \varepsilon\}.
\end{equation*}
Then
\begin{equation}
\label{eq:updates_pl}
    \E[K] \le \frac{1}{1-\rho} + \frac{\log\big((f(X_0) - f^* + w\samplesize{0})/\varepsilon\big)^+}{\log(1/\rho)}.
\end{equation}
In particular, the number of updates is $\mathcal{O}(\kappa\log(1/\varepsilon))$.
\end{corollary}
\begin{proof}
Let $V_0 \defeq f(X_0) - f^* + w\samplesize{0}$. Let $x \defeq \log(V_0/\varepsilon)^+/\log(1/\rho)$ and $k_0 \defeq \lceil x \rceil$, so that $\rho^k V_0/\varepsilon \le \rho^{k - x}$, with equality if $\varepsilon \le V_0$, and $\rho^{k-x} \ge 1$ exactly when $k \le x$. Then
\begin{align*}
    \E[K] &= \sum_{k \ge 0}\Prob(K > k) \le \sum_{k \ge 0}\Prob(V_k > \varepsilon) \le \sum_{k \ge 0}\min\Big(1, \rho^k\frac{V_0}{\varepsilon}\Big) \tag*{($f(X_k) - f^* \le V_k$, Markov, Theorem~\ref{thm:pl_convergence})} \\
    &\le k_0 + \frac{\rho^{k_0 - x}}{1-\rho} \le x + \frac{1}{1-\rho}. \tag*{($1 - \rho^\theta \ge \theta(1-\rho)$ for $\theta \defeq k_0 - x \in [0, 1]$)}
\end{align*}
Since $\log(1/\rho) \ge 1 - \rho$, the bound of Theorem~\ref{thm:pl_convergence} on $\rho$ gives
\begin{equation*}
    \E[K] \le \frac{\kappa}{(1-\gamma)(1-\sqrt{\gamma})}\big(1 + \log(V_0/\varepsilon)^+\big). \qedhere
\end{equation*}
\end{proof}

Under Assumption~\ref{ass:smoothness}, $\norm{Df(X_k)}^2 \le 2L(f(X_k) - f^*)$, so the first $k$ with $\norm{Df(X_k)}^2 \le \varepsilon$, the criterion of Corollary~\ref{cor:updates_smooth}, comes no later than $K$ with $\varepsilon/(2L)$ in place of $\varepsilon$, and~\eqref{eq:updates_pl} bounds it with that substitution; the same holds for the results of Section~\ref{sec:samples} under the \PL{} condition.

\begin{mbremark}[Misspecified variance bound]
\label{rem:misspecified}
If the batches of Algorithm~\ref{alg:retrospective_control}, realized as in Remark~\ref{rem:minibatch_realization}, are formed with an estimate $\hat\sigma^2$ of $\sigma^2$, the oracle variance is at most $\alpha\samplesize{k}$ with $\alpha \defeq \sigma^2/\hat\sigma^2$. The proof of Theorem~\ref{thm:pl_convergence} with $\E[\norm{G_k}^2 \mid \filt{k}] \le \norm{Df(X_k)}^2 + \alpha\samplesize{k}$ gives the first display of that proof with
\begin{equation*}
    \rho_\tau(w) = \frac{L\eta^2\alpha}{2w} + \frac{\gamma(1+\alpha)}{1+\gamma}.
\end{equation*}
Let $\alpha\gamma < 1$ and $\eta < 2(1-\alpha\gamma)/L$. At
\begin{equation*}
    w_0 \defeq \frac{L\eta^2\alpha(1+\gamma)}{2(1-\alpha\gamma)}, \qquad \rho_\tau(w_0) = 1 \quad \text{and} \quad \phi(w_0) = \eta - \frac{L\eta^2}{2(1-\alpha\gamma)} > 0,
\end{equation*}
so $\rho_f(w_0) < 1$; the root $w$ of $\rho_f = \rho_\tau$ therefore satisfies $w > w_0$ and $\rho = \rho_\tau(w) < 1$, and the potential contracts. For $\eta = \optstep$ the condition reads $\gamma(2\alpha - 1) < 1$. The threshold $\alpha\gamma < 1$ cannot be improved: if the variance equals $\alpha\samplesize{k}$ with $\alpha\gamma \ge 1$, then
\begin{equation*}
    \E[\samplesize{k+1} \mid \filt{k}] \ge \frac{\gamma(1+\alpha)}{1+\gamma}\samplesize{k} \ge \samplesize{k},
\end{equation*}
and the tolerance does not contract. Overestimation, $\alpha \le 1$, is always admissible: the oracle is then controlled with tolerance $\samplesize{k}$, all results hold unchanged, and in the sample counts of Corollaries~\ref{thm:samples_smooth} and~\ref{thm:samples_pl} the terms in $\sigma^2$ are multiplied by $1/\alpha$, since $\hat\sigma^2$ enters them linearly. In particular, batch sizes $B_k = \lceil c\,\sigma^2/\samplesize{k} \rceil$ with a constant $c > 0$, as used with a tuned constant by other methods~\cite{ji2020history}, give $\alpha = 1/c$, and the contraction holds for $c > \gamma$ and $\eta < 2(1 - \gamma/c)/L$.
\end{mbremark}

A natural question is why the convergence theory focuses on a step size derived in the limit where the \PL{} constant vanishes, given that explicit knowledge of the curvature lower bound permits a faster theoretical rate.
The reason is an asymmetry between the two constants.
The smoothness constant $L$ is a local quantity that could be estimated along the trajectory as the variance decreases, as in the line-search strategies of prior work~\cite{byrd2012sample}; the \PL{} constant $\mu$ is a global quantity tied to the infimum $f^*$, and can rarely be estimated on-line with guarantees.
A step size that depends only on $L$ and $\gamma$ keeps the method usable without a lower bound on the curvature, and Theorem~\ref{thm:pl_convergence} gives geometric contraction for every condition number.

The cost of this choice is small.
The contraction factor under the $\mu$-agnostic step size differs from the one under the best $\mu$-aware step size by at most $0.047$ for $\gamma \le 0.5$, the gap being largest for well-conditioned problems (Appendix~\ref{sec:appendix_weight_bounds} and Appendix~\ref{sec:exp_mu_stepsize_appendix}).
The number of updates in Corollary~\ref{cor:updates_pl} scales with $1/(1-\rho)$; in this measure the $\mu$-agnostic step size costs at most $25\%$ more updates at $\kappa = 1$ and less than $0.15\%$ more for $\kappa \ge 20$ (Figure~\ref{fig:mu_agnostic_gap} in Appendix~\ref{subsec:app_mu_stepsize}).
As $\gamma \to 0$, the bound on the contraction factor tends to $1 - 1/\kappa$, the rate of deterministic gradient descent with step size $1/L$.

\section{Adaptive Stopping}
\label{sec:adaptive_stopping}

In deterministic gradient descent the test $\norm{Df(X_k)}^2 \le \varepsilon$ proves the accuracy of the returned point, since the observed quantity is the one to be bounded; the test is a certificate, an object computed from the run that proves the required property for that run.
With a stochastic oracle no observed quantity has this property.
A certificate for a single run then requires either a noise model with tails, as in high-probability stopping rules and confidence sequences~\cite{aolaritei2025stopping,howard2021time}, or statistics of the whole trajectory that allow for the worst drift consistent with smoothness~\cite{pflug1990nonasymptotic}; such certificates are often loose enough that a fixed sample budget is used instead.
Other approaches return a randomly chosen iterate~\cite{ghadimi2013stochastic,davis2019stochastic} or rely on the optimality certificate that dual averaging carries by construction~\cite{nesterov2009primaldual}.

This section takes a different route: stopping rules whose guarantee is proved before the run and bounds the expected accuracy of the returned point.
Such a guarantee needs only the second-moment bound of Definition~\ref{def:controlled_oracle}, so it holds for every controlled oracle, and it remains valid conditionally on any $\sigma$-algebra with respect to which the noise of the run is independent, since the proofs use only the tower property over $(\filt{k})$.
The price is that the event that stops the method proves no accuracy for the run at hand.

Under the \PL{} condition the expected tolerance decays geometrically (Corollary~\ref{cor:pl_variance_vanishing}), so a test on the current tolerance alone suffices.

\subsection{Stopping Rules}
\label{subsec:stopping_rules}

For a target accuracy $\varepsilon > 0$, define the stopping rules
\begin{equation}
\label{eq:stopping_time_def}
    T(\varepsilon) \defeq \inf\big\{ k \in \N \mid \samplesize{k+1} \le \varepsilon \big\},
    \qquad
    \bar T(\varepsilon) \defeq \inf\Big\{ k \in \N \;\Big\vert\; \samplesize{k+1} \le \frac{\varepsilon}{(k+1)^2} \Big\}.
\end{equation}
The rule $T(\varepsilon)$ is the stopping rule of deterministic gradient descent, stop when the gradient is small, with $\samplesize{k+1}$ in place of $\norm{Df(X_k)}^2$.
The rule $\bar T(\varepsilon)$ pays for testing at every step with a threshold that decreases in $k$.
The rule $T(\varepsilon)$ stops earlier, and its guarantee grows with the expected number of tests; the guarantee of $\bar T(\varepsilon)$ is a constant multiple of $\varepsilon$.
Both guarantees are conservative in practice (Appendix~\ref{sec:exp_stopping_certificate_appendix}).
The thresholds are choices. Lemma~\ref{lem:threshold_certificate} below applies to every deterministic sequence of thresholds. A summable sequence of thresholds at most $\varepsilon$ gives the bound~\eqref{eq:decreasing_certificate} with $\pi^2/6$ replaced by the sum of the thresholds divided by $\varepsilon$, and the termination argument of Corollary~\ref{prop:termination} applies to every sequence that decays more slowly than $\rho^k$.

\subsection{Termination}
\label{subsec:stopping_termination}

Both rules stop almost surely, after the expected potential has reached the threshold and a geometric tail.

\begin{corollary}[Termination under PL]
\label{prop:termination}
Under Assumptions~\ref{ass:smoothness}, \ref{ass:bounded_below} and~\ref{ass:pl_condition} and the hypotheses of Theorem~\ref{thm:pl_convergence}, let $\varepsilon > 0$. Then
\begin{equation}
\label{eq:stopping_tails}
\begin{aligned}
    (\forall k \in \N) \quad \Prob\big(T(\varepsilon) > k\big) &\le \min\Big(1, \frac{\rho^{k+1}(f(X_0) - f^* + w\samplesize{0})}{w\varepsilon}\Big), \\
    \Prob\big(\bar T(\varepsilon) > k\big) &\le \min\Big(1, \frac{(k+1)^2\rho^{k+1}(f(X_0) - f^* + w\samplesize{0})}{w\varepsilon}\Big),
\end{aligned}
\end{equation}
both rules stop almost surely, and
\begin{align}
    \E[T(\varepsilon)] &\le \frac{\rho}{1-\rho} + \frac{\log\big((f(X_0) - f^* + w\samplesize{0})/(w\varepsilon)\big)^+}{\log(1/\rho)}, \label{eq:flat_T} \\
    \E[\bar T(\varepsilon)] &\le \frac{\sqrt\rho}{1-\sqrt\rho} + \frac{2\log\big(16(f(X_0) - f^* + w\samplesize{0})/(w\varepsilon e^2\log(1/\rho)^2)\big)^+}{\log(1/\rho)}. \label{eq:decreasing_T}
\end{align}
\end{corollary}
\begin{proof}
Let $V_0 \defeq f(X_0) - f^* + w\samplesize{0}$. Write $a \defeq V_0/(w\varepsilon)$.
Since $\{T(\varepsilon) > k\} \subseteq \{\samplesize{k+1} > \varepsilon\}$ and $\{\bar T(\varepsilon) > k\} \subseteq \{\samplesize{k+1} > \varepsilon/(k+1)^2\}$, Markov's inequality and Corollary~\ref{cor:pl_variance_vanishing} give~\eqref{eq:stopping_tails}.
Both bounds are summable over $k$, so both rules stop almost surely.
For the expectations,
\begin{align*}
    \E[T(\varepsilon)] = \sum_{k \ge 0}\Prob\big(T(\varepsilon) > k\big) &\le \sum_{j \ge 1}\min\big(1, \rho^j a\big) \tag*{(by~\eqref{eq:stopping_tails})} \\
    &\le \frac{\rho}{1-\rho} + \frac{\log(a)^+}{\log(1/\rho)}. \tag*{(as in the proof of Corollary~\ref{cor:updates_pl})}
\end{align*}
Since $\max_{x \ge 0} x e^{-cx} = 1/(ec)$ for $c > 0$,
\begin{align*}
    (\forall j \in \N) \quad j^2\rho^j a = \big(j\rho^{j/4}\big)^2\rho^{j/2}a &\le \frac{16}{e^2\log(1/\rho)^2}\,\big(\sqrt\rho\big)^j a, \tag*{($c = \log(1/\rho)/4$)}
\end{align*}
and the same argument with $\rho$ replaced by $\sqrt\rho$ and $a$ by $16a/(e^2\log(1/\rho)^2)$ gives~\eqref{eq:decreasing_T}.
\end{proof}

The second term of~\eqref{eq:flat_T} is the number of steps after which the bound $\rho^j V_0$ on the expected potential falls below $w\varepsilon$; the first is the mean length of a geometric tail in which each further step is needed with probability at most $\rho$.
The bound~\eqref{eq:decreasing_T} is of the same order in $V_0/(w\varepsilon)$, with a larger constant, since the threshold of $\bar T(\varepsilon)$ keeps decreasing while the tolerance approaches it; $e$ is Euler's number.

\subsection{Accuracy at Stopping}
\label{subsec:stopping_suboptimality}

Both guarantees follow from one bound, valid for any deterministic sequence of thresholds.

\begin{lemma}[Expected accuracy of a threshold rule]
\label{lem:threshold_certificate}
Let Assumption~\ref{ass:smoothness} hold, let $X_k$ and $\samplesize{k}$ be generated by Algorithm~\ref{alg:retrospective_control} with $\gamma \in (0, 1)$, let $(\varepsilon_k)_{k \in \N}$ be positive and deterministic, and let
\begin{equation*}
    S \defeq \inf\{k \in \N \mid \samplesize{k+1} \le \varepsilon_k\}
\end{equation*}
be finite almost surely; the rules $T(\varepsilon)$ and $\bar T(\varepsilon)$ of~\eqref{eq:stopping_time_def} are the cases $\varepsilon_k = \varepsilon$ and $\varepsilon_k = \varepsilon/(k+1)^2$. Then
\begin{equation}
\label{eq:threshold_certificate}
    \E\bs{ \norm{Df(X_S)}^2 } \le \frac{1+\gamma}{\gamma}\Bigg( \bigg( \sum_{k \ge 0}\varepsilon_k\Prob(S = k) \bigg)^{1/2} + \bigg( \sum_{k \ge 0}\varepsilon_k\Prob(S \ge k) \bigg)^{1/2} \Bigg)^2.
\end{equation}
\end{lemma}
\begin{proof}
Write $Df(X_k) = G_k - E_k$ with the oracle error $E_k$ of Lemma~\ref{lem:zero_correlation}. The update of $\samplesize{k+1}$ gives, on every outcome,
\begin{equation*}
    \norm{G_k}^2 \le \frac{1+\gamma}{\gamma}\samplesize{k+1},
    \qquad
    \samplesize{k} \le \frac{1+\gamma}{\gamma}\samplesize{k+1},
\end{equation*}
and $\samplesize{k+1} \le \varepsilon_k$ on $\{S = k\}$.
Hence $\{S = k\} \subseteq \mathcal{A}_k \defeq \{S \ge k\} \cap \{\samplesize{k} \le (1+\gamma)\varepsilon_k/\gamma\}$, and $\mathcal{A}_k \in \filt{k}$, since $\samplesize{k}$ and $\{S \ge k\}$ are determined by $\samplesize{1}, \dots, \samplesize{k}$.
For each $k$, the observed part is bounded by the test,
\begin{align*}
    \E\bs{ \norm{G_k}^2\ind\{S = k\} } &\le \frac{1+\gamma}{\gamma}\E\bs{ \samplesize{k+1}\ind\{S = k\} } \tag*{(bound on $\norm{G_k}^2$ above)} \\
    &\le \frac{1+\gamma}{\gamma}\varepsilon_k\Prob(S = k), \tag*{($\samplesize{k+1} \le \varepsilon_k$ on $\{S = k\}$)}
\end{align*}
and the error by the oracle,
\begin{align*}
    \E\bs{ \norm{E_k}^2\ind\{S = k\} } &\le \E\bs{ \norm{E_k}^2\ind\{\mathcal{A}_k\} } \tag*{($\{S = k\} \subseteq \mathcal{A}_k$)} \\
    &= \E\bs{ \ind\{\mathcal{A}_k\}\,\E[\norm{E_k}^2 \mid \filt{k}] } \tag*{($\mathcal{A}_k \in \filt{k}$)} \\
    &\le \E\bs{ \ind\{\mathcal{A}_k\}\,\samplesize{k} } \tag*{(Lemma~\ref{lem:zero_correlation})} \\
    &\le \frac{1+\gamma}{\gamma}\varepsilon_k\Prob(S \ge k). \tag*{(definition of $\mathcal{A}_k$, $\mathcal{A}_k \subseteq \{S \ge k\}$)}
\end{align*}
Summing over the partition $\{S = k\}_{k \in \N}$ of $\{S < \infty\}$ (Tonelli's theorem) bounds $\E[\norm{G_S}^2]$ and $\E[\norm{E_S}^2]$ by the two sums in~\eqref{eq:threshold_certificate}, times $(1+\gamma)/\gamma$, and the triangle inequality in $L^2$,
\begin{equation*}
    \E\bs{ \norm{Df(X_S)}^2 }^{1/2} \le \E\bs{ \norm{G_S}^2 }^{1/2} + \E\bs{ \norm{E_S}^2 }^{1/2},
\end{equation*}
gives~\eqref{eq:threshold_certificate}.
\end{proof}

\begin{theorem}[Expected accuracy at stopping]
\label{thm:adaptive_stopping}
\label{cor:adaptive_stopping_pl}
Under Assumptions~\ref{ass:smoothness}, \ref{ass:bounded_below} and~\ref{ass:pl_condition} and the hypotheses of Theorem~\ref{thm:pl_convergence}, let $\varepsilon > 0$. Then
\begin{align}
    \E\bs{ \norm{Df(X_{T(\varepsilon)})}^2 } &\le \frac{1+\gamma}{\gamma}\bigg(1 + \sqrt{\frac{1}{1-\rho} + \frac{\log\big((f(X_0) - f^* + w\samplesize{0})/(w\varepsilon)\big)^+}{\log(1/\rho)}}\,\bigg)^2\varepsilon, \label{eq:flat_certificate} \\
    \E\bs{ \norm{Df(X_{\bar T(\varepsilon)})}^2 } &\le \frac{1+\gamma}{\gamma}\Big(1 + \sqrt{\pi^2/6}\Big)^2\varepsilon, \label{eq:decreasing_certificate}
\end{align}
and $\E[f(X_S) - f^*]$ is at most the corresponding bound divided by $2\mu$, for $S = T(\varepsilon)$ and $S = \bar T(\varepsilon)$.
\end{theorem}
\begin{proof}
Both rules stop almost surely (Corollary~\ref{prop:termination}), so Lemma~\ref{lem:threshold_certificate} applies. For $\varepsilon_k = \varepsilon$,
\begin{align*}
    \E\bs{ \norm{Df(X_{T(\varepsilon)})}^2 } &\le \frac{1+\gamma}{\gamma}\Bigg( \bigg( \varepsilon\sum_{k \ge 0}\Prob\big(T(\varepsilon) = k\big) \bigg)^{1/2} + \bigg( \varepsilon\sum_{k \ge 0}\Prob\big(T(\varepsilon) \ge k\big) \bigg)^{1/2} \Bigg)^2 \tag*{(Lemma~\ref{lem:threshold_certificate})} \\
    &= \frac{1+\gamma}{\gamma}\Big(1 + \sqrt{1 + \E[T(\varepsilon)]}\Big)^2\varepsilon, \tag*{($T(\varepsilon) < \infty$ a.s., tail-sum formula)}
\end{align*}
and by~\eqref{eq:flat_T} and $1 + \rho/(1-\rho) = 1/(1-\rho)$,
\begin{equation*}
    1 + \E[T(\varepsilon)] \le \frac{1}{1-\rho} + \frac{\log\big((f(X_0) - f^* + w\samplesize{0})/(w\varepsilon)\big)^+}{\log(1/\rho)},
\end{equation*}
which gives~\eqref{eq:flat_certificate}. For $\varepsilon_k = \varepsilon/(k+1)^2$,
\begin{align*}
    \E\bs{ \norm{Df(X_{\bar T(\varepsilon)})}^2 } &\le \frac{1+\gamma}{\gamma}\Bigg( \bigg( \varepsilon\sum_{k \ge 0}\frac{\Prob(\bar T(\varepsilon) = k)}{(k+1)^2} \bigg)^{1/2} + \bigg( \varepsilon\sum_{k \ge 0}\frac{\Prob(\bar T(\varepsilon) \ge k)}{(k+1)^2} \bigg)^{1/2} \Bigg)^2 \tag*{(Lemma~\ref{lem:threshold_certificate})} \\
    &\le \frac{1+\gamma}{\gamma}\Big(1 + \sqrt{\pi^2/6}\Big)^2\varepsilon, \tag*{($\Prob \le 1$, $\textstyle\sum_{k \ge 1} 1/k^2 = \pi^2/6$)}
\end{align*}
which is~\eqref{eq:decreasing_certificate}.
Under Assumption~\ref{ass:pl_condition}, $f(X_k) - f^* \le \norm{Df(X_k)}^2/(2\mu)$ for every $k$, which gives the bounds on $\E[f(X_S) - f^*]$.
\end{proof}

The bound~\eqref{eq:flat_certificate} pays for testing at every step: the term under the square root bounds $1 + \E[T(\varepsilon)]$, the expected number of tests, so the bound is of order $\varepsilon\log(1/\varepsilon)$ and grows with $\kappa$ through $1/\log(1/\rho)$ and with the initial gap through $f(X_0) - f^* + w\samplesize{0}$. The rule $\bar T(\varepsilon)$ pays with a threshold that decreases, and its bound~\eqref{eq:decreasing_certificate} is a fixed multiple of $\varepsilon$.
Setting $\varepsilon$ for a prescribed accuracy with $T(\varepsilon)$ therefore requires bounds on $\kappa$ and on the initial gap; with $\bar T(\varepsilon)$ it requires neither.
The rule $\bar T(\varepsilon)$ pays instead in requested precision (Proposition~\ref{prop:stopping_cost}).

\section{Oracle Complexity}
\label{sec:samples}

\subsection{Precision as Cost}
\label{subsec:precision_cost}

The reciprocal $1/\samplesize{k}$ is the precision requested from the oracle at step $k$. Precision is the natural measure of the cost of an oracle call, because by repeating the calls of any oracle a different oracle can be constructed whose cost is at most of the order of $1/\tau$. Let $c(\tau)$ be the cost characteristic of an oracle, the cost of a call with tolerance $\tau$. Averaging $n$ independent calls with tolerance $t$ gives a call with tolerance $t/n$, so the oracle realizes the cost characteristic
\begin{equation*}
    \bar c(\tau) \defeq \inf\big\{ n\, c(t) \;\big\vert\; n \in \N_{\ge 1},\ t > 0,\ t/n \le \tau \big\} \le c(\tau).
\end{equation*}
For a reference tolerance $\bar\tau \ge \tau$, the choice $t = \bar\tau$ and $n = \lceil \bar\tau/\tau \rceil$ gives
\begin{equation*}
    \bar c(\tau) \le \Big\lceil \frac{\bar\tau}{\tau} \Big\rceil c(\bar\tau) \le 2\,\frac{\bar\tau}{\tau}\,c(\bar\tau), \qquad \text{that is,} \qquad \tau\,\bar c(\tau) \le 2\,\bar\tau\,c(\bar\tau).
\end{equation*}
Whatever $c$ is, below any reference tolerance the cost characteristic $\bar c$ grows at most in proportion to the precision $1/\tau$, and a call with tolerance $\tau \le \bar\tau$ costs at most $c(\bar\tau) + c(\bar\tau)\bar\tau/\tau$. Conversely, if the estimates are built from independent observations of a regular parametric family indexed by the gradient, with Fisher information $I(x)$ per observation, the Cram\'er--Rao inequality~\cite{lehmann1998theory} shows that an unbiased estimate $G$ of $Df(x)$ with $\E[\norm{G - Df(x)}^2] \le \tau$ requires
\begin{equation*}
    n \ge \frac{\operatorname{tr}\big(I(x)^{-1}\big)}{\tau}
\end{equation*}
observations; for Gaussian observations with covariance $\Gamma$, $\operatorname{tr}(I(x)^{-1}) = \operatorname{tr}\Gamma = \sigma^2$, and the mini-batch mean attains this bound.
For a realization whose call with tolerance $\tau$ costs at most $a + b/\tau$, the expected cost is at most $a$ times the expected number of calls plus $b$ times the expected total precision.
This section bounds the expected total precision, counted up to three kinds of steps: until a prescribed accuracy is first reached (Section~\ref{subsec:precision_accuracy}), up to every fixed step, jointly with the error (Section~\ref{subsec:error_precision}), and until a stopping rule of Section~\ref{sec:adaptive_stopping} stops (Section~\ref{subsec:precision_stopping}).
The first two counts rest on a bound on the expected inverse tolerance (Section~\ref{subsec:inverse_tolerance}); the third rests on a bound that holds on every path.

\mb{For the mini-batch realization of Remark~\ref{rem:minibatch_realization}, $B_k = \lceil \sigma^2/\samplesize{k} \rceil \le 1 + \sigma^2/\samplesize{k}$, so the number of samples drawn before $K$ satisfies
\begin{equation}
\label{eq:sample_count}
    \sum_{k < K} B_k \le K + \sigma^2\sum_{k < K}\frac{1}{\samplesize{k}},
\end{equation}
where the term $K$ counts the rounding of batch sizes to integers.}

\subsection{Inverse Tolerance}
\label{subsec:inverse_tolerance}

Corollary~\ref{cor:pl_variance_vanishing} bounds the expected tolerance. By Jensen's inequality this gives only a lower bound on the expected inverse tolerance, while the precision requires an upper bound. The upper bound follows from the inertia term $\samplesize{k}$ in the update
\begin{equation*}
    \samplesize{k+1} = \frac{\gamma}{1+\gamma}\big(\norm{G_k}^2 + \samplesize{k}\big).
\end{equation*}

\begin{lemma}[Inverse tolerance]
\label{lem:inverse}
Let $X_k$ and $\samplesize{k}$ be generated by Algorithm~\ref{alg:retrospective_control}. Then
\begin{equation}
\label{eq:inverse_tolerance}
    (\forall k \in \N) \quad \E\bs{ \frac{1}{\samplesize{k+1}} \;\middle\vert\; \filt{k} } \le \frac{2}{\frac{\gamma}{1+\gamma}\big(\norm{Df(X_k)}^2 + 2\samplesize{k}\big)} \le \frac{2}{\E[\samplesize{k+1} \mid \filt{k}]},
\end{equation}
and the constant $2$ is attained.
\end{lemma}
\begin{proof}
For all $x, v \in \R^d$ and $\tau > 0$, by the Cauchy--Schwarz inequality,
\begin{equation*}
    \big(\norm{x}^2 + \tau\big)\big(\norm{v - x}^2 + \tau\big) = \tau\norm{v}^2 + \big(\inner{x}{v - x} - \tau\big)^2 + \norm{x}^2\norm{v - x}^2 - \inner{x}{v - x}^2 \ge \tau\norm{v}^2.
\end{equation*}
Let $g \defeq Df(X_k) \neq 0$ and $v \defeq \lambda g$ with $\lambda \defeq (\norm{g}^2 + 2\samplesize{k})/\norm{g}^2$, both $\filt{k}$-measurable. Then
\begin{align*}
    \E\bs{ \frac{1}{\samplesize{k+1}} \;\middle\vert\; \filt{k} }
    &= \frac{1+\gamma}{\gamma}\,\E\bs{ \frac{1}{\norm{G_k}^2 + \samplesize{k}} \;\middle\vert\; \filt{k} } \tag*{(update of $\samplesize{k+1}$)} \\
    &\le \frac{1+\gamma}{\gamma}\,\frac{\E[\norm{v - G_k}^2 \mid \filt{k}] + \samplesize{k}}{\samplesize{k}\norm{v}^2} \tag*{(above with $x = G_k$, $\tau = \samplesize{k}$)} \\
    &\le \frac{1+\gamma}{\gamma}\,\frac{\norm{v - g}^2 + 2\samplesize{k}}{\samplesize{k}\norm{v}^2} \tag*{(Lemma~\ref{lem:zero_correlation})} \\
    &= \frac{1+\gamma}{\gamma}\,\frac{(\lambda - 1)^2\norm{g}^2 + 2\samplesize{k}}{\samplesize{k}\lambda^2\norm{g}^2}
    = \frac{1+\gamma}{\gamma}\,\frac{2\samplesize{k}\lambda}{\samplesize{k}\lambda^2\norm{g}^2} \tag*{($\lambda - 1 = 2\samplesize{k}/\norm{g}^2$)} \\
    &= \frac{2(1+\gamma)}{\gamma\big(\norm{g}^2 + 2\samplesize{k}\big)} \\
    &\le \frac{2}{\E[\samplesize{k+1} \mid \filt{k}]}.\tag*{(Lemma~\ref{lem:zero_correlation})}
\end{align*}
If $Df(X_k) = 0$, both bounds follow from $\samplesize{k+1} \ge \gamma\samplesize{k}/(1+\gamma)$. Equality holds when, given $\filt{k}$, $G_k$ takes the two points $x$ of the segment $[0, v]$ with $\norm{x}\norm{v - x} = \samplesize{k}$.
\end{proof}

Together with Jensen's inequality, \eqref{eq:inverse_tolerance} gives
\begin{equation*}
    \frac{1}{\E[\samplesize{k+1} \mid \filt{k}]} \le \E\bs{ \frac{1}{\samplesize{k+1}} \;\middle\vert\; \filt{k} } \le \frac{2}{\E[\samplesize{k+1} \mid \filt{k}]}.
\end{equation*}
One step at a time, the expected inverse tolerance is within a factor $2$ of the inverse of the expected tolerance.

\subsection{Cost to Reach an Accuracy}
\label{subsec:precision_accuracy}
\label{subsec:precision_smooth}
\label{subsec:precision_pl}

Let $K$ be the first step at which a prescribed accuracy $\varepsilon$ is reached: $\norm{Df(X_k)}^2 \le \varepsilon$ for smooth functions, $f(X_k) - f^* \le \varepsilon$ for \PL{} functions. The step $K$ is not observable; it measures the cost of the method, as in the analyses of adaptive methods~\cite{blanchet2019convergence,jin2024sample}, and Section~\ref{subsec:precision_stopping} counts until an observable rule stops.

\begin{theorem}[Requested precision, smooth functions]
\label{thm:precision_smooth}
Under Assumptions~\ref{ass:smoothness} and~\ref{ass:bounded_below} and the hypotheses of Theorem~\ref{thm:composite_descent}, for $\varepsilon > 0$ let
\begin{equation*}
    K \defeq \inf\{k \in \N \mid \norm{Df(X_k)}^2 \le \varepsilon\}.
\end{equation*}
Then
\begin{equation}
\label{eq:precision_smooth}
    \E\Big[\sum_{k < K}\frac{1}{\samplesize{k}}\Big] \le \frac{1}{\samplesize{0}} + \frac{2(1+\gamma)}{\gamma\varepsilon}\,\frac{2L(f(X_0) - f^*) + (1 - \gamma^2)\samplesize{0}}{(1-\gamma)\varepsilon}.
\end{equation}
\end{theorem}
\begin{proof}
The event $\{k < K\}$ is in $\filt{k}$, and $\norm{Df(X_k)}^2 > \varepsilon$ on it. Hence
\begin{align*}
    \E\Big[\sum_{k < K}\frac{1}{\samplesize{k}}\Big] &\le \frac{1}{\samplesize{0}} + \sum_{k \ge 0}\E\bs{ \frac{\ind\{k + 1 < K\}}{\samplesize{k+1}} } \tag*{(Tonelli)} \\
    &\le \frac{1}{\samplesize{0}} + \sum_{k \ge 0}\E\bs{ \ind\{k < K\}\,\E\bs{ \frac{1}{\samplesize{k+1}} \;\middle\vert\; \filt{k} } } \tag*{($\{k+1 < K\} \subseteq \{k < K\} \in \filt{k}$, tower)} \\
    &\le \frac{1}{\samplesize{0}} + \frac{2(1+\gamma)}{\gamma}\sum_{k \ge 0}\E\bs{ \frac{\ind\{k < K\}}{\norm{Df(X_k)}^2 + 2\samplesize{k}} } \tag*{(Lemma~\ref{lem:inverse})} \\
    &\le \frac{1}{\samplesize{0}} + \frac{2(1+\gamma)}{\gamma\varepsilon}\sum_{k \ge 0}\Prob(K > k) \tag*{($\norm{Df(X_k)}^2 > \varepsilon$ on $\{k < K\}$)} \\
    &= \frac{1}{\samplesize{0}} + \frac{2(1+\gamma)}{\gamma\varepsilon}\,\E[K], \tag*{(tail-sum formula)}
\end{align*}
and the bound of Corollary~\ref{cor:updates_smooth} on $\E[K]$ gives~\eqref{eq:precision_smooth}.
\end{proof}

\mb{\begin{mbcorollary}[Sample complexity, smooth functions]
\label{thm:samples_smooth}
Under Assumptions~\ref{ass:smoothness} and~\ref{ass:bounded_below} and with the hypotheses and notation of Theorem~\ref{thm:precision_smooth}, let the oracle be realized with batch sizes $B_k = \lceil \sigma^2/\samplesize{k} \rceil$. Then
\begin{equation}
\label{eq:samples_smooth_N}
    \E\Big[\sum_{k < K} B_k\Big] \le \frac{\sigma^2}{\samplesize{0}} + \left( 1 + \frac{2(1+\gamma)\sigma^2}{\gamma\varepsilon} \right)\frac{2L(f(X_0) - f^*) + (1 - \gamma^2)\samplesize{0}}{(1-\gamma)\varepsilon}.
\end{equation}
\end{mbcorollary}
\begin{proof}
By~\eqref{eq:sample_count}, $\E\big[\sum_{k < K} B_k\big]$ $\le \E[K] + \sigma^2\E\big[\sum_{k < K} 1/\samplesize{k}\big]$; Theorem~\ref{thm:precision_smooth} and Corollary~\ref{cor:updates_smooth} bound the two terms.
\end{proof}

The sample count has the order of the lower bound for stochastic first-order methods~\cite{arjevani2023lower},
\begin{equation*}
    \frac{L\sigma^2(f(X_0) - f^*)}{\varepsilon^2},
\end{equation*}
up to the term in $\samplesize{0}$ and constants depending on $\gamma$. Neither $\varepsilon$ nor a batch schedule enters the algorithm, so one run attains this order and the number of updates of Corollary~\ref{cor:updates_smooth} for every $\varepsilon$. {The factor $(1+\gamma)/(\gamma(1-\gamma))$ of the bound is smallest at $\gamma = \sqrt2 - 1$. This is the minimum of the bound, not of the sample count: in simulations on quadratics the sample count behaves like $1/\gamma$ and the number of updates like $1/(1-\gamma)$, so $\gamma$ trades updates against samples, and a smaller $\gamma$ gives fewer updates and more samples.}}

For \PL{} functions the cost to reach the accuracy is of order $1/\varepsilon$; the proof of Theorem~\ref{thm:precision_smooth} charges $1/\varepsilon$ to each of the $\E[K]$ steps, and the proof below does not.

\begin{theorem}[Requested precision, PL functions]
\label{thm:precision_pl}
Under Assumptions~\ref{ass:smoothness}, \ref{ass:bounded_below} and~\ref{ass:pl_condition} and the hypotheses of Theorem~\ref{thm:pl_convergence}, let $c \defeq \max(1, \mu w)$, and for $\varepsilon > 0$ let
\begin{equation*}
    K \defeq \inf\{k \in \N \mid f(X_k) - f^* \le \varepsilon\}.
\end{equation*}
Then
\begin{equation}
\label{eq:precision_pl}
    \E\Big[\sum_{k < K}\frac{1}{\samplesize{k}}\Big] \le \frac{1}{\samplesize{0}} + \frac{2c(1+\gamma)(1+\rho)}{\gamma\mu(1-\rho)\varepsilon}.
\end{equation}
\end{theorem}
\begin{proof}
Let $V_k \defeq f(X_k) - f^* + w\samplesize{k}$ be the potential of the proof of Theorem~\ref{thm:pl_convergence}. The event $\{k < K\}$ is in $\filt{k}$, and $V_k \ge f(X_k) - f^* > \varepsilon$ on it. As in the proof of Theorem~\ref{thm:precision_smooth},
\begin{align*}
    \E\Big[\sum_{k < K}\frac{1}{\samplesize{k}}\Big] &\le \frac{1}{\samplesize{0}} + \frac{2(1+\gamma)}{\gamma}\sum_{k \ge 0}\E\bs{ \frac{\ind\{k < K\}}{\norm{Df(X_k)}^2 + 2\samplesize{k}} } \tag*{(Lemma~\ref{lem:inverse})} \\
    &\le \frac{1}{\samplesize{0}} + \frac{c(1+\gamma)}{\gamma\mu}\,\E\Big[\sum_{k \ge 0}\frac{\ind\{V_k > \varepsilon\}}{V_k}\Big]. \tag*{(Assumption~\ref{ass:pl_condition}, $\mu w \le c$, $1 \le c$)}
\end{align*}
The last sum is bounded by a drift argument~\cite[Section~14.2]{meyn2009markov} with the function $v \mapsto 1/(v + \varepsilon)$. For $v > \varepsilon$, since $\rho v + \varepsilon \le (1+\rho)v$ and $v + \varepsilon \le 2v$,
\begin{equation*}
    \frac{1}{\rho v + \varepsilon} - \frac{1}{v + \varepsilon} = \frac{(1-\rho)v}{(\rho v + \varepsilon)(v + \varepsilon)} \ge \frac{1-\rho}{2(1+\rho)v}.
\end{equation*}
With the contraction $\E[V_{k+1} \mid \filt{k}] \le \rho V_k$ of the proof of Theorem~\ref{thm:pl_convergence},
\begin{align*}
    \E\bs{ \frac{1}{V_{k+1} + \varepsilon} \;\middle\vert\; \filt{k} } &\ge \frac{1}{\E[V_{k+1} \mid \filt{k}] + \varepsilon} \tag*{(Jensen, $v \mapsto 1/(v + \varepsilon)$ convex)} \\
    &\ge \frac{1}{\rho V_k + \varepsilon} \tag*{(contraction)} \\
    &\ge \frac{1}{V_k + \varepsilon} + \frac{1-\rho}{2(1+\rho)}\,\frac{\ind\{V_k > \varepsilon\}}{V_k}. \tag*{(above if $V_k > \varepsilon$, $\rho \le 1$ otherwise)}
\end{align*}
Taking expectations and summing over $k < n$,
\begin{equation*}
    \frac{1-\rho}{2(1+\rho)}\,\E\Big[\sum_{k < n}\frac{\ind\{V_k > \varepsilon\}}{V_k}\Big] \le \E\bs{ \frac{1}{V_n + \varepsilon} } - \frac{1}{V_0 + \varepsilon} \le \frac{1}{\varepsilon},
\end{equation*}
and letting $n \to \infty$ gives~\eqref{eq:precision_pl}.
\end{proof}

\mb{\begin{mbcorollary}[Sample complexity, PL functions]
\label{thm:samples_pl}
Under Assumptions~\ref{ass:smoothness}, \ref{ass:bounded_below} and~\ref{ass:pl_condition} and with the hypotheses and notation of Theorem~\ref{thm:precision_pl}, let $\varepsilon > 0$, and let the oracle be realized with batch sizes $B_k = \lceil \sigma^2/\samplesize{k} \rceil$. Then
\begin{equation}
\label{eq:samples_pl_N}
    \E\Big[\sum_{k < K} B_k\Big] \le \frac{\sigma^2}{\samplesize{0}} + \frac{1}{1-\rho}\Big(1 + \frac{2c(1+\gamma)(1+\rho)\sigma^2}{\gamma\mu\varepsilon}\Big) + \frac{\log\big((f(X_0) - f^* + w\samplesize{0})/\varepsilon\big)^+}{\log(1/\rho)}.
\end{equation}
\end{mbcorollary}
\begin{proof}
By~\eqref{eq:sample_count}, $\E\big[\sum_{k < K} B_k\big]$ $\le \E[K] + \sigma^2\E\big[\sum_{k < K} 1/\samplesize{k}\big]$; Corollary~\ref{cor:updates_pl} and Theorem~\ref{thm:precision_pl} bound the two terms.
\end{proof}

By Theorem~\ref{thm:pl_convergence}, $1/(1-\rho) \le \kappa/((1-\gamma)(1-\sqrt{\gamma}))$, so the sample count is
\begin{equation*}
    \mathcal{O}\Big(\frac{\kappa\sigma^2}{\mu\varepsilon}\Big),
\end{equation*}
with the $\mathcal{O}(\kappa\log(1/\varepsilon))$ updates of Corollary~\ref{cor:updates_pl}.
This is the order of SGD with step sizes tuned to the strong-convexity constant~\cite[Thm.~4.7]{bottou2018optimization}, which requires a step-size parameter above a quantity inversely proportional to that constant; here the step size does not depend on $\mu$. It also matches the order $\mathcal{O}(1/\varepsilon)$ of the total cost proved for the norm test under the exact test condition~\cite{byrd2012sample}, here for the algorithm as run. The factor $\kappa$ is not removed: the batch is set by $\norm{G_k}^2$, which under Assumption~\ref{ass:pl_condition} alone can be as small as $2\mu(f(X_k) - f^*)$. No tail assumption beyond the variance bound, no schedule and no lower bound on $B_k$ are used.}

\subsection{Error--Cost Product}
\label{subsec:error_precision}

The bounds of Section~\ref{subsec:precision_accuracy} count until the accuracy is first reached. A bound at every step relates the error to the precision requested so far, the form in which the guarantees of SGD at a fixed number of samples are stated. It is given for \PL{} functions; for smooth functions such guarantees are usually stated for a randomly chosen or the best iterate~\cite{ghadimi2013stochastic}.

\begin{theorem}[Error and requested precision, PL functions]
\label{thm:error_precision_pl}
Under Assumptions~\ref{ass:smoothness}, \ref{ass:bounded_below} and~\ref{ass:pl_condition} and the hypotheses of Theorem~\ref{thm:pl_convergence}. Then
\begin{equation}
\label{eq:error_precision_pl}
    (\forall k \in \N) \quad \E\Big[\big(f(X_k) - f^*\big)\sum_{l \le k}\frac{1}{\samplesize{l}}\Big] \le \rho^k\frac{f(X_0) - f^* + w\samplesize{0}}{\samplesize{0}} + \frac{1}{\mu(1-\rho)}\Big(\mu w + \frac{(1+\gamma)\big(2 + (1-\gamma)^2\big)}{\gamma}\Big).
\end{equation}
\end{theorem}
\begin{proof}
Let $V_k \defeq f(X_k) - f^* + w\samplesize{k}$ be the potential of the proof of Theorem~\ref{thm:pl_convergence}. By the assumptions and the step $X_{k+1} - X_k = -\eta G_k$ with $L\eta = 1 - \gamma$,
\begin{align*}
    f(X_{k+1}) - f^* &\le \frac{\norm{Df(X_{k+1})}^2}{2\mu} \tag*{(Assumption~\ref{ass:pl_condition})} \\
    &\le \frac{\big(\norm{Df(X_k)} + (1-\gamma)\norm{G_k}\big)^2}{2\mu} \tag*{(Assumption~\ref{ass:smoothness})} \\
    &\le \frac{\norm{Df(X_k)}^2 + (1-\gamma)^2\norm{G_k}^2}{\mu}. \tag*{($(a+b)^2 \le 2a^2 + 2b^2$)}
\end{align*}
Dividing by $\samplesize{k+1}$ and adding $w$,
\begin{align*}
    \E\bs{ \frac{V_{k+1}}{\samplesize{k+1}} \;\middle\vert\; \filt{k} }
    &\le w + \frac{1}{\mu}\Big(\norm{Df(X_k)}^2\,\E\bs{ \frac{1}{\samplesize{k+1}} \;\middle\vert\; \filt{k} } + \frac{(1-\gamma)^2(1+\gamma)}{\gamma}\Big) \tag*{($\samplesize{k+1} \ge \frac{\gamma}{1+\gamma}\norm{G_k}^2$)} \\
    &\le w + \frac{1+\gamma}{\gamma\mu}\Big(\frac{2\norm{Df(X_k)}^2}{\norm{Df(X_k)}^2 + 2\samplesize{k}} + (1-\gamma)^2\Big) \tag*{(Lemma~\ref{lem:inverse})} \\
    &\le w + \frac{(1+\gamma)\big(2 + (1-\gamma)^2\big)}{\gamma\mu}.
\end{align*}
Denote the last bound by $b$. The sum $\sum_{l \le k} 1/\samplesize{l}$ is $\filt{k}$-measurable, so
\begin{align*}
    \E\Big[V_{k+1}\sum_{l \le k+1}\frac{1}{\samplesize{l}} \;\Big\vert\; \filt{k}\Big]
    &= \E[V_{k+1} \mid \filt{k}]\sum_{l \le k}\frac{1}{\samplesize{l}} + \E\bs{ \frac{V_{k+1}}{\samplesize{k+1}} \;\middle\vert\; \filt{k} } \\
    &\le \rho V_k\sum_{l \le k}\frac{1}{\samplesize{l}} + b. \tag*{(proof of Theorem~\ref{thm:pl_convergence}, above)}
\end{align*}
Taking expectations and iterating from $V_0/\samplesize{0}$,
\begin{equation*}
    \E\Big[V_k\sum_{l \le k}\frac{1}{\samplesize{l}}\Big] \le \rho^k\frac{V_0}{\samplesize{0}} + \frac{b}{1-\rho},
\end{equation*}
and $f(X_k) - f^* \le V_k$ gives~\eqref{eq:error_precision_pl}.
\end{proof}

\mb{For SGD with one sample per step, the classical guarantee at a fixed step is $\E[f(x_n)] - f^* = \mathcal{O}(\kappa\sigma^2/(\mu n))$ after $n$ samples~\cite[Thm.~4.7]{bottou2018optimization}, so the product of the error and the number of samples stays bounded. Measuring the error against the total work is also the notion of efficiency of sampled recursions in~\cite{pasupathy2018sampling}, there for prescribed sample sizes. For SP-SGD the work up to a step is random, and the analogue is a bound on the expected product.

\begin{mbcorollary}[Error and samples, PL functions]
\label{cor:error_samples_pl}
Under Assumptions~\ref{ass:smoothness}, \ref{ass:bounded_below} and~\ref{ass:pl_condition} and the hypotheses of Theorem~\ref{thm:error_precision_pl}, let the oracle be realized with batch sizes $B_k = \lceil \sigma^2/\samplesize{k} \rceil$. Then, with the sum counting the samples drawn up to step $k$, including the batch of step $k$,
\begin{equation}
\label{eq:error_samples_pl}
    (\forall k \in \N) \quad \E\Big[\big(f(X_k) - f^*\big)\sum_{l \le k} B_l\Big] \le \Big(\frac{1}{1-\rho} + \frac{\sigma^2\rho^k}{\samplesize{0}}\Big)\big(f(X_0) - f^* + w\samplesize{0}\big) + \frac{\sigma^2}{\mu(1-\rho)}\Big(\mu w + \frac{(1+\gamma)\big(2 + (1-\gamma)^2\big)}{\gamma}\Big).
\end{equation}
\end{mbcorollary}
\begin{proof}
Let $V_0 \defeq f(X_0) - f^* + w\samplesize{0}$. Then
\begin{align*}
    \E\Big[\big(f(X_k) - f^*\big)\sum_{l \le k} B_l\Big] &\le (k+1)\E\big[f(X_k) - f^*\big] + \sigma^2\,\E\Big[\big(f(X_k) - f^*\big)\sum_{l \le k}\frac{1}{\samplesize{l}}\Big] \tag*{($B_l \le 1 + \sigma^2/\samplesize{l}$)} \\
    &\le (k+1)\rho^k V_0 + \sigma^2\,\E\Big[\big(f(X_k) - f^*\big)\sum_{l \le k}\frac{1}{\samplesize{l}}\Big] \tag*{(Theorem~\ref{thm:pl_convergence})} \\
    &\le \frac{V_0}{1-\rho} + \sigma^2\,\E\Big[\big(f(X_k) - f^*\big)\sum_{l \le k}\frac{1}{\samplesize{l}}\Big], \tag*{($(k+1)\rho^k \le \sum_{l \le k}\rho^l$)}
\end{align*}
and Theorem~\ref{thm:error_precision_pl} bounds the last expectation.
\end{proof}

By Theorem~\ref{thm:pl_convergence} and $\mu w \le c$, the last term of~\eqref{eq:error_samples_pl} is $\mathcal{O}(\kappa\sigma^2/\mu)$, the constant of SGD with step sizes tuned to $\mu$, with the step size of SP-SGD independent of $\mu$. By Markov's inequality, the product of $f(X_k) - f^*$ and the number of samples drawn up to step $k$ is bounded in probability uniformly in $k$: the error decreases as one over the number of samples drawn, the efficient rate in the sense of~\cite{pasupathy2018sampling}.}

\subsection{Cost of the Stopping Rules}
\label{subsec:precision_stopping}

The stopping rules~\eqref{eq:stopping_time_def} are analysed under the \PL{} condition (Section~\ref{sec:adaptive_stopping}). Before a rule stops, each tolerance exceeds the threshold of its step, so each requested precision $1/\samplesize{k}$ is at most the inverse of that threshold. On every path this bounds the total requested precision by a function of the stopping time, and the tails~\eqref{eq:stopping_tails} bound its expectation, without Lemma~\ref{lem:inverse}.

\begin{proposition}[Requested precision, stopping rules]
\label{prop:stopping_cost}
Under Assumptions~\ref{ass:smoothness}, \ref{ass:bounded_below} and~\ref{ass:pl_condition} and the hypotheses of Theorem~\ref{thm:pl_convergence}, let $\varepsilon > 0$. Then the expected precision requested until the rules~\eqref{eq:stopping_time_def} stop satisfies
\begin{align}
    \E\Big[\sum_{k=0}^{T(\varepsilon)}\frac{1}{\samplesize{k}}\Big] &\le \frac{1}{\samplesize{0}} + \frac{1}{\varepsilon}\sum_{k \ge 0}\min\Big(1, \frac{\rho^{k+1}(f(X_0) - f^* + w\samplesize{0})}{w\varepsilon}\Big), \label{eq:flat_cost} \\
    \E\Big[\sum_{k=0}^{\bar T(\varepsilon)}\frac{1}{\samplesize{k}}\Big] &\le \frac{1}{\samplesize{0}} + \frac{1}{\varepsilon}\sum_{k \ge 0}(k+1)^2\min\Big(1, \frac{(k+1)^2\rho^{k+1}(f(X_0) - f^* + w\samplesize{0})}{w\varepsilon}\Big). \label{eq:stopping_cost_mean}
\end{align}
\end{proposition}
\begin{proof}
For $1 \le k \le T(\varepsilon)$ the rule did not stop at $k-1$, so $\samplesize{k} > \varepsilon$; for $1 \le k \le \bar T(\varepsilon)$, likewise $\samplesize{k} > \varepsilon/k^2$. This gives the inequality in each line below, and the equality is the tail-sum formula:
\begin{align*}
    \E\Big[\sum_{k=0}^{T(\varepsilon)}\frac{1}{\samplesize{k}}\Big] &\le \frac{1}{\samplesize{0}} + \frac{\E[T(\varepsilon)]}{\varepsilon} = \frac{1}{\samplesize{0}} + \frac{1}{\varepsilon}\sum_{k \ge 0}\Prob\big(T(\varepsilon) > k\big), \\
    \E\Big[\sum_{k=0}^{\bar T(\varepsilon)}\frac{1}{\samplesize{k}}\Big] &\le \frac{1}{\samplesize{0}} + \frac{1}{\varepsilon}\E\Big[\sum_{k=1}^{\bar T(\varepsilon)}k^2\Big] = \frac{1}{\samplesize{0}} + \frac{1}{\varepsilon}\sum_{k \ge 0}(k+1)^2\,\Prob\big(\bar T(\varepsilon) > k\big).
\end{align*}
The tails~\eqref{eq:stopping_tails} bound $\Prob(T(\varepsilon) > k)$ and $\Prob(\bar T(\varepsilon) > k)$, which gives~\eqref{eq:flat_cost} and~\eqref{eq:stopping_cost_mean}.
\end{proof}

The sum in~\eqref{eq:flat_cost} is the sum bounded by~\eqref{eq:flat_T} in the proof of Corollary~\ref{prop:termination}, so the rule $T$ requests a precision of order $\log(1/\varepsilon)/\varepsilon$. Setting $\varepsilon$ for a target accuracy $\delta$ through~\eqref{eq:flat_certificate} costs one more logarithm, so the precision is of order $\log^2(1/\delta)/\delta$.
The terms of the sum in~\eqref{eq:stopping_cost_mean} equal $(k+1)^2$ for a number of steps of order $\log(1/\varepsilon)$ and then decay geometrically, so the rule $\bar T$ requests a precision of order $\log^3(1/\varepsilon)/\varepsilon$.
Part of this overhead is unavoidable for $\bar T$: the tolerance decreases at most by the factor $\gamma/(1+\gamma)$ per step, so the rule runs for at least order $\log(1/\varepsilon)$ steps, and its last threshold $\varepsilon/k^2$ alone requests a precision of order $\log^2(1/\varepsilon)/\varepsilon$.
Compared with Section~\ref{subsec:precision_accuracy}, the stopping rules add an observable stopping decision with a guarantee on the expected accuracy, at a polylogarithmic cost.

\mb{With the oracle realized by mini-batches, the samples drawn until a rule stops are at most the number of calls plus $\sigma^2$ times the precision above. At equal guaranteed accuracy, $T$ drew $170$ to $4400$ times fewer samples than $\bar T$ on \PL{} quadratics (Appendix~\ref{sec:exp_stopping_certificate_appendix}). Neither rule uses the samples of the current batch beyond its mean; in practice a test that uses them, for example through the empirical variance of the batch, is preferable.}

\section{Numerical Experiments}
\label{sec:numerical_experiments}
\label{sec:experiments}

\begin{figure*}[t]
    \centering
    \includegraphics[width=\textwidth]{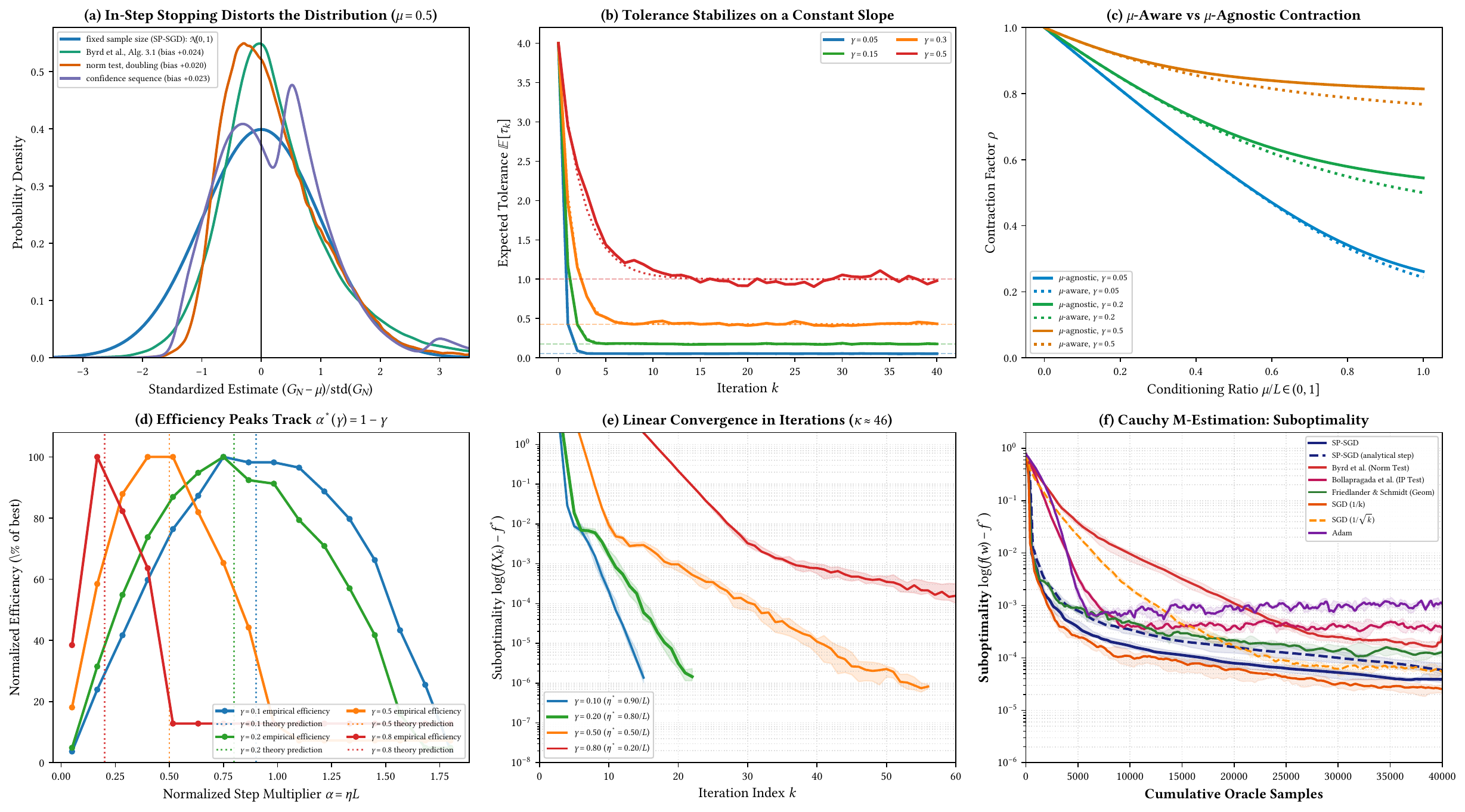}
    \caption{\textbf{In-step sampling, the behaviour of SP-SGD, and a benchmark.}
    \textbf{(a)} Densities of the standardized estimate of a scalar mean $\mu = 0.5$ for three in-step stopping rules and for a sample size fixed in advance, as in Figure~\ref{fig:exp_toy_selection_bias_full}a (Appendix~\ref{sec:exp_bias_appendix}).
    \textbf{(b)} Tolerance $\tau_k$ evolution under a constant gradient slope (Appendix~\ref{sec:exp_attractor_appendix}).
    \textbf{(c)} Contraction-rate cost of the $\mu$-agnostic step size (Appendix~\ref{sec:appendix_weight_bounds}).
    \textbf{(d)} Optimal step size: theory (dashed vertical lines) predicts practice (Appendix~\ref{sec:exp_stepsize_appendix}).
    \textbf{(e)} Linear convergence in iterations (Appendix~\ref{sec:exp_stepsize_appendix}).
    \textbf{(f)} Convergence in oracle calls on a machine learning benchmark (Appendix~\ref{sec:exp_benchmarks_appendix}).}
    \label{fig:exp_section5_collage}
\end{figure*}

\subsection{Bias and Variance of In-Step Sampling}
\label{subsec:exp_bias}

In-step adaptive batching routines~\cite{byrd2012sample,bollapragada2018adaptive} test the current sample (Section~\ref{subsec:selection_bias}), which biases the estimate (Proposition~\ref{prop:covariance_bias_identity}).
Figure~\ref{fig:exp_section5_collage}a makes this concrete: estimating a scalar mean $\mu = 0.5$ from i.i.d.\ Gaussian samples, Algorithm~3.1 of~\cite{byrd2012sample}, the norm test with doubling and a rule based on a confidence sequence~\cite{howard2021time} are biased by $+0.024$, $+0.020$ and $+0.023$, and the distributions of their estimates are skewed, while an estimate with a sample size fixed in advance is unbiased and normal.

Sweeping the mean toward zero shows the standard deviation of each of these rules settling at a floor, between $0.022$ and $0.034$ at $\mu = 0$, while the tolerance of SP-SGD at a fixed state decreases to zero with $\mu$.
Details and the full comparison are in Appendix~\ref{sec:exp_bias_appendix} (Figure~\ref{fig:exp_toy_selection_bias_full}).

\subsection{Algorithm's Behavior}
\label{subsec:exp_theory}

At a fixed state the expected tolerance contracts geometrically toward its fixed point when the oracle variance equals the tolerance (Proposition~\ref{prop:linear_slope}, Appendix~\ref{sec:proof_linear_slope}).
In the simulations of Figure~\ref{fig:exp_section5_collage}b the tolerance settles at the predicted value from either direction for every $\gamma$ tested.

Figure~\ref{fig:exp_section5_collage}c compares the theoretical contraction rate $\rho(\eta)$ from Theorem~\ref{thm:pl_convergence} under the $\mu$-agnostic step size against the exact-$\mu$ optimal choice's, across the full conditioning range and different values of $\gamma$: the curves nearly coincide at every $\gamma$, with the largest gap, $0.047$ at $\gamma=0.50$, occurring at the best-conditioned end and vanishing entirely once $\kappa \ge 20$.
Hence the $\mu$-agnostic step size costs little in the bound, and the same is observed in the runs (Appendix~\ref{sec:appendix_weight_bounds}).

In Figure~\ref{fig:exp_section5_collage}d, efficiency (the inverse of the average number of iterations to reach a fixed accuracy, normalized to its peak within each sweep) is compared against the step multiplier $\alpha=\eta L$, with the dotted vertical line marking the step size of Theorem~\ref{thm:pl_convergence}, $\alpha^*(\gamma)=1-\gamma$: the prediction closely tracks the observed peak across different values of $\gamma$, with a largest slack of $0.03$--$0.10$ of peak.
Steps larger than about twice the analytical value were slower and in some runs stalled, while the analytical step descended monotonically in these runs.

Theorem~\ref{thm:pl_convergence} promises linear convergence in updates, and Figure~\ref{fig:exp_section5_collage}e checks this directly, plotting suboptimality against iteration $k$ at a fixed \PL{} conditioning level ($\kappa \approx 46$) across different values of $\gamma$, each at its own analytical step size $\optstep=(1-\gamma)/L$.
Every trajectory is a straight line on this log axis, as a geometric rate predicts, and a larger $\gamma$ converges more slowly per update, as the rate of Theorem~\ref{thm:pl_convergence} predicts.
A detailed description of these experiments, additional conditioning levels, and extended figures are given in Appendix~\ref{sec:exp_attractor_appendix} for the tolerance at a fixed state, in Appendix~\ref{sec:appendix_weight_bounds} for curvature-free step sizing, and in Appendix~\ref{sec:exp_stepsize_appendix} for step size tracking and linear convergence.

Both stopping rules of Theorem~\ref{thm:adaptive_stopping} are also run directly: across four values of $\gamma$ on the same \PL{} benchmark they stop at a finite time in every seed, with mean gradient norm and suboptimality at stopping several orders of magnitude below the proven bounds, and a sweep over $\varepsilon$ shows that a smaller $\varepsilon$ costs few additional updates but many more samples (Appendix~\ref{sec:exp_stopping_certificate_appendix}).

\subsection{Machine Learning Benchmarks}
\label{subsec:exp_benchmarks}

SP-SGD is compared on three benchmark problems, the first a non-convex Cauchy M-estimation with $20\%$ of the labels corrupted by heavy-tailed noise.
The adaptive-batch baselines are run as their authors analysed them, not in the practical variants of their experiments.
Figure~\ref{fig:exp_section5_collage}f shows SP-SGD leading every adaptive-batch baseline and Adam in suboptimality throughout training, while a well-tuned fixed $1/k$ schedule reaches a marginally lower value still.

Two further regimes were also evaluated.
On streaming population regression ($d=20, \kappa=20$), tuned SP-SGD reaches $8.4 \times 10^{-4}$, beating every baseline and Adam; its analytical step size reaches $4.0 \times 10^{-3}$, beating Byrd and Adam but trailing Bollapragada and Friedlander, while a well-tuned fixed $1/\sqrt{k}$ schedule reaches a marginally lower $6.6\times10^{-4}$.
On regularized logistic regression on real \texttt{a9a} data ($N = 32{,}561, d = 123$), the true per-sample gradient variance is large, so meeting it with the prescribed tolerance leaves fewer outer steps within budget, and SP-SGD trails tuned SGD and Adam in final suboptimality, though the gap narrows substantially by the gradient norm instead, a trade-off Section~\ref{sec:discussion} returns to.
Full experimental details for all three benchmarks, and extended figures including the stationarity comparison, are given in Appendix~\ref{sec:exp_benchmarks_appendix}.

\section{Discussion}
\label{sec:discussion}

Methods that increase the sample size instead of decreasing the step size have been proposed for more than a decade, but the algorithms that were run were not the ones that were analysed (Section~\ref{subsec:related_work}), so their merits and costs could only be argued from heuristics.
SP-SGD is analysed as it is run, and its results allow the trade-off to be stated.

Against such methods speaks the number of samples.
SGD with a decreasing step size attains the lower bound for smooth stochastic problems~\cite{arjevani2023lower} and converges without smoothness; a method that controls the variance cannot need fewer samples in order, and SP-SGD needs the same order (Section~\ref{sec:samples}) under additional assumptions: smoothness, a known variance bound, and the \PL{} condition for linear rates and for stopping.
In the experiments the method trails tuned SGD when the per-sample variance is large, less in the gradient norm than in the suboptimality (Section~\ref{subsec:exp_benchmarks}) and, with a scalar step size, on an ill-conditioned quadratic (Appendix~\ref{subsec:ext_momentum}).

For such methods speaks nearly everything else.
The step size is a constant derived from the analysis instead of a schedule tuned for a budget.
The number of updates is of the order of that of deterministic gradient descent (Corollaries~\ref{cor:updates_smooth} and~\ref{cor:updates_pl}), and the large batches of late iterations can be evaluated in parallel.
A stopping rule with a guarantee is available, and the accuracy of each call can be set from outside, which allows the method to be called as a subroutine (Section~\ref{sec:broader_impact}).
Judged by the number of samples alone, the case for SP-SGD and other adaptive sample-size methods is doubtful; judged by these properties as well, they offer what SGD with a decreasing step size does not.
The claim is not that one approach dominates the other, but that the choice between them is a trade-off.

The rule itself was not the starting point.
SP-SGD began as an attempt to carry the analysis of the inexact gradient method over to the stochastic setting, which appears direct: request a relative accuracy at each step and sample until it is met.
Proposition~\ref{prop:covariance_bias_identity} shows that this cannot be implemented, and the analyses of such methods rest on the exact test or on a prescribed minimum sample size.
If every estimate is to be conditionally unbiased, what remains is to fix the accuracy of each call before its samples are drawn, that is, from the past.
The self-piloted rule is the simplest rule of this kind, and its analysis turned out to be elementary.
The principle also accommodates other designs: a test on the current sample can take its error floor from the self-piloted tolerance, so that the floor vanishes along the run (Appendix~\ref{subsec:ext_floor}); such a test is still biased, but no longer leaves a fixed floor.
The extensions of Appendix~\ref{sec:appendix_extensions}, among them momentum, proximal steps and curvature adaptation, improve convergence where the plain method is weak, in particular under poor conditioning, but each needs its own analysis, and they are more involved to implement than their counterparts for SGD.

Several objections can be anticipated.
The first is that selection bias and the variance floor are small in practice.
They cannot be bounded in advance, however, and the convergence theorems of in-step methods assume the exact test, which by Proposition~\ref{prop:covariance_bias_identity} an implemented test cannot satisfy.
A related objection is that the proposition is close to trivial: at a zero gradient, the relative-precision condition requires an exact estimate, which no noisy estimator provides, that of SP-SGD included.
That is the point of the proposition.
This condition is the one assumed by the analyses of in-step methods, and the proposition shows that no terminating rule can guarantee it near stationarity; the analysis of SP-SGD is built not to require it.
The part specific to stopping on the sample is the identity for the bias.

A second concerns the baselines: the adaptive-batch methods are run as their authors analysed them, not in the practical variants of their experiments.
This is deliberate.
The comparison is between methods with guarantees for the algorithm as run; the practical variants are the heuristics whose analysis is missing, and they may perform better than the analysed versions.

A third concerns the variance bound: the analysis uses a known bound on the variance, as gradient descent uses a known smoothness constant.
In the experiment on real data this bound is not certified.
On \texttt{a9a}, the value used is the variance measured at the starting point, rounded up; it held along the trajectory, where the analysis uses it, but a certified bound makes the batches several times larger and the final error larger, on the problem on which the method already trails tuned SGD (Appendix~\ref{sec:exp_benchmarks_appendix}).
The bound need not be exact: by Remark~\ref{rem:misspecified}, a moderate underestimate is admissible.
Forming batches from the empirical variance of the previous batch, as the experiments of Appendix~\ref{sec:appendix_extensions} do, keeps every estimate conditionally unbiased but does not guarantee the bound.
A variant that raises a working level of the bound only on statistical evidence that it is too small would remove the requirement; its analysis is left to an extended version, as is a rule that raises the smoothness constant on evidence.
The analysis itself is stated for a controlled oracle rather than for mini-batches, so it applies to any estimator whose variance can be set before the call.

A fourth is that a step size independent of the \PL{} constant gives up too much by ignoring curvature.
Theory and experiment show little degradation (Theorem~\ref{thm:pl_convergence}, Figure~\ref{fig:exp_section5_collage}c).
Estimating the smoothness constant from the trajectory and adapting the step size by a line search is plausible, as in prior work~\cite{byrd2012sample}; estimating the \PL{} constant is not, since it is tied to the unobservable optimal value.
One parameter does remain to be chosen, the feedback parameter.
It trades updates against samples: a smaller value requests more precision per step and needs fewer updates, a larger value the reverse (Appendix~\ref{sec:exp_gamma_sensitivity_appendix}).
It also sets how far the variance bound may be underestimated (Remark~\ref{rem:misspecified}).
A single value is used without tuning in all extensions of Appendix~\ref{sec:appendix_extensions}.

The stopping rule, finally, tests the quantity the method computes in any case: the tolerance, which is the method's own estimate of the squared gradient norm.
It needs no extra samples and no noise model.
Its guarantees were conservative by orders of magnitude in the experiments (Appendix~\ref{sec:exp_stopping_certificate_appendix}).
This reflects the estimate more than the rule.
The tolerance is built from the squared norm of the last estimate, whose conditional expectation exceeds the squared gradient norm by the variance of the call (Lemma~\ref{lem:zero_correlation}), and from the previous tolerance, which carries earlier and larger gradients; while the method converges, it overestimates the current squared gradient norm.
A sharper estimate of the gradient norm would improve both the batch sizes and the stopping rule.
The cost of stopping should also be distinguished from the sample complexity of Section~\ref{subsec:precision_accuracy}, which counts the samples until an accuracy is first reached, a time that is not observed.
The observable rules add a polylogarithmic factor (Section~\ref{subsec:precision_stopping}), and part of it is unavoidable for the rule with a decreasing threshold: the tolerance can decrease only by a bounded factor per step, so the rule runs for a number of steps that grows with the logarithm of the inverse accuracy, and its last threshold alone requests a precision larger than the target by a squared logarithmic factor.

\begingroup %
\section{Broader Impact: Predicted Tolerances for Subroutines}
\label{sec:broader_impact}

The gradient method with inexact gradients is the simplest instance of inexact majorization--minimization, and its analysis is the blueprint for methods whose steps minimize richer models only approximately.
SP-SGD is meant to be read in the same way.
Its oracle is a subroutine called with an accuracy requirement, and the same question, how to set that requirement from the data without biasing the method that uses the result, arises whenever one iterative method calls a stochastic one: an inexact proximal-point or majorization--minimization step, a stage of a penalty or continuation scheme, an inner solver of a bilevel problem.
Similar obstacles arise there.
The stopping rule of Section~\ref{sec:adaptive_stopping} guarantees an absolute accuracy, not one relative to the error at the start of the run, and an argument similar to that of Proposition~\ref{prop:covariance_bias_identity} shows that a terminating stochastic subroutine, in particular an inner minimization, cannot in general guarantee a relative one (Appendix~\ref{subsec:subroutine_appendix}).
The inexactness conditions of the deterministic analyses, stated relative to the progress of the call, are then not available.
The remedy can be the same as here: the accuracy of each call is fixed before the call from past observations, as SP-SGD fixes its tolerance.
The analysis of such methods is left to future work.

\endgroup

\section{Conclusion}
\label{sec:conclusion}

The self-piloted stochastic gradient method (SP-SGD) sets the tolerance of each oracle call from past observations, so every oracle call is conditionally unbiased.
Adding the tolerance to the potential function of the deterministic analysis gives a constant step size $(1-\gamma)/L$ that does not depend on the \PL{} constant, linear convergence in the number of updates under the \PL{} condition, an $\mathcal{O}(1/K)$ ergodic rate under smoothness, sample complexities of the order of the lower bound for smooth functions and of tuned SGD under the \PL{} condition, and a stopping rule with a guarantee on the expected accuracy.
The experiments show convergence in few updates, and that the method trails tuned SGD in final accuracy per sample when the oracle variance is large.

\subsection*{AI Use Statement}

In this work, generative AI tools -- including Claude (Anthropic), Gemini (Google), and Antigravity -- were used to varying degrees across all stages of the work: from early prototyping, through proof preparation, to implementing and debugging experimental code and figure-generation scripts, designing and refining experimental methodology (including hyperparameter searches and diagnostic verification of baseline implementations), drafting and editing the paper's text, assisting in the presentation of mathematical arguments, and interpreting experimental results.
The author has reviewed everything produced by AI multiple times, line by line, and corrected the issues identified during this review before submission.
The author takes responsibility for the final content of this work, including text, claims, and artifacts produced with the aid of generative AI.

\bibliographystyle{unsrt}
\bibliography{references}

\clearpage
\appendix

\section{Additional Results}

\subsection{Bias and Variance of In-Step Stopping Rules}
\label{sec:exp_bias_appendix}

\new{Proposition~\ref{prop:covariance_bias_identity} shows that a stopping rule that decides from the samples drawn cannot guarantee an error that is small relative to the mean near a zero mean, and that its decision biases the estimate whenever the sample size is correlated with it. Figure~\ref{fig:exp_toy_selection_bias_full} shows this for a scalar mean $\mu \in [-1, 1]$ estimated from i.i.d.\ $\mathcal{N}(\mu, 1)$ samples, with four rules. Three in-step rules aim at the norm condition $1/B \le \theta^2 \mu^2$ of~\cite{byrd2012sample} and draw at most $2048$ samples. The first is one iteration of Algorithm~3.1 of~\cite{byrd2012sample} as published, with $\theta = 0.15$: a sample of the size $B_0 = 32$ carried over from the previous iteration, the test $S_{B_0}^2/B_0 \le \theta^2 \bar{Y}_{B_0}^2$, with $S_{B_0}^2$ the sample variance of the same samples, and, if the test fails, one augmentation of the sample to the predicted size $\lceil S_{B_0}^2/(\theta^2 \bar{Y}_{B_0}^2) \rceil$, without a further test. The second, the norm test with doubling, applies the same test, with $\theta = 0.15$, after each doubling of $B$ from $8$ until it passes. The third, with $\theta = 0.4$, doubles $B$ from $2$ and replaces $|\mu|$ by the lower bound $(|\bar{Y}_B| - R_B)^+$ of a confidence sequence~\cite{howard2021time}, the two-sided normal mixture with known variance, radius $R_B$ and error probability $0.05$; since the sequence holds uniformly in $B$, the norm condition holds at its stopping time with probability at least $0.95$. SP-SGD fixes the tolerance $\tau$ before sampling and draws $B = \lceil 1/\tau \rceil$ samples, as in Remark~\ref{rem:minibatch_realization}; at a fixed state the expected tolerance settles at $\tau^*(\mu) = (\gamma/(1-\gamma))\mu^2$ (Proposition~\ref{prop:linear_slope}), with $\gamma = 0.028$. The parameters are chosen so that the standard deviations of the estimates agree as closely as each rule allows: away from $\mu = 0$, the doubling rules differ from SP-SGD by about $0.003$ in root mean square over $\mu \in [-1, 1]$ and Algorithm~3.1 by $0.011$. Near $\mu = 0$ the in-step rules reach their largest sample size and their standard deviations stay at least $1/\sqrt{2048} \approx 0.022$, while that of SP-SGD decreases to $0$ as its sample size $\lceil 1/\tau^*(\mu) \rceil$ grows.

\begin{figure*}[htbp]
    \centering
    \includegraphics[width=\textwidth]{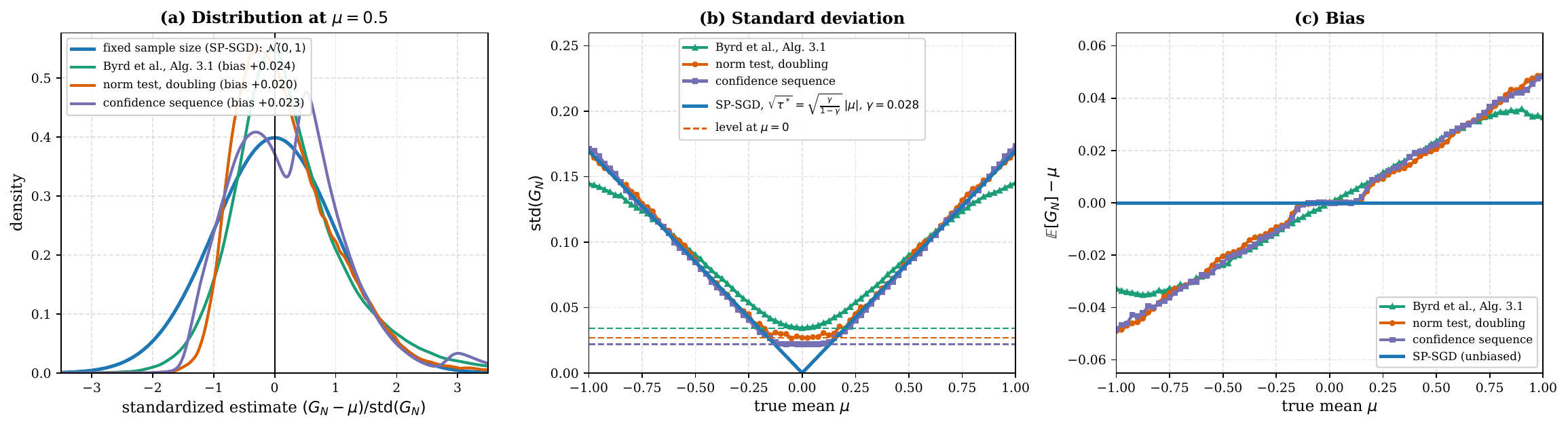}
    \caption{Estimation of a scalar mean $\mu$ from $\mathcal{N}(\mu, 1)$ samples with three in-step stopping rules for the norm condition (Algorithm~3.1 of~\cite{byrd2012sample}, the norm test with doubling, and a confidence sequence) and with a sample size fixed in advance (SP-SGD), with parameters chosen so that the standard deviations agree. \textbf{(a)}~Densities of the standardized estimate at $\mu = 0.5$ (kernel estimates from $2 \cdot 10^5$ runs each). \textbf{(b)}~Standard deviation of the estimate against $\mu$; for SP-SGD the square root of the tolerance $\tau^*(\mu)$ at a fixed state (Proposition~\ref{prop:linear_slope}); dashed: the level of each in-step rule at $\mu = 0$. \textbf{(c)}~Bias against $\mu$; bands are $95\%$ intervals. In (b) and (c), $6 \cdot 10^4$ runs for each value of $\mu$.}
    \label{fig:exp_toy_selection_bias_full}
\end{figure*}

With the standard deviations matched (Figure~\ref{fig:exp_toy_selection_bias_full}b), the in-step rules differ in how often the norm condition fails at their stopping time. For $0.25 \le |\mu| \le 1$, Algorithm~3.1 ends with a sample size that violates the condition in about $51\%$ of the runs, since the predicted size is computed from the same noisy estimates as the test; the norm test with doubling in $16\%$ to $25\%$; the rule with the confidence sequence in at most $0.01\%$. All three draw more samples than SP-SGD, for instance $300$, $256$ and $215$ against $139$ at $\mu = 0.5$. Their biases, however, are close: all have the sign of $\mu$, so the estimate is pushed away from zero, with $+0.024$, $+0.020$ and $+0.023$ at $\mu = 0.5$, and at most $0.05$ for $|\mu| \le 1$ (Figure~\ref{fig:exp_toy_selection_bias_full}c). At $\mu = 0.5$ the distributions also differ from the normal one in shape: below $-1.5$ standard deviations lie $1.4\%$, $0.16\%$ and $0.13\%$ of the estimates, against $6.7\%$ for the normal distribution (Figure~\ref{fig:exp_toy_selection_bias_full}a). The estimate of SP-SGD is unbiased for every $\mu$. The confidence sequence makes the norm condition hold reliably, but at equal accuracy its estimate is as biased as those of the norm test and of Algorithm~3.1, as the identity of Proposition~\ref{prop:covariance_bias_identity} explains for any rule whose sample size is correlated with its estimate.}

\subsection{The Tolerance at a Fixed State}
\label{sec:proof_linear_slope}

The tolerance update is analysed here with the state held fixed, which shows the level at which the tolerance settles.

\begin{proposition}[Tolerance at a Fixed State]
\label{prop:linear_slope}
Fix any state $x \in \R^d$. Suppose the oracle is queried repeatedly at $x$ under the tolerance update of Algorithm~\ref{alg:retrospective_control} with the state held fixed, $\samplesize{k+1} = (\gamma/(1+\gamma))(\norm{G_k}^2 + \samplesize{k})$, with feedback parameter $\gamma \in (0, 1)$, and that the oracle variance is proportional to the tolerance, $\E[\norm{G_k - Df(x)}^2 \mid \filt{k}] = \alpha\samplesize{k}$ for all $k$, with $\alpha \ge 0$ and $\alpha\gamma < 1$.
Then:
\begin{equation}
\label{eq:linear_slope_rate}
    \E[\samplesize{k}] - \tau^*(x) = \left( \frac{\gamma(1+\alpha)}{1+\gamma} \right)^k (\samplesize{0} - \tau^*(x)),
\end{equation}
for all $k \ge 0$, where $\tau^*(x) \defeq (\gamma/(1 - \alpha\gamma)) \norm{Df(x)}^2$.
\end{proposition}

\begin{proof}
Taking expectation of the update under $\E[\norm{G_k}^2 \mid \filt{k}] = \norm{Df(x)}^2 + \alpha \samplesize{k}$ gives the recurrence:
\begin{equation*}
    \E[\samplesize{k+1}] = \frac{\gamma}{1+\gamma}\norm{Df(x)}^2 + \rho_\alpha \E[\samplesize{k}], \qquad \text{where } \rho_\alpha \defeq \frac{\gamma(1+\alpha)}{1+\gamma} < 1 \text{ since } \alpha\gamma < 1.
\end{equation*}
Subtracting the fixed point $\tau^*(x) = (\gamma/(1+\gamma))\norm{Df(x)}^2 + \rho_\alpha \tau^*(x) = (\gamma/(1-\alpha\gamma))\norm{Df(x)}^2$ yields:
\begin{equation*}
    \E[\samplesize{k+1}] - \tau^*(x) = \rho_\alpha (\E[\samplesize{k}] - \tau^*(x)),
\end{equation*}
which, unrolled from $k = 0$, gives~\eqref{eq:linear_slope_rate}.
\end{proof}

The oracle of Definition~\ref{def:controlled_oracle} has $\alpha \le 1$. The case $\alpha > 1$ is that of batches formed with an underestimate of $\sigma^2$ (Remark~\ref{rem:misspecified}), with the same factor $\gamma(1+\alpha)/(1+\gamma)$; the fixed point grows as $1/(1-\alpha\gamma)$ and does not exist for $\alpha\gamma \ge 1$, the limit of admissible underestimation in that remark.

In the analyses of dynamic batching~\cite{byrd2012sample,bollapragada2018adaptive}, rates of the deterministic method follow from a variance of the order of the squared gradient norm.
Proposition~\ref{prop:linear_slope} shows that at a fixed state the expected tolerance settles at a multiple of the squared gradient norm, which vanishes at a stationary point.
With $\alpha = 1$ the multiple is $\gamma/(1-\gamma)$ and the contraction factor is $2\gamma/(1+\gamma)$.
The method reaches this scaling only in expectation and in the limit; the relative error condition is not required at any single step.

\subsection{Terminating Subroutines}
\label{subsec:subroutine_appendix}

The argument of Proposition~\ref{prop:covariance_bias_identity} is not specific to sampling. Consider a family of subproblems indexed by $\theta \in \Theta$: functions $m_\theta \colon \R^d \to \R$, bounded below, to be minimized from a common starting point $x_0 \in \R^d$, with value gap
\begin{equation*}
    e_\theta(x) \defeq m_\theta(x) - \inf m_\theta.
\end{equation*}
The parameter $\theta$ is unknown to the procedure and is not random.
A procedure starts at $X_0 \defeq x_0$. At step $m$ it queries a stochastic oracle at $X_m$ and receives an answer $G_m$, whose conditional law given $G_0, \dots, G_{m-1}$ is the law of the oracle at $X_m$ for the subproblem $\theta$; the next point $X_{m+1}$ is computed from $G_0, \dots, G_m$, that is, it is $\mathcal{F}_m$-measurable with $\mathcal{F}_m \defeq \sigma(G_0, \dots, G_m)$.
The procedure stops at a stopping time $N$ with respect to $(\mathcal{F}_m)_{m \in \N}$ and returns the final point $X_N$, a random vector defined on $\{N < \infty\}$.
For each $\theta$ this defines one law of the run; $\Prob_\theta$ and $\E_\theta$ denote probability and expectation under it.

\begin{proposition}[No Relative Accuracy for Terminating Subroutines]
\label{prop:subroutine_impossibility}
Let $\theta_0 \in \Theta$ be such that $x_0$ is the unique minimizer of $m_{\theta_0}$, let $\Theta \setminus \{\theta_0\}$ be nonempty, and let $x_0$ minimize no $m_\theta$ with $\theta \neq \theta_0$.
Then the following three conditions are contradictory:
\begin{subequations}
\begin{align}
  & (\forall \theta \in \Theta \setminus \{\theta_0\}) \quad \Prob_\theta(N < \infty) = 1, \label{cond:sub_a} \\
  & (\exists q < 1) \ (\forall \theta \in \Theta) \quad \E_\theta\bs{ e_\theta(X_N)\ind\{N < \infty\} } \le q\, e_\theta(x_0), \label{cond:sub_b} \\
  & (\forall m \in \N) \ (\forall A \in \mathcal{F}_m) \ (\forall \theta \in \Theta \setminus \{\theta_0\}) \quad \Prob_{\theta_0}(A) = 0 \iff \Prob_\theta(A) = 0. \label{cond:sub_c}
\end{align}
\end{subequations}
\end{proposition}
\begin{proof}
At $\theta_0$ the right side of~\eqref{cond:sub_b} is zero, so $e_{\theta_0}(X_N) = 0$ on $\{N < \infty\}$ almost surely, and $X_N = x_0$ there by uniqueness of the minimizer:
\begin{equation*}
    \Prob_{\theta_0}\big(\{N < \infty\} \cap \{X_N \neq x_0\}\big) = 0.
\end{equation*}
Decomposing into the values of $N$:
\begin{equation*}
    (\forall m \in \N) \quad \Prob_{\theta_0}\big(\{N = m\} \cap \{X_m \neq x_0\}\big) = 0.
\end{equation*}
Since $X_m$ is $\mathcal{F}_{m-1}$-measurable and $N$ is a stopping time, $\{N = m\} \cap \{X_m \neq x_0\} \in \mathcal{F}_m$, and~\eqref{cond:sub_c} transfers this to every $\theta \neq \theta_0$:
\begin{equation*}
    (\forall \theta \neq \theta_0)(\forall m \in \N) \quad \Prob_\theta\big(\{N = m\} \cap \{X_m \neq x_0\}\big) = 0.
\end{equation*}
Summing over $m$ and applying~\eqref{cond:sub_a}:
\begin{equation*}
    (\forall \theta \neq \theta_0) \quad \Prob_\theta(X_N = x_0) = 1.
\end{equation*}
Substituting into~\eqref{cond:sub_b} for some $\theta \neq \theta_0$ gives $e_\theta(x_0) \le q\, e_\theta(x_0)$ with $e_\theta(x_0) > 0$, hence $1 \le q$, which contradicts $q < 1$.
\end{proof}

The quantity $e_\theta(x_0) = m_\theta(x_0) - \inf m_\theta$ is the largest decrease the subproblem allows, and~\eqref{cond:sub_b} asks for a fixed fraction $1 - q$ of it on average. This is the inexactness condition of majorization--minimization, and of trust-region, cubic-regularization and Newton methods whose subproblems are solved approximately, for instance by conjugate gradients. Condition~\eqref{cond:sub_c} holds, for instance, when the oracle noise is Gaussian. Instances:
\begin{itemize}
    \item For the quadratic majorant $m_\theta(z) = f(x_0) + Df(x_0)(z - x_0) + (L/2)\norm{z - x_0}^2$, indexed by $\theta = Df(x_0)$ with $\theta_0 = 0$, and a step $X = x_0 - G/L$,
    \begin{equation*}
        e_\theta(X) = \frac{\norm{G - Df(x_0)}^2}{2L}, \qquad e_\theta(x_0) = \frac{\norm{Df(x_0)}^2}{2L},
    \end{equation*}
    so~\eqref{cond:sub_b} is the relative variance bound~\eqref{eq:relative_variance_bound}. Proposition~\ref{prop:covariance_bias_identity} is the case of a procedure that samples at $x_0$ until a stopping time and then steps to $x_0 - G/L$ with the sample mean $G$.
    \item For the cubic model $m_\theta(z) = f(x_0) + Df(x_0)(z - x_0) + (1/2)D^2f(x_0)(z - x_0, z - x_0) + (M/6)\norm{z - x_0}^3$ with $D^2f(x_0) \succeq 0$, indexed by the gradient and the Hessian at $x_0$, with $\theta_0$ one model with $Df(x_0) = 0$ and all other models with $Df(x_0) \neq 0$ (the cubic term makes $x_0$ the unique minimizer of $m_{\theta_0}$): no procedure that estimates the gradient from noisy answers and stops attains a fixed fraction of the decrease of the model in expectation.
    \item For $m_\theta = f_\theta$ the subproblem is the problem itself: no stochastic method that stops reduces $f_\theta - \inf f_\theta$ by a fixed factor relative to its value at the start, in expectation. With $\norm{Df_\theta}^2$ in place of $e_\theta$ and a unique stationary point of $f_{\theta_0}$ at $x_0$, the same argument applies to the gradient norm.
\end{itemize}
A method that calls a stochastic subroutine therefore cannot, in general, ask it to reduce the error by a fixed factor relative to the error at the start of the call, which is the inexactness condition of the deterministic analyses.

\section{Bounds on the Potential Weight}
\label{sec:appendix_weight_bounds}

In Section~\ref{subsec:pl_convergence}, Theorem~\ref{thm:pl_convergence} established linear convergence of SP-SGD under the \PL{} inequality.
The proof of Theorem~\ref{thm:pl_convergence} rests on the potential weight $w(\eta)$ that equates the contraction factors of the suboptimality $f(X_k) - f^*$ and of the tolerance $\samplesize{k}$.

Recall from Theorem~\ref{thm:pl_convergence} that the balancing weight satisfies the quadratic equation:
\begin{equation}
\label{eq:app_balancing_weight_quad}
    2\mu\gamma w^2 + B(\eta) w - \frac{(1+\gamma)L \eta^2}{2} = 0,
\end{equation}
with $B(\eta) \defeq 1 - \gamma - 2(1+\gamma)\mu\eta + (1+\gamma)\mu L \eta^2$.
For the $\mu$-agnostic step size $\optstep \defeq (1-\gamma)/L$, this specializes to:
\begin{equation}
\label{eq:app_balancing_weight_quad_agnostic}
    2\mu\gamma w^2 + (1-\gamma)\left( 1 - (1+\gamma)^2 \frac{\mu}{L} \right) w - \frac{(1-\gamma)(1-\gamma^2)}{2L} = 0.
\end{equation}
The unique positive root of this equation is given in closed form by:
\begin{equation}
\label{eq:app_exact_balancing_weight_root}
    w\left(\frac{1-\gamma}{L}\right) \defeq \frac{-(1-\gamma)\left( 1 - (1+\gamma)^2 \frac{\mu}{L} \right) + \sqrt{(1-\gamma)^2\left( 1 - (1+\gamma)^2 \frac{\mu}{L} \right)^2 + 4\mu\gamma \frac{(1-\gamma)(1-\gamma^2)}{L}}}{4 \mu \gamma}.
\end{equation}
Theorem~\ref{thm:pl_convergence} established the unified finite upper bound:
\begin{equation}
\label{eq:app_unified_finite_bound}
    w \le \frac{1 - \gamma^2}{2L} \min\left( \frac{\kappa + \gamma}{\kappa - 1}, \ \frac{2}{\sqrt{\gamma}} \right),
\end{equation}
which holds for all conditioning ratios $\kappa \defeq L/\mu \ge 1$ and all feedback parameters $\gamma \in (0, 1)$.

\begin{figure}[htbp]
    \centering
    \includegraphics[width=\textwidth]{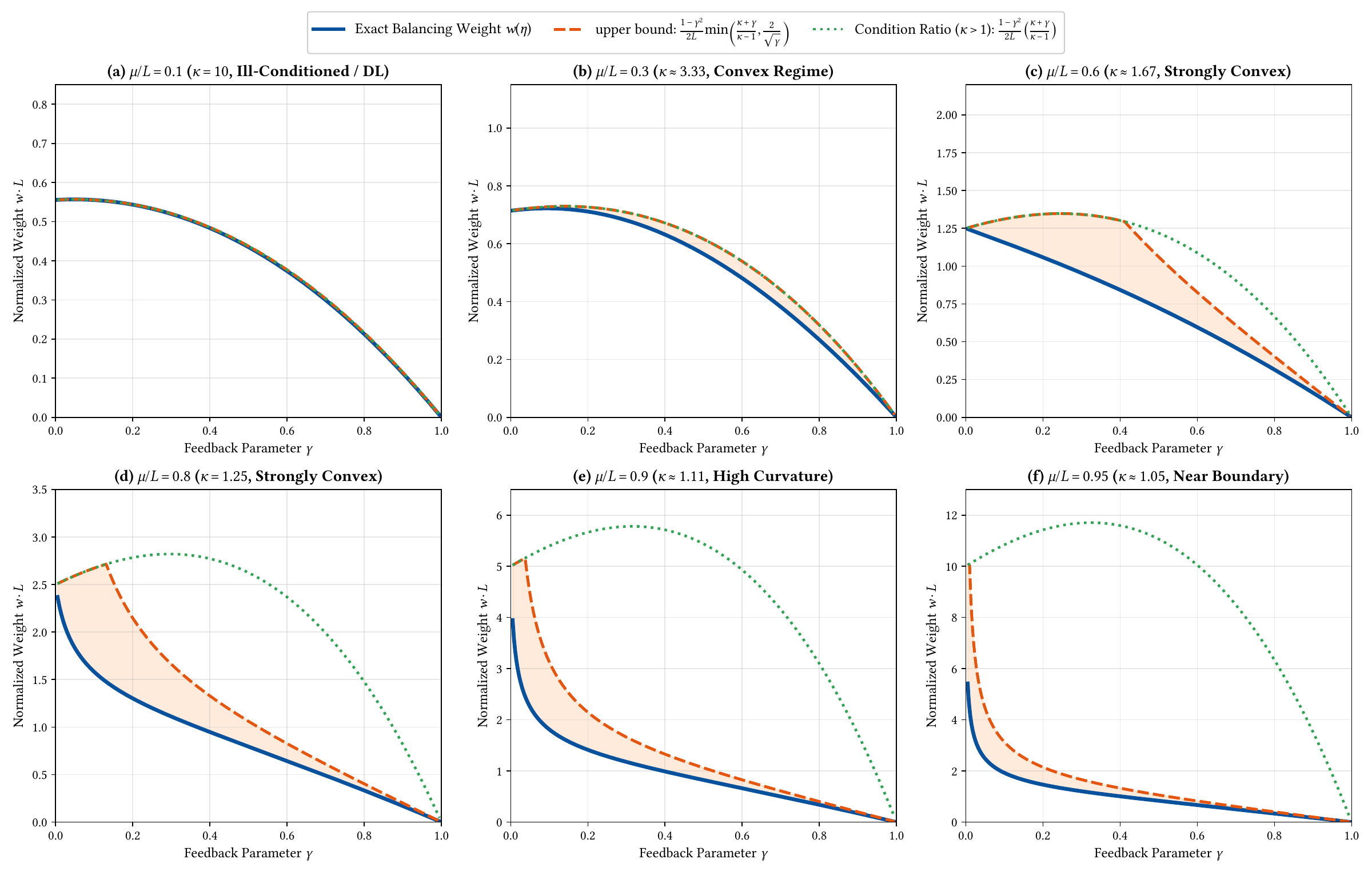}
    \caption{\textbf{The theoretical bound on the balancing weight $w(\eta)$ stays close to its true value.}
    Each panel compares the exact weight against the bound from Theorem~\ref{thm:pl_convergence}, across the feedback parameter $\gamma$, at a different conditioning level $\mu/L$ (noted in each panel title).}
    \label{fig:weight_bound_comparison}
\end{figure}

Figure~\ref{fig:weight_bound_comparison} compares the exact root~\eqref{eq:app_exact_balancing_weight_root} with the two parts of the bound~\eqref{eq:app_unified_finite_bound}:
\begin{enumerate}
    \item \textbf{Ill-Conditioned and Moderately Conditioned Regimes ($\mu/L \le 0.30$):} In Figures~\ref{fig:weight_bound_comparison}(a--b), the condition-ratio bound $\big((1-\gamma^2)/(2L)\big)(\kappa+\gamma)/(\kappa-1)$ tracks the exact root $w(\eta)$ with a relative deviation below $0.01\%$; here this part of the bound is the active one.
    \item \textbf{Well-Conditioned and Near-Isotropic Regimes ($\mu/L \ge 0.60$):} As $\kappa \to 1$ the denominator $\kappa - 1$ of the condition-ratio bound becomes small, and the bound $2/\sqrt{\gamma}$ takes over, so the minimum stays finite. Figures~\ref{fig:weight_bound_comparison}(c--f) show that the minimum $\min\left( (\kappa + \gamma)/(\kappa - 1), 2/\sqrt{\gamma} \right)$ bounds the exact root closely and stays finite for every condition number.
\end{enumerate}

\subsection[Optimal Step Sizes: mu-Aware vs. mu-Agnostic Formulation]{Optimal Step Sizes: $\mu$-Aware vs.\ $\mu$-Agnostic Formulation}
\label{subsec:app_mu_stepsize}

\begin{figure*}[htbp]
    \centering
    \includegraphics[width=\textwidth]{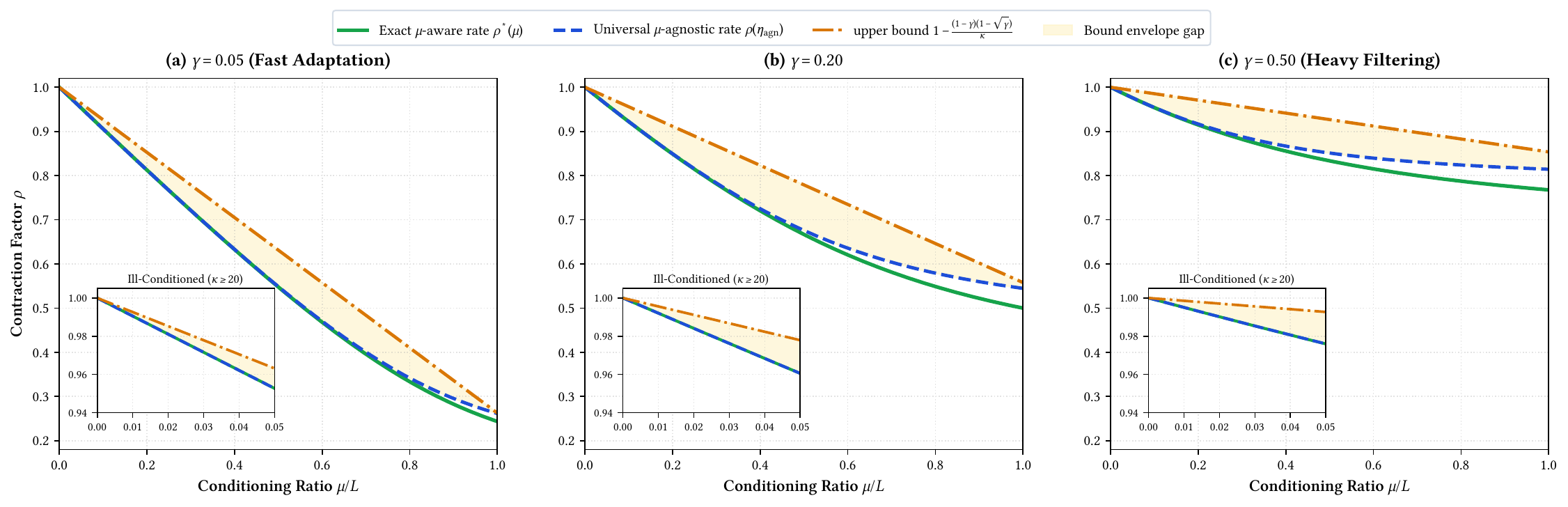}
    \caption{\textbf{Contraction factor with and without knowledge of $\mu$.}
    Each panel compares the exact-$\mu$ contraction rate, the $\mu$-agnostic rate, and the Theorem~\ref{thm:pl_convergence} bound, across conditioning ratio $\mu/L$, at a different feedback parameter $\gamma$ (noted in each panel title), with an inset zoom on the ill-conditioned regime.}
    \label{fig:exp_rho_bounds_comparison}
\end{figure*}

Figure~\ref{fig:exp_rho_bounds_comparison} compares the contraction factor of the $\mu$-agnostic step size $\optstep = (1-\gamma)/L$ with that of the best $\mu$-aware step size $\eta^*(\mu)$; for $\kappa \ge 20$ the two nearly coincide. The reasons for the $\mu$-agnostic choice are given in Section~\ref{subsec:pl_convergence}.

\begin{figure}[htbp]
    \centering
    \includegraphics[width=0.6\textwidth]{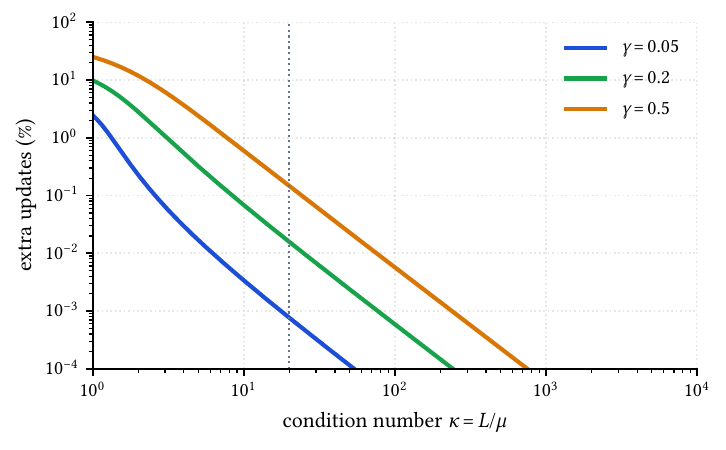}
    \caption{Cost of the $\mu$-agnostic step size $(1-\gamma)/L$: relative increase of $1/(1-\rho)$, the factor in the number of updates of Corollary~\ref{cor:updates_pl}, against the best $\mu$-aware step size $\eta^*(\mu)$ of~\eqref{eq:pl_optimal_eta}. The dotted line marks $\kappa = 20$.}
    \label{fig:mu_agnostic_gap}
\end{figure}

\subsection{Limits of the Bounds}
\label{subsec:app_asymptotic_limits}

\begin{remark}[Limits of the Bounds]
\label{rem:universal_stability}
As $\gamma \to 0$, the bound on the contraction factor $\rho$ of Theorem~\ref{thm:pl_convergence} tends to $1 - \mu/L$, the rate of gradient descent with step size $1/L$, for every $\mu \le L$, and the first branch of the bound on the weight $w$ in~\eqref{eq:pl_rate_bound} tends to $1/(2(L-\mu))$.
For every $\gamma \in (0, 1)$ the bound gives $\rho < 1$, whatever the condition number.
At $\mu = L$ it reads $\rho \le (1-\gamma)\sqrt{\gamma} + \gamma$, which tends to $0$ as $\gamma \to 0$.
\end{remark}

\section{Experimental Details}
\label{sec:appendix_experiments}

The setups and full figures of the experiments of Section~\ref{sec:experiments} follow.

\subsection{The Tolerance at a Fixed State}
\label{sec:exp_attractor_appendix}

\begin{figure*}[htbp]
    \centering
    \includegraphics[width=\textwidth]{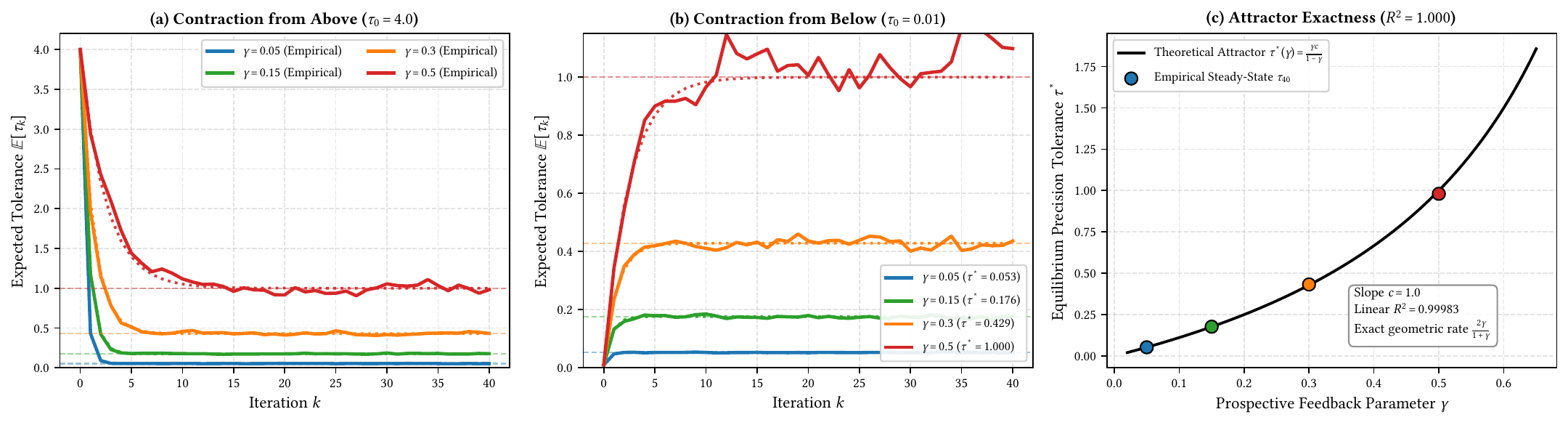}
    \caption{\textbf{The precision tolerance $\samplesize{k}$ converges to its predicted fixed point from either direction.}
    \textbf{(a)} Expected tolerance $\E[\samplesize{k}]$ versus iteration under a constant gradient magnitude, starting from an over-conservative initial value, for four feedback parameters $\gamma$. \textbf{(b)} The same, starting from an under-conservative initial value instead. \textbf{(c)} The predicted fixed point $\tau^*(\gamma)$ against the level reached in panels (a)--(b), one point per $\gamma$.}
    \label{fig:exp_equilibrium_attractor_full}
\end{figure*}

Proposition~\ref{prop:linear_slope} establishes that when the controlled oracle is probed repeatedly at a fixed state with constant squared gradient magnitude
\begin{equation}
\label{eq:appendix_attractor_setup}
    \norm{Df(x)}^2 = c, \qquad c = 1.0
\end{equation}
(no objective or dimension enters the prediction, only the scalar $c$), and the oracle variance equals the tolerance, the expected tolerance $\E[\samplesize{k}]$ contracts geometrically toward the fixed point
\begin{equation}
\label{eq:appendix_tau_star}
    \tau^*(x) \defeq \frac{\gamma}{1 - \gamma} \norm{Df(x)}^2 = \frac{\gamma c}{1 - \gamma}.
\end{equation}
Figure~\ref{fig:exp_equilibrium_attractor_full} shows this for the feedback parameters $\gamma \in \{0.05, 0.15, 0.30, 0.50\}$ with $c = 1.0$, averaging $500$ independent runs per setting.
Regardless of whether initialization begins above the fixed point ($\samplesize{0} = 4.0 > \tau^*$) or below it ($\samplesize{0} = 0.01 < \tau^*$), the trajectories converge to $\tau^*(\gamma)$ (Figure~\ref{fig:exp_equilibrium_attractor_full}a--b).
In Figure~\ref{fig:exp_equilibrium_attractor_full}c the levels at which the simulated tolerance settles agree with the predicted fixed points with coefficient of determination $R^2 = 0.99983$.

\subsection{The Step Size}
\label{sec:exp_mu_stepsize_appendix}
\label{sec:exp_stepsize_appendix}

This subsection checks two things about $\optstep = (1-\gamma)/L$: whether its predicted $\gamma$-dependence holds empirically, and whether conditioning confounds that test. Both experiments below use
\begin{equation}
\label{eq:appendix_nonconvex_pl}
    \minimize \quad \sum_{i=1}^{20} \big( w_i^2 + A \sin^2(w_i) \big) \quad \overall w \in \R^{20},
\end{equation}
the non-convex \PL{} function of Karimi, Nutini \& Schmidt~\cite{karimi2016linear} ($A=3$ recovers their exact example). Its Hessian is indefinite ($f'' = 2+2A\cos(2w) \in [-4,8]$ at $A=3$), so $L = 2+2A$ is exact with no convexity to exploit; $\mu(A)$ is the numerically verified global \PL{} constant (grid search; \PL{} holds up to $A \approx 4.5$, beyond which spurious stationary points appear and it fails). This choice is deliberate: Theorem~\ref{thm:pl_convergence} assumes only $L$-smoothness and \PL{}, never convexity, and a quadratic's classical optimum $2/(L+\mu)$ would confound the test. Every mini-batch satisfies $B_k \ge \lceil\sigma^2/\samplesize{k}\rceil$ exactly (Definition~\ref{def:controlled_oracle}), uncapped.

Whether knowing $\mu$ would help is already answered in Appendix~\ref{sec:appendix_weight_bounds}: Figure~\ref{fig:exp_rho_bounds_comparison} shows the $\mu$-aware and $\mu$-agnostic contraction rates coincide almost exactly once $\kappa \ge 20$, so for $\kappa \ge 20$ the $\mu$-free choice costs almost nothing.

\begin{figure*}[htbp]
    \centering
    \includegraphics[width=\textwidth]{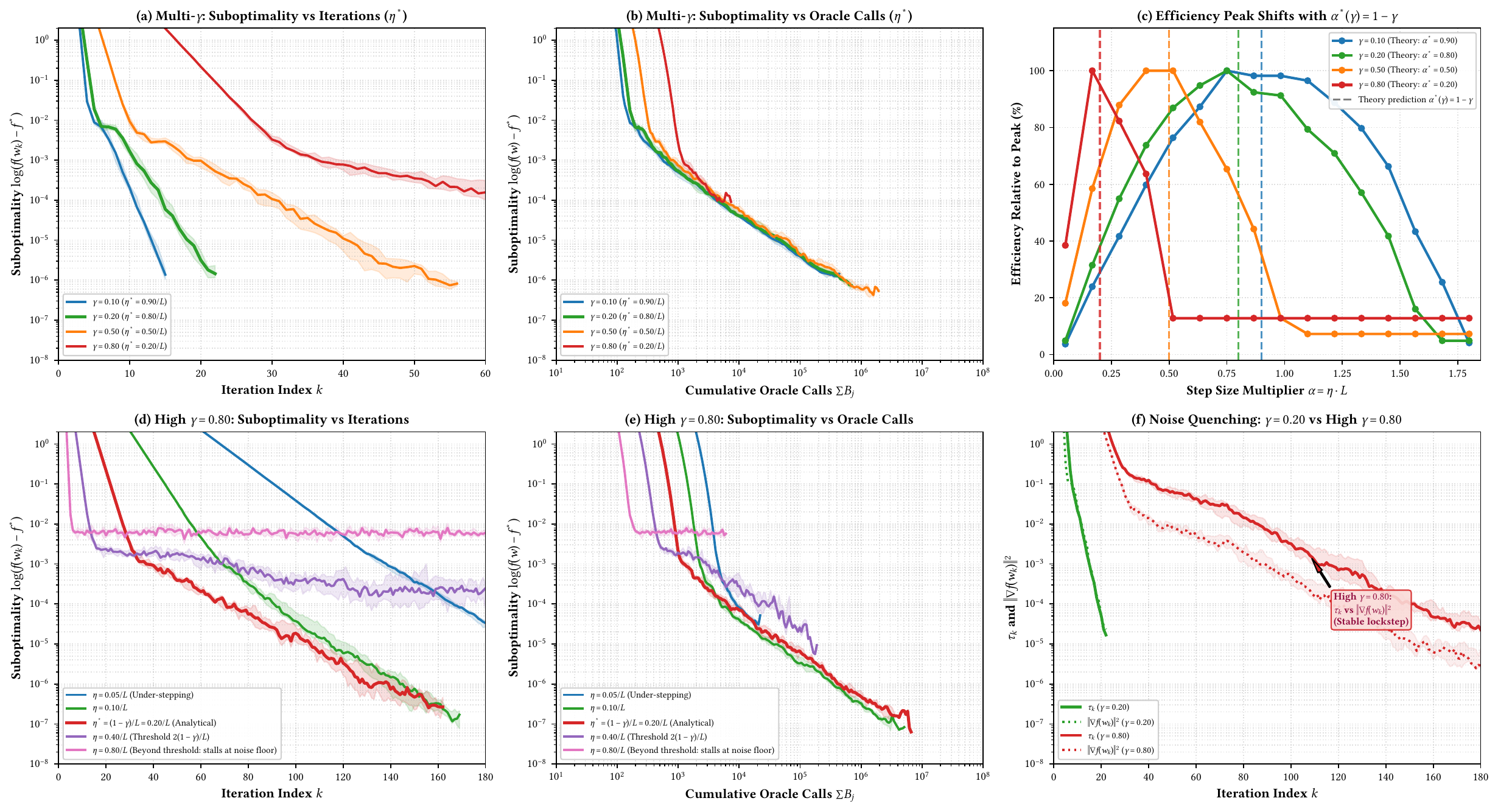}
    \caption{\textbf{Extended step size robustness and high-$\gamma$ dynamics on the non-convex \PL{} population risk~\eqref{eq:appendix_nonconvex_pl} ($A=3$, $\kappa\approx45.6$).}
    Trajectories display median $\pm$ interquartile range; every plotted mini-batch satisfies $B_k \ge \lceil \sigma^2/\samplesize{k}\rceil$ (no batch-size cap), and trajectories that would require an intractably large batch to continue with the prescribed tolerance are truncated rather than continued with an under-sampled oracle.
    \textbf{(a)} Multi-$\gamma$ suboptimality versus outer iterations $k$ under analytical step sizes $\optstep = (1-\gamma)/L$.
    \textbf{(b)} The same, versus cumulative oracle calls $\sum B_j$.
    \textbf{(c)} Multi-$\gamma$ step size sweeps: efficiency~\eqref{eq:appendix_efficiency_def} versus multiplier $\alpha = \eta L$, against the predicted $\alpha^*(\gamma)=1-\gamma$ (vertical dashed lines).
    \textbf{(d)} High-$\gamma$ regime ($\gamma=0.80$): suboptimality versus iterations across normalized step sizes $\eta=\alpha/L$.
    \textbf{(e)} The same, versus cumulative oracle calls.
    \textbf{(f)} The tolerance $\samplesize{k}$ and $\norm{Df(w_k)}^2$ at $\optstep$, for $\gamma=0.20$ and $\gamma=0.80$.}
    \label{fig:exp_stepsize_robustness_full}
\end{figure*}

Figure~\ref{fig:exp_stepsize_robustness_full} sweeps $\gamma \in \{0.10,0.20,0.50,0.80\}$ on~\eqref{eq:appendix_nonconvex_pl} at $A=3$ ($\kappa \approx 45.6$). Panel (a): larger $\gamma$ means a smaller step and slower per-iteration progress, summarized in Table~\ref{tab:gamma_dependence}. Panel (b): plotted against oracle calls instead, all four nearly collapse onto one curve, since higher $\gamma$ draws smaller batches early on. Panel (c) reports efficiency

\begin{table}[htbp]
\centering
\caption{Median suboptimality after 60 iterations, by $\gamma$.}
\begin{tabular}{lc}
\toprule
$\gamma$ & Suboptimality \\
\midrule
0.10 & $1.2\times10^{-6}$ \\
0.20 & $9.2\times10^{-7}$ \\
0.50 & $4.8\times10^{-7}$ \\
0.80 & $1.6\times10^{-4}$ \\
\bottomrule
\end{tabular}
\label{tab:gamma_dependence}
\end{table}
\begin{equation}
\label{eq:appendix_efficiency_def}
    \mathrm{Eff}(\alpha) \defeq \frac{1/\bar{K}(\alpha)}{\max_{\alpha'} 1/\bar{K}(\alpha')} \times 100\%,
\end{equation}
where $\bar{K}(\alpha)$ is the average number of iterations across seeds needed to reach a fixed target suboptimality at step multiplier $\alpha = \eta L$: the empirical peak is close to the predicted $\alpha^*(\gamma)=1-\gamma$ at $\gamma=0.20,0.50,0.80$ (within $0.03$--$0.10$), with the largest gap at $\gamma=0.10$ ($0.75$ vs.\ $0.90$); Figure~\ref{fig:exp_kappa_comparison} below shows that this gap does not come from the conditioning: the analytical step is a guarantee for the worst case, not the empirical optimum.

Panels (d)--(f) examine $\gamma=0.80$ past its threshold $2(1-\gamma)/L=0.40/L$ over $180$ iterations (Table~\ref{tab:high_gamma_stepsize}): the analytical step is among the fastest; at the threshold the runs are noisier and slower; past it, the suboptimality stalls and does not recover within the budget, although every batch has the prescribed size. In panel (f) the tolerance $\samplesize{k}$ follows $\norm{Df(w_k)}^2$ at both $\gamma=0.20$ and $\gamma=0.80$.

\begin{table}[htbp]
\centering
\caption{Final suboptimality at $\gamma=0.80$ across step sizes (180 iterations).}
\begin{tabular}{lc}
\toprule
Step size $\eta$ & Final suboptimality \\
\midrule
$0.10/L$ & $9.1\times10^{-8}$ \\
$0.20/L$ (analytical, $\optstep$) & $1.3\times10^{-7}$ \\
$0.40/L$ (threshold) & $2.5\times10^{-4}$ \\
$0.80/L$ (beyond threshold) & $6.0\times10^{-3}$ \\
\bottomrule
\end{tabular}
\label{tab:high_gamma_stepsize}
\end{table}

On a quadratic, changing $\kappa = L/\mu$ also moves the optimal step $2/(L+\mu)$ of gradient descent, so a test of $\alpha^*(\gamma)$ there would be ambiguous. Figure~\ref{fig:exp_kappa_comparison} repeats panel (c) above at $\kappa \approx 6.6, 45.6, 434.2$ ($A=1.5,3,4$), together with the exact $\eta^*(\mu)$ for each $\kappa$. All three peak at nearly the same multiplier at every $\gamma$, and $\eta^*(\mu)$ is close to $\optstep$ throughout, so on this problem the conditioning does not affect the test.

\begin{figure}[htbp]
    \centering
    \includegraphics[width=\textwidth]{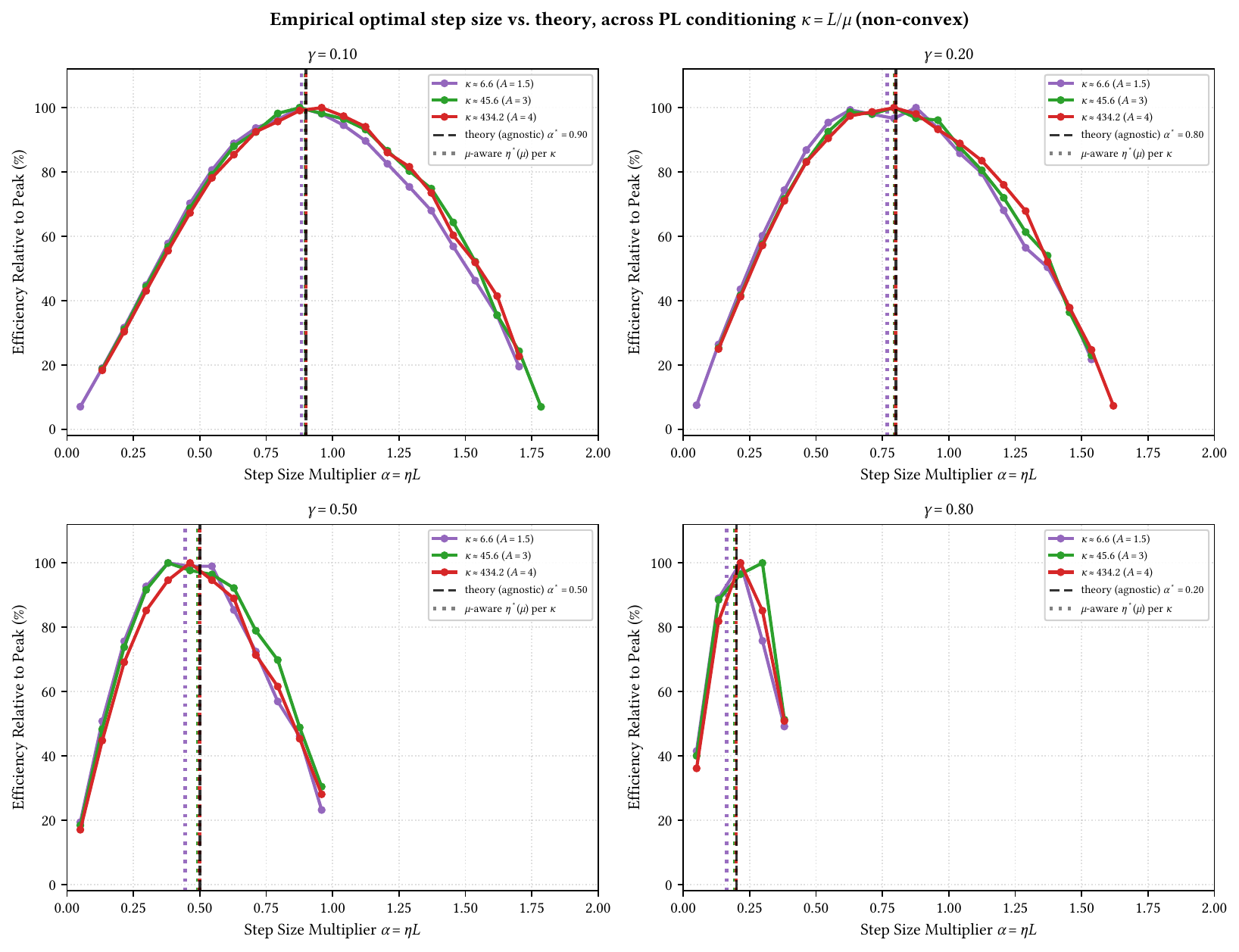}
    \caption{\textbf{The best step multiplier at three condition numbers.}
    Each panel repeats the step-size sweep of Figure~\ref{fig:exp_stepsize_robustness_full}c on the non-convex \PL{} problem~\eqref{eq:appendix_nonconvex_pl}, at a fixed $\gamma$, varying $A$ to set the problem's conditioning $\kappa$ to one of three levels. The horizontal axis is the step multiplier $\eta L$ and the vertical axis is efficiency~\eqref{eq:appendix_efficiency_def}. Flat tails where a method no longer reliably converges within the iteration budget are omitted rather than shown as if they were valid measurements.}
    \label{fig:exp_kappa_comparison}
\end{figure}

\subsection{The Feedback Parameter}
\label{sec:exp_gamma_sensitivity_appendix}

\begin{figure*}[htbp]
    \centering
    \includegraphics[width=\textwidth]{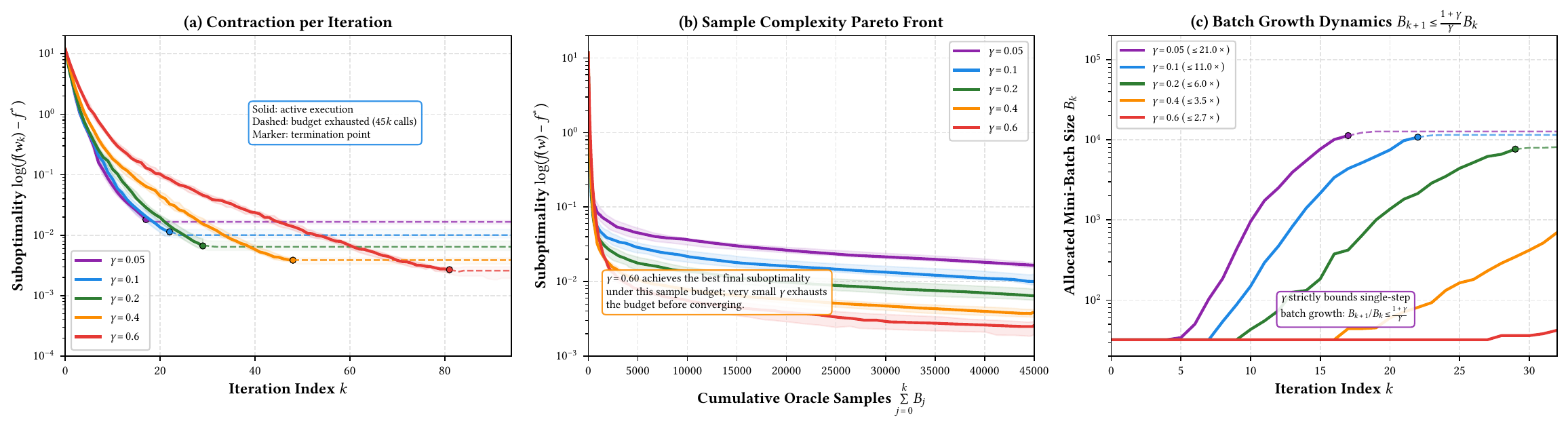}
    \caption{\textbf{Updates against samples for several feedback parameters $\gamma$.}
    Median $\pm$ interquartile range, 25 seeds; circular markers denote budget exhaustion ($45{,}000$ samples). \textbf{(a)} Suboptimality vs.\ iteration $k$. \textbf{(b)} Suboptimality vs.\ cumulative oracle samples $\sum B_j$. \textbf{(c)} Mini-batch size $B_k$ vs.\ iteration $k$.}
    \label{fig:exp_gamma_sensitivity_full}
\end{figure*}

Figure~\ref{fig:exp_gamma_sensitivity_full} sweeps $\gamma \in \{0.05, 0.10, 0.20, 0.40, 0.60\}$ under a fixed budget of $45{,}000$ oracle queries on the ill-conditioned streaming linear population risk
\begin{equation}
\label{eq:appendix_streaming_linear}
    \minimize \quad \tfrac{1}{2}(w-w^*)^\top \Sigma (w-w^*) \quad \overall w \in \R^{20}, \qquad \kappa \defeq L/\mu = 20,
\end{equation}
with persistent per-sample Gaussian label noise ($\sigma^2 \approx 2.625$); this is the same problem reused as Problem 1 in Section~\ref{sec:exp_benchmarks_appendix} below. A circular marker shows where each $\gamma$ exhausts its budget of $45{,}000$ samples and stops; the thin dashed line after it repeats the final value, so that all curves extend over the same range.

Smaller $\gamma$ contracts faster per iteration (Figure~\ref{fig:exp_gamma_sensitivity_full}a), matching the contraction factor $\rho$ of Theorem~\ref{thm:pl_convergence}, which tends to $1 - 1/\kappa$ as $\gamma \to 0$. But under a fixed sample budget (Figure~\ref{fig:exp_gamma_sensitivity_full}b), demanding tight early precision is costly: small $\gamma$ exhausts its budget in few updates before converging, while a larger $\gamma$ tolerates more noise, makes more updates within the same budget, and reaches a lower final suboptimality; among the values tested here, $\gamma=0.60$ performs best, summarized in Table~\ref{tab:gamma_sensitivity}. By construction of the tolerance update, $B_{k+1}/B_k \le (1+\gamma)/\gamma$ always holds; Figure~\ref{fig:exp_gamma_sensitivity_full}c shows the batch sizes.

\begin{table}[htbp]
\centering
\caption{Outcomes across $\gamma$ under a fixed $45{,}000$-sample budget.}
\begin{tabular}{lccc}
\toprule
$\gamma$ & Updates completed & Final suboptimality & Bound $(1+\gamma)/\gamma$ \\
\midrule
0.05 & 17 & $1.66\times10^{-2}$ & $21.0\times$ \\
0.20 & 29 & $6.42\times10^{-3}$ & $6.0\times$ \\
0.40 & 48 & $3.85\times10^{-3}$ & $3.5\times$ \\
0.60 & 81 & $2.59\times10^{-3}$ & $2.7\times$ \\
\bottomrule
\end{tabular}
\label{tab:gamma_sensitivity}
\end{table}

\subsection{Machine Learning Benchmarks across Problem Regimes}
\label{sec:exp_benchmarks_appendix}

Three problem regimes are evaluated. Problem 1 is the streaming linear population risk already introduced above (persistent label noise, $\sigma^2 \approx 2.625$; infinite data, so the noise variance never vanishes):
\[
    \minimize \quad \tfrac{1}{2}(w-w^*)^\top \Sigma (w-w^*) \quad \overall w \in \R^{20}, \qquad \kappa = 20.
\]
Problem 2 is non-convex Cauchy robust M-estimation under heavy-tailed label contamination:
\begin{equation}
\label{eq:appendix_cauchy_loss_benchmark}
    \minimize \quad \frac{1}{n} \sum_{i=1}^n \ln\left( 1 + \frac{(x_i^\top w - y_i)^2}{2 c^2} \right) + \frac{\lambda}{2} \norm{w}^2 \quad \overall w \in \R^{20},
\end{equation}
$x_i \sim \mathcal{N}(0, I_d/d)$, $n=1000$, $c=1.0$, with $20\%$ of labels corrupted by scale-$2.0$ Cauchy outliers; the derivative $\psi(r) = r/(1+r^2/(2c^2))$ is non-monotonic and redescending, so the problem is non-convex, with $L = (1/c^2)\norm{(1/n) X^\top X}_2 + \lambda$. Problem 3 is $\ell_2$-regularized logistic regression on the LIBSVM dataset \texttt{a9a}~\cite{chang2011libsvm}:
\begin{equation}
\label{eq:appendix_a9a_logistic}
    \minimize \quad \frac{1}{N}\sum_{i=1}^N \ln\big(1+e^{-y_i x_i^\top w}\big) + \frac{\lambda}{2}\norm{w}^2 \quad \overall w \in \R^{123}, \qquad N = 32{,}561, \quad \lambda = 1/N.
\end{equation}

\begin{figure*}[htbp]
    \centering
    \includegraphics[width=\textwidth]{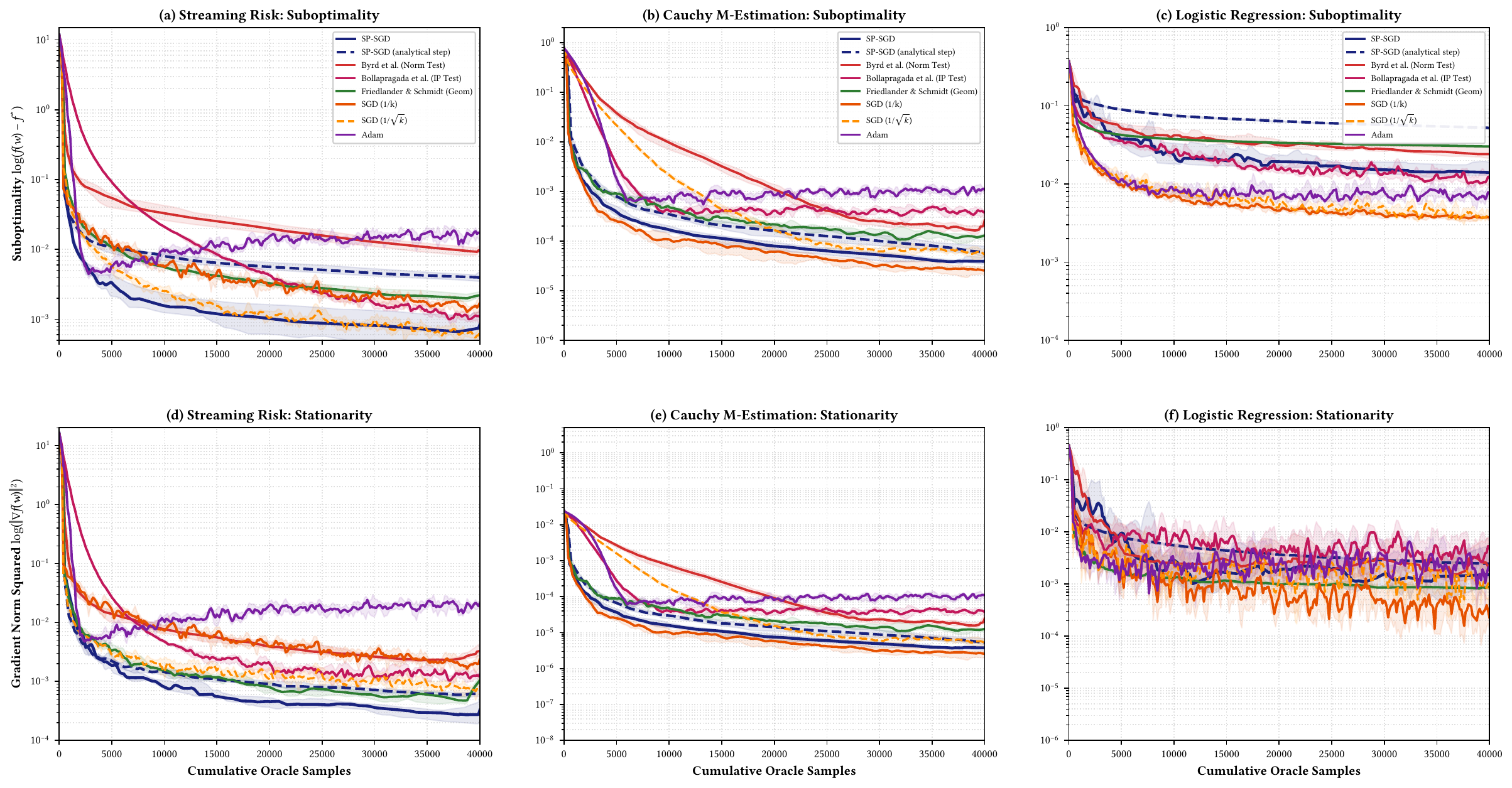}
    \caption{\textbf{SP-SGD against six baselines on Problems 1--3.}
    Median $\pm$ interquartile range across 12 seeds, versus cumulative oracle samples. \textbf{(a--c)} Suboptimality $f(w)-f^*$ on Problems 1, 2, 3 respectively. \textbf{(d--f)} Squared gradient norm $\norm{Df(w)}^2$ on the same three problems, same column order. Methods: SP-SGD, tuned and analytical; Byrd et al.~\cite{byrd2012sample}; Bollapragada et al.~\cite{bollapragada2018adaptive}; Friedlander \& Schmidt~\cite{friedlander2012hybrid}; fixed-batch SGD with $1/k$ and $1/\sqrt{k}$ step decay; Adam~\cite{kingma2014adam}.}
    \label{fig:exp_benchmarks_ml_full}
\end{figure*}

Eight methods are compared on each (SP-SGD, tuned and at its analytical step size $\optstep$; Byrd et al.~\cite{byrd2012sample}; Bollapragada et al.~\cite{bollapragada2018adaptive}; Friedlander \& Schmidt~\cite{friedlander2012hybrid}; fixed-batch SGD with $1/k$ and $1/\sqrt{k}$ decay; and Adam~\cite{kingma2014adam}), with final suboptimality reported in Table~\ref{tab:benchmark_subopt} and full trajectories shown in Figure~\ref{fig:exp_benchmarks_ml_full}.
On Problem 2, SP-SGD, tuned or at its analytical step size, outperforms every in-step adaptive-batch baseline and Adam.
On Problem 1, tuned SP-SGD similarly outperforms every baseline, though at its analytical step size it beats Byrd and Adam but trails Bollapragada and Friedlander.
A well-tuned fixed-schedule SGD baseline is a different comparison: on both Problems 1 and 2 it reaches a marginally lower value than SP-SGD, within the same order of magnitude, so SP-SGD's advantage on these two problems is specifically over the adaptive-batch literature it targets, not over hand-tuned fixed-schedule SGD.
On Problem 3 (\texttt{a9a}), the per-sample gradient variance is large, so meeting the prescribed tolerance requires larger batches and leaves fewer outer steps within the same sample budget: SP-SGD trails fixed SGD here.
The value $\sigma^2 = 3.5$ used for this problem is not a certified bound: it is the variance estimated at the initial point ($\approx 3.01$), rounded up. The exact per-sample variance over all $32{,}561$ samples, evaluated at every iterate of six runs, never exceeded $3.013$, so the bound held along the trajectory, which is where the analysis uses it; away from the trajectory the variance reaches about $10$. Since the derivative of the logistic loss is bounded by one, $(1/N)\sum_{i}\norm{x_i}^2 \approx 13.87$ is a certified bound. With it, SP-SGD at its analytical step size reaches $7.9 \times 10^{-2}$ instead of $5.2 \times 10^{-2}$ (median over 12 seeds).

\begin{table}[htbp]
\centering
\caption{Final suboptimality (median over 12 seeds) on Problems 1--3.}
\begin{tabular}{lccc}
\toprule
Method & Problem 1 & Problem 2 & Problem 3 (\texttt{a9a}) \\
\midrule
SP-SGD (tuned) & $8.4\times10^{-4}$ & $4.0\times10^{-5}$ & $1.4\times10^{-2}$ \\
SP-SGD (analytical) & $4.0\times10^{-3}$ & $5.8\times10^{-5}$ & $5.2\times10^{-2}$ \\
Byrd et al. & $9.6\times10^{-3}$ & $2.6\times10^{-4}$ & $2.4\times10^{-2}$ \\
Bollapragada et al. & $1.1\times10^{-3}$ & $3.7\times10^{-4}$ & $1.2\times10^{-2}$ \\
Friedlander \& Schmidt & $2.2\times10^{-3}$ & $1.3\times10^{-4}$ & $3.0\times10^{-2}$ \\
SGD ($1/k$) & $1.7\times10^{-3}$ & $2.6\times10^{-5}$ & $3.7\times10^{-3}$ \\
SGD ($1/\sqrt{k}$) & $6.6\times10^{-4}$ & $5.4\times10^{-5}$ & $3.7\times10^{-3}$ \\
Adam & $1.7\times10^{-2}$ & $1.1\times10^{-3}$ & $7.6\times10^{-3}$ \\
\bottomrule
\end{tabular}
\label{tab:benchmark_subopt}
\end{table}

The tuned step of SP-SGD was larger than the analytical one on all three problems; on Problem 2 the tuned multiplier is $\alpha = 1.25$. The analytical step $(1-\gamma)/L$ is a guarantee for the worst case, and as the tolerance decreases the method approaches gradient descent, whose steps are stable up to $2/L$.

The gradient norm and the suboptimality rank the methods differently (bottom and top rows of Figure~\ref{fig:exp_benchmarks_ml_full}): the gradient norm decreases quickly along directions of high curvature, while the suboptimality is governed by the slower directions of low curvature. On Problem 1 the norm test of Byrd et al.\ keeps doubling the batch and stalls at its cap $B_{\max} = 2000$. The inner-product test of Bollapragada et al.\ converges competitively once its step multiplier is tuned; this required a dedicated grid search, and an initial coarse search on Problem 2 chose a value about $100$ times worse. The geometric schedule of Friedlander and Schmidt is fixed in advance and does not follow the noise level.

\subsection{Accuracy at Stopping}
\label{sec:exp_stopping_certificate_appendix}

\begin{figure*}[htbp]
    \centering
    \includegraphics[width=\textwidth]{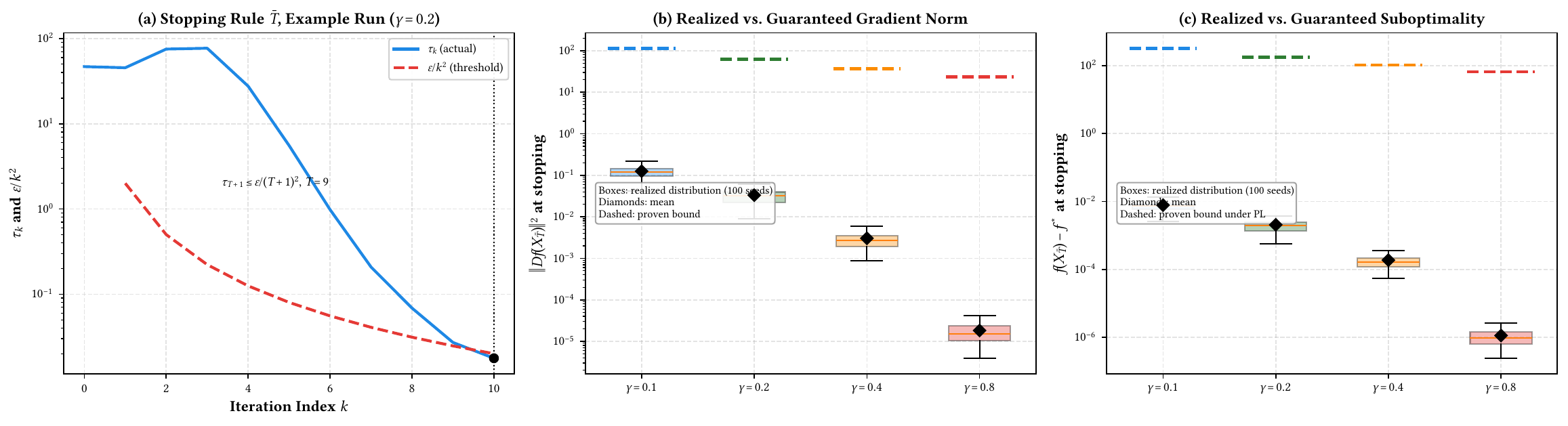}
    \caption{\textbf{The decreasing threshold $\bar T(\varepsilon)$ stops at a finite time, and both bounds hold with a large margin.}
    Non-convex \PL{} population risk~\eqref{eq:appendix_nonconvex_pl} ($A=3$), $\varepsilon=2.0$, $100$ seeds per $\gamma$.
    \textbf{(a)} One example run ($\gamma=0.20$): $\samplesize{k}$ against the threshold $\varepsilon/k^2$.
    \textbf{(b)} $\norm{Df(X_T)}^2$ at stopping, by $\gamma$; boxes show the distribution, diamonds the mean, dashed lines the bound of Theorem~\ref{thm:adaptive_stopping}.
    \textbf{(c)} $f(X_T)-f^*$ at stopping, against the \PL{} bound.}
    \label{fig:exp_stopping_certificate}
\end{figure*}

\begin{figure*}[htbp]
    \centering
    \includegraphics[width=\textwidth]{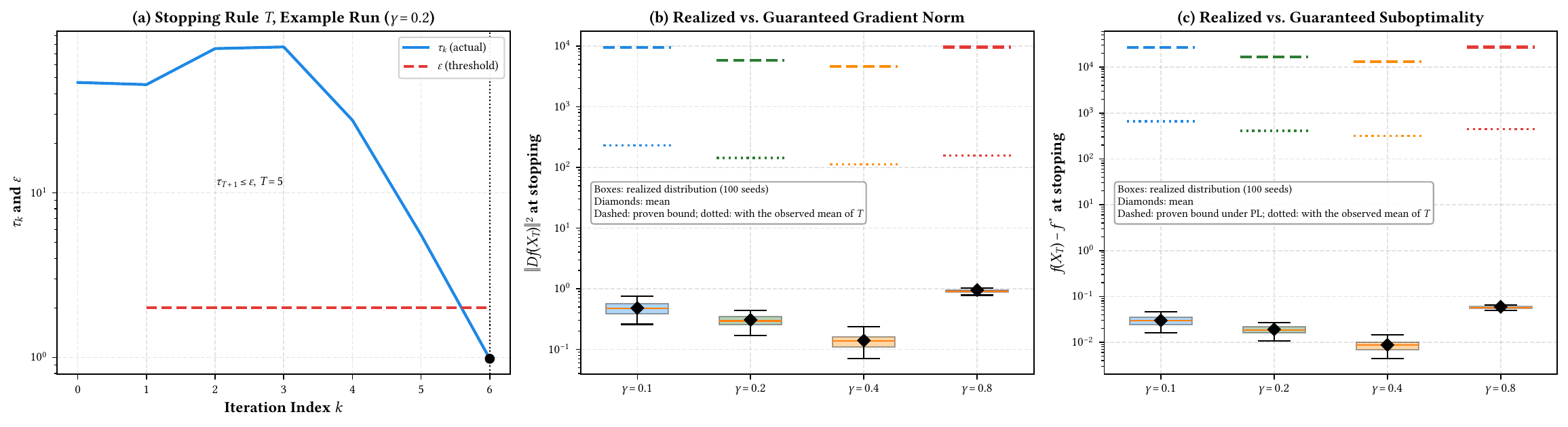}
    \caption{\textbf{The constant threshold $T(\varepsilon)$ stops earlier, and its bounds hold with a larger margin.}
    Same problem, $\varepsilon$ and seeds as Figure~\ref{fig:exp_stopping_certificate}.
    \textbf{(a)} One example run ($\gamma=0.20$): $\samplesize{k}$ against the threshold $\varepsilon$.
    \textbf{(b)}--\textbf{(c)} As in Figure~\ref{fig:exp_stopping_certificate}; dashed lines use the bound~\eqref{eq:flat_T} on $\E[T(\varepsilon)]$, dotted lines the observed mean of $T(\varepsilon)$.}
    \label{fig:exp_stopping_constant}
\end{figure*}

The trajectories in Figure~\ref{fig:exp_stepsize_robustness_full} are truncated by a wall-clock batch-size cutoff, not by a stopping rule. Figures~\ref{fig:exp_stopping_certificate} and~\ref{fig:exp_stopping_constant} run the two rules of~\eqref{eq:stopping_time_def}, the decreasing threshold $\bar T(\varepsilon)$ and the constant threshold $T(\varepsilon)$, with $\varepsilon = 2.0$ on the non-convex \PL{} population risk~\eqref{eq:appendix_nonconvex_pl} ($A=3$), for $\gamma\in\{0.10,0.20,0.40,0.80\}$, $100$ seeds each, with a floor of $32$ samples per batch, which only lowers the oracle variance below the tolerance. Panel (a) shows one example run, with $\samplesize{k}$ drawn against the threshold of the test on $\samplesize{k}$. Panels (b)--(c) compare $\norm{Df(X_T)}^2$ and $f(X_T)-f^*$ at stopping with the bounds of Theorem~\ref{thm:adaptive_stopping}; since these bound the expectation, Table~\ref{tab:stopping_slack} reports means. For $T(\varepsilon)$ the bound uses the bound~\eqref{eq:flat_T} on $\E[T(\varepsilon)]$, with $w$ and $\rho$ of Theorem~\ref{thm:pl_convergence} for $L = 8$ and $\mu = 0.1755$; the dotted lines show the bound with the observed mean of $T(\varepsilon)$ instead. All bounds hold with a large margin: for $\bar T$ the attained means are three to six orders of magnitude below the bound, and for $T$ about four. Most of the margin of $T$ comes from~\eqref{eq:flat_T}, which exceeds the observed mean stopping time by a factor of $75$ to $100$; the margin of both rules also reflects that the tolerance is set for the worst alignment of noise and gradient.

\begin{table}[htbp]
\centering
\caption{Mean values at stopping against the bounds of Theorem~\ref{thm:adaptive_stopping}, by $\gamma$ ($\varepsilon=2.0$, $100$ seeds; standard errors at most $6\%$ of the means). For $T(\varepsilon)$ the bound uses~\eqref{eq:flat_T} on $\E[T(\varepsilon)]$, given in brackets next to the observed mean.}
\begin{tabular}{llccccc}
\toprule
rule & $\gamma$ & mean $T$ & $\norm{Df(X_T)}^2$ & bound & $f(X_T)-f^*$ & \PL{} bound \\
\midrule
$\bar T(\varepsilon)$ & 0.10 & $6.0$   & $1.3\times10^{-1}$ & $115$  & $7.8\times10^{-3}$ & $327$ \\
 & 0.20 & $9.7$   & $3.3\times10^{-2}$ & $62.5$ & $2.1\times10^{-3}$ & $178$ \\
 & 0.40 & $21.9$  & $3.0\times10^{-3}$ & $36.5$ & $1.9\times10^{-4}$ & $104$ \\
 & 0.80 & $146.0$ & $1.8\times10^{-5}$ & $23.4$ & $1.1\times10^{-6}$ & $66.8$ \\
\midrule
$T(\varepsilon)$ & 0.10 & $4.0$ \ $[388]$  & $4.8\times10^{-1}$ & $9.5\times10^{3}$ & $3.0\times10^{-2}$ & $2.7\times10^{4}$ \\
 & 0.20 & $5.0$ \ $[441]$  & $3.1\times10^{-1}$ & $5.8\times10^{3}$ & $1.9\times10^{-2}$ & $1.7\times10^{4}$ \\
 & 0.40 & $8.0$ \ $[605]$  & $1.4\times10^{-1}$ & $4.6\times10^{3}$ & $8.8\times10^{-3}$ & $1.3\times10^{4}$ \\
 & 0.80 & $22.9$ \ $[2056]$ & $9.5\times10^{-1}$ & $9.7\times10^{3}$ & $5.9\times10^{-2}$ & $2.8\times10^{4}$ \\
\bottomrule
\end{tabular}
\label{tab:stopping_slack}
\end{table}

\begin{figure*}[htbp]
    \centering
    \includegraphics[width=\textwidth]{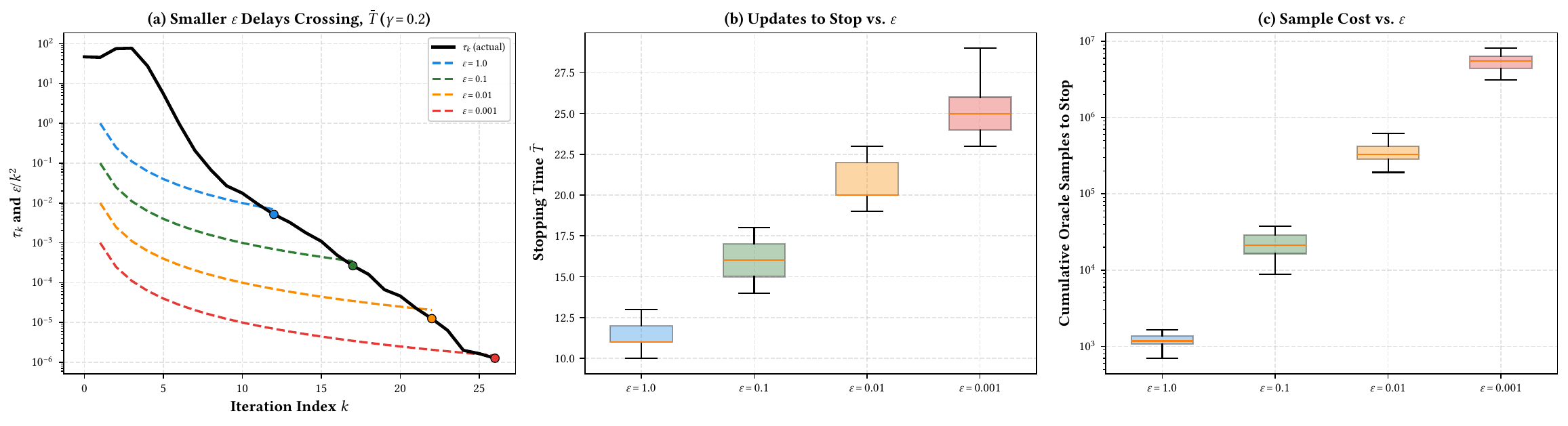}
    \caption{\textbf{A smaller $\varepsilon$ costs little in updates but much in samples: decreasing threshold $\bar T(\varepsilon)$.}
    Same problem as Figure~\ref{fig:exp_stopping_certificate}, $\gamma=0.20$, $30$ seeds per $\varepsilon$.
    \textbf{(a)} One example run: $\samplesize{k}$ against the four thresholds $\varepsilon/k^2$.
    \textbf{(b)} Stopping time against $\varepsilon$.
    \textbf{(c)} Cumulative samples until the stop against $\varepsilon$.}
    \label{fig:exp_stopping_certificate_eps_sweep}
\end{figure*}

\begin{figure*}[htbp]
    \centering
    \includegraphics[width=\textwidth]{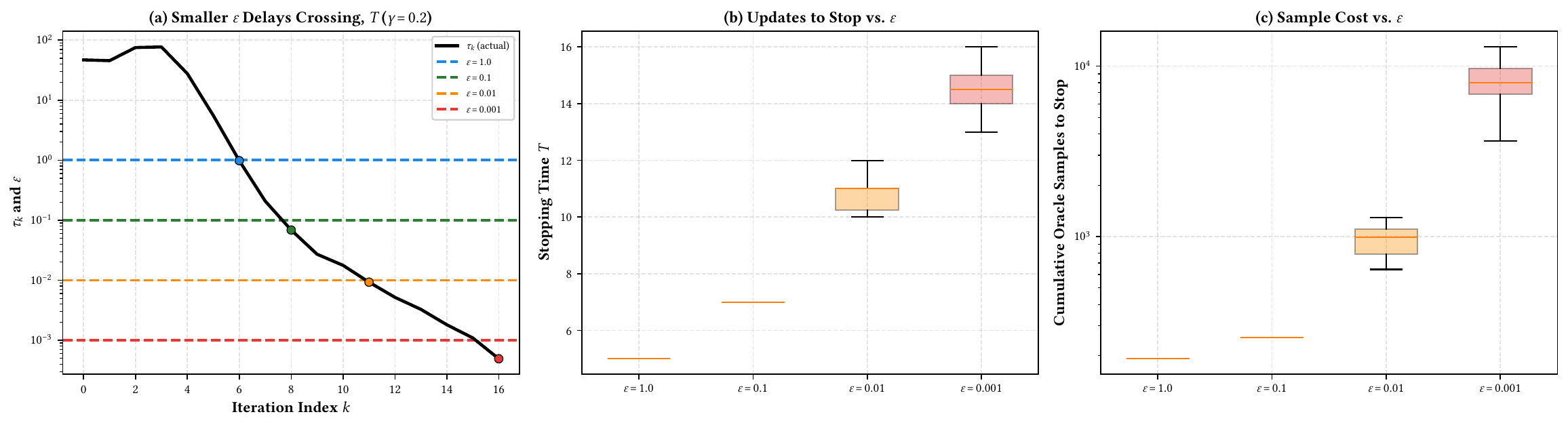}
    \caption{\textbf{The same sweep for the constant threshold $T(\varepsilon)$.}
    As in Figure~\ref{fig:exp_stopping_certificate_eps_sweep}, with the thresholds $\varepsilon$ in panel (a). For $\varepsilon \in \{1, 0.1\}$ the samples are dominated by the batch floor of $32$.}
    \label{fig:exp_stopping_constant_eps_sweep}
\end{figure*}

Figures~\ref{fig:exp_stopping_certificate_eps_sweep} and~\ref{fig:exp_stopping_constant_eps_sweep} fix $\gamma=0.20$ and sweep $\varepsilon\in\{1,0.1,0.01,0.001\}$ ($30$ seeds each, cumulative samples capped at $2\times10^7$; no run reached the cap). For both rules the stopping time grows slowly as $\varepsilon$ decreases, while the samples grow by about one order of magnitude per order of $\varepsilon$, since the batches near the stop are of order $\sigma^2$ divided by the threshold (Table~\ref{tab:stopping_eps_cost}). At equal $\varepsilon$ the two rules give different guarantees, so the columns are not a comparison at equal accuracy: $\bar T$ stops later, at a threshold smaller by the factor $(T+1)^2$, and its guarantee is correspondingly tighter. At $\varepsilon = 0.001$ the mean $\norm{Df(X_T)}^2$ was $2.7\times10^{-6}$ for $\bar T$ and $1.9\times10^{-3}$ for $T$. A comparison at equal guaranteed accuracy follows.

\begin{table}[htbp]
\centering
\caption{Cost of a smaller $\varepsilon$ at $\gamma=0.20$ (median over $30$ seeds).}
\begin{tabular}{lcccc}
\toprule
 & \multicolumn{2}{c}{$\bar T(\varepsilon)$} & \multicolumn{2}{c}{$T(\varepsilon)$} \\
$\varepsilon$ & stopping time & samples & stopping time & samples \\
\midrule
1     & 11 & $1.18\times10^3$ & 5  & $1.92\times10^2$ \\
0.1   & 16 & $2.11\times10^4$ & 7  & $2.56\times10^2$ \\
0.01  & 20 & $3.32\times10^5$ & 11 & $9.90\times10^2$ \\
0.001 & 25 & $5.56\times10^6$ & 14 & $8.03\times10^3$ \\
\bottomrule
\end{tabular}
\label{tab:stopping_eps_cost}
\end{table}

\begin{figure*}[htbp]
    \centering
    \includegraphics[width=\textwidth]{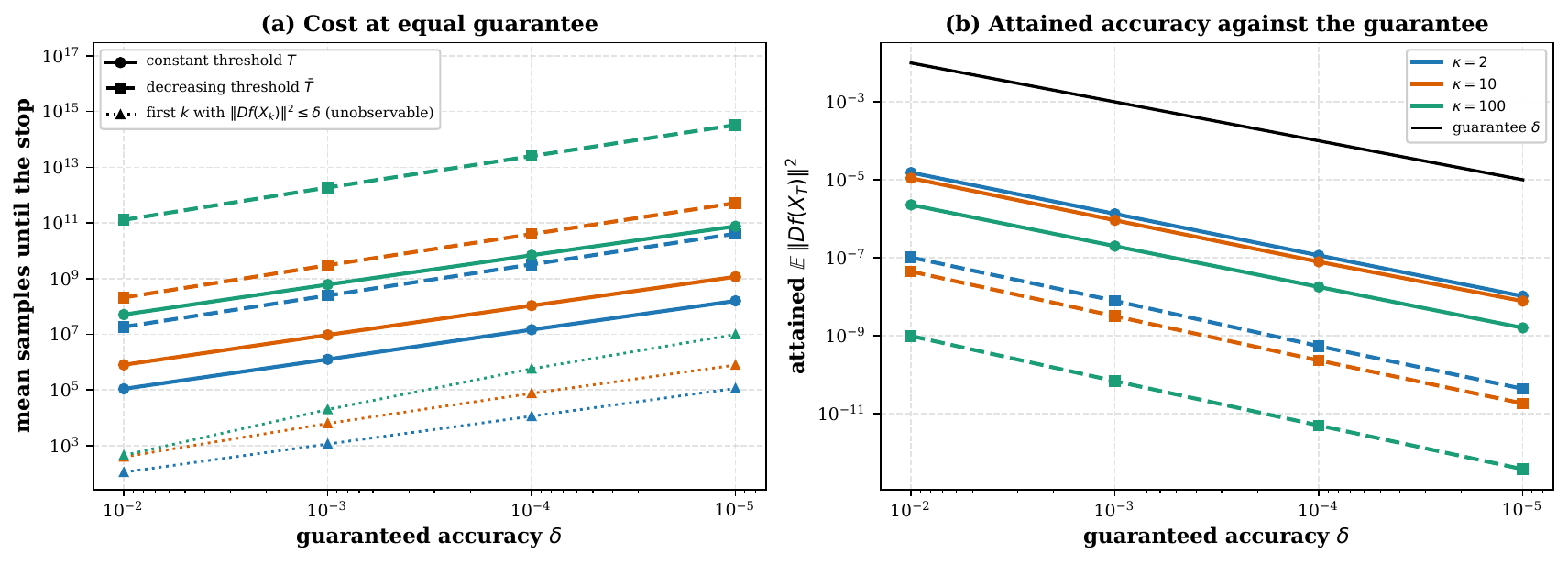}
    \caption{\textbf{At equal guaranteed accuracy the constant threshold is far cheaper.}
    \PL{} quadratics, $d = 5$, $\gamma = 0.5$, $\kappa \in \{2, 10, 100\}$, $300$ runs; for each $\delta$, $\varepsilon$ is set so that the bound of Theorem~\ref{thm:adaptive_stopping} equals $\delta$.
    \textbf{(a)} Mean samples until the stop, with the unobservable first time at which $\norm{Df(X_k)}^2 \le \delta$ for reference.
    \textbf{(b)} Attained $\E[\norm{Df(X_T)}^2]$ against the guarantee $\delta$.}
    \label{fig:exp_stopping_equal_guarantee}
\end{figure*}

Figure~\ref{fig:exp_stopping_equal_guarantee} compares the rules at equal guaranteed accuracy, the comparison that matters in use: for each target $\delta$, $\varepsilon$ is set so that the bound of Theorem~\ref{thm:adaptive_stopping} equals $\delta$, with~\eqref{eq:flat_T} for $T$. On \PL{} quadratics ($d = 5$, $\gamma = 0.5$, $\kappa \in \{2, 10, 100\}$, $300$ runs), $T$ used $170$ to $4400$ times fewer samples than $\bar T$ (panel a), although its bound is the looser of the two. Both attained an accuracy far below $\delta$: below $2 \cdot 10^{-3}\delta$ for $T$ and below $2 \cdot 10^{-5}\delta$ for $\bar T$ (panel b). The unobservable first time at which $\norm{Df(X_k)}^2 \le \delta$ came three to five orders of magnitude earlier in samples than $T$; this gap is the price of a guarantee that holds for every oracle with the second-moment bound of Definition~\ref{def:controlled_oracle}.

\newcommand{\algrow}{\rule[-2.4ex]{0pt}{6.2ex}}   %
\newcommand{\extalg}[3]{%
\begin{center}
\serifbox{0.8\linewidth}{
\refstepcounter{algocounter}%
\textbf{Alg.~\thealgocounter: #1}#2
\vspace{1mm}\serifrule\vspace{2mm}
#3
\vspace{1mm}
}
\end{center}}

\section{Extensions Beyond the Analysis}
\label{sec:appendix_extensions}

The principle of SP-SGD, a tolerance fixed before sampling from the previous step, does not depend on the form of the step. The extensions below have been run but are not covered by the analysis of the main text. In each of them the tolerance is driven by a quantity that vanishes at a solution, as $\norm{G_k}^2$ does in Algorithm~\ref{alg:retrospective_control} for unconstrained smooth problems. The results are empirical. \new{In Tables~\ref{tab:ext_curvature}, \ref{tab:ext_proximal}, \ref{tab:ext_riemannian} and~\ref{tab:ext_momentum} the baselines are tuned for every reported budget on seeds separate from the evaluation seeds; in the wall-clock comparison of Table~\ref{tab:ext_riemannian} the selection favours the baselines further (see its caption). Sections~\ref{subsec:ext_penalty}, \ref{subsec:ext_plugin} and~\ref{subsec:ext_floor} compare with fixed alternatives, which are not tuned: a fixed penalty parameter, a fixed number of samples under the logarithm with a fixed decreasing step, and the norm test with a fixed $\theta$; the ascent step of the penalty parameter in Section~\ref{subsec:ext_penalty} is chosen on seeds separate from the evaluation seeds.} SP-SGD uses constants fixed in advance (Table~\ref{tab:ext_penalty} uses the known $\sigma^2$ instead): $\gamma = 1/2$, an initial batch of $8$ samples at $X_0$, whose empirical variance $S_0^2$ gives $\samplesize{0} = S_0^2/8$, and batch sizes set from the empirical variance of the previous batch.

\subsection{Curvature Adaptation}
\label{subsec:ext_curvature}

\extalg{SP-SGD with curvature adaptation}{\label{alg:ext_curvature}}{%
\begin{equation*}
\begin{aligned}
    \algrow G_k &\defeq \oracleG(X_k, \samplesize{k}, \xi_k) \\
    \algrow X_{k+1} &\defeq X_k - (1-\gamma)\Lambda_k^{-1}G_k \\
    \algrow \samplesize{k+1} &\defeq \frac{\gamma}{1+\gamma}\big( G_k^\top\Lambda_k^{-1}G_k + \samplesize{k} \big) \\
    \algrow D_k &\defeq X_{k+1} - X_k, \qquad q_k \defeq D_k^\top\Lambda_k D_k \\
    \algrow \Lambda_{k+1} &\defeq \Lambda_k + \max\Big( \hat c_k - q_k,\, -\frac{\norm{D_k}^4}{2\,D_k^\top\Lambda_k^{-1}D_k} \Big)\frac{D_kD_k^\top}{\norm{D_k}^4}
\end{aligned}
\end{equation*}
\vspace{0.5mm}
\noindent where
\vspace{1mm}

\hspace{1em}\begin{tabular}{@{}l@{\quad}l}
    $\gamma$, $X_0$, $\samplesize{0}$ & as in Algorithm~\ref{alg:retrospective_control} \\
    $\Lambda_0 \succ 0$ & initial curvature matrix, diagonal or full \\
    $\oracleG$ & variance at most $\samplesize{k}$ in the norm $v \mapsto (v^\top\Lambda_k^{-1}v)^{1/2}$ \\
    $\hat c_k$ & curvature along $D_k$, from the samples of $G_k$ evaluated also at $X_{k+1}$
\end{tabular}}

Algorithm~\ref{alg:ext_curvature} takes the step and the tolerance in the geometry of a symmetric positive definite matrix $\Lambda_k$. For a fixed $\Lambda$ it is Algorithm~\ref{alg:retrospective_control} with $L = 1$ after the change of variables $x = \Lambda^{-1/2}z$, and the analysis applies if $f$ is $1$-smooth in the metric of $\Lambda$, that is, if $\Lambda$ bounds the curvature of $f$ from above. The estimate $\hat c_k$ of the curvature $\inner{Df(X_{k+1}) - Df(X_k)}{D_k}$ along the step reuses the samples of $G_k$: each is evaluated also at $X_{k+1}$, so no further samples are drawn, and the estimate becomes more precise as the batches grow. Since $D_k$ is computed from the same samples, the estimate is not exactly unbiased given $D_k$; the dependence weakens as the batches grow. The update sets the curvature of the model along $D_k$ to the estimate, up or down; it is the least change of $\Lambda_k$ with this property, and a decrease is limited to half of the largest one that keeps $\Lambda_{k+1}$ positive definite. In the diagonal variant $D_kD_k^\top$ is replaced by its diagonal and each entry stays above half its previous value; with a scalar model, $L_{k+1} = \max(\hat c_k/\norm{D_k}^2, L_k/2)$. The matrix $\Lambda_{k+1}$ is used from the next step on, so it is fixed before the next batch is drawn. With curvature adaptation the batches have at least $16$ samples, so that every estimate uses at least that many. The matrix starts from $\Lambda_0 = c_0 I$, with $c_0$ the curvature measured on the initial $8$ samples along a short step in the direction $-G_0$.

\begin{table}[h]
\centering
\small
\begin{tabular}{llcccc}
\toprule
 & & \multicolumn{2}{c}{quadratic, $\kappa = 100$} & \multicolumn{2}{c}{stochastic Rosenbrock} \\
 & tuning & axis-aligned & rotated & $10^4$ samples & $10^6$ samples \\
\midrule
SP-SGD, scalar $L$ & none & $5.5 \cdot 10^{-3}$ & $5.5 \cdot 10^{-3}$ & -- & -- \\
SP-SGD, diagonal $\Lambda_k$ & none & $2.0 \cdot 10^{-6}$ & $\mathbf{9.9 \cdot 10^{-4}}$ & $1.4 \cdot 10^{-1}$ & $2.4 \cdot 10^{-5}$ \\
SP-SGD, full $\Lambda_k$ & none & $3.9 \cdot 10^{-6}$ & $4.3 \cdot 10^{-6}$ & $1.8 \cdot 10^{-5}$ & $5.3 \cdot 10^{-8}$ \\
SP-SGD, scalar $L$, momentum $\beta = 0.9$ & none & $3.7 \cdot 10^{-5}$ & $3.7 \cdot 10^{-5}$ & -- & -- \\
SP-SGD, full $\Lambda_k$, momentum $\beta = 0.9$ & none & $4.7 \cdot 10^{-6}$ & $9.5 \cdot 10^{-6}$ & $1.8 \cdot 10^{-5}$ & $9.9 \cdot 10^{-8}$ \\
SGD, tail-averaged & per budget & $2.4 \cdot 10^{-6}$ & $2.4 \cdot 10^{-6}$ & $1.3 \cdot 10^{-5}$ & $1.1 \cdot 10^{-8}$ \\
AdaGrad & per budget & $2.5 \cdot 10^{-5}$ & $\mathbf{1.5 \cdot 10^{-4}}$ & $1.2 \cdot 10^{-4}$ & $1.5 \cdot 10^{-7}$ \\
Adam & per budget & $3.2 \cdot 10^{-4}$ & $\mathbf{4.0 \cdot 10^{-4}}$ & $4.7 \cdot 10^{-5}$ & \new{$1.9 \cdot 10^{-7}$} \\
\bottomrule
\end{tabular}
\caption{Curvature adaptation: mean $f - f^*$. Quadratic: $f(x) = \E[(a^\top x - b)^2]/2$ with $\E[aa^\top] = \operatorname{diag}(1, 100)$, unrotated or rotated by $30^\circ$, from the starting point $(10, 3)$ in both; entries in bold are those of coordinate-wise methods, which depend on the rotation, while the other methods differ between the two problems only through the starting point relative to the axes of the problem; after $10^6$ samples, $30$ seeds. Stochastic Rosenbrock: $f_\xi(x) = (a - x_1)^2 + 100\,c\,(x_2 - x_1^2)^2$ with $a \sim \mathcal{N}(1, 0.1^2)$ and a log-normal factor $c$ of mean $1$, from $(-1.2, 1)$, $30$ seeds; it has no global smoothness constant, so SP-SGD with a fixed scalar $L$ is not run on it. SP-SGD rows with $\Lambda_k$ use Algorithm~\ref{alg:ext_curvature} with the full or diagonal update; momentum rows use Algorithm~\ref{alg:ext_momentum} (Table~\ref{tab:ext_momentum}), and on the Rosenbrock function exclude the $11$ of $30$ runs that diverged. SP-SGD uses the step $(1-\gamma)/L$ with the true $L$ or $(1-\gamma)\Lambda_k^{-1}$, with $\gamma = 1/2$. The baselines use batch size $1$ and a constant step chosen for each budget from a $16$-point logarithmic grid on $10$ seeds separate from the $30$ reported; for Adam after $10^6$ samples on the Rosenbrock function the step was chosen at the end of that grid and is taken from a wider $20$-point grid. Tail averaging averages the iterates of the second half of the run.}
\label{tab:ext_curvature}
\end{table}

On the Rosenbrock function the full model is better than the diagonal one by more than two orders of magnitude at both budgets: the valley is curved and not aligned with the axes, so only the full model can follow it, as quasi-Newton methods do in the deterministic case. Unlike there, the gain over SGD is limited: after $10^4$ samples SP-SGD with the full model is close to tail-averaged SGD with a step tuned for the budget, and after $10^6$ samples about five times behind it. Curvature shortens the transient phase but does not lower the error set by the noise, which the tuned SGD reaches.

Two changes that leave the tolerance rule unchanged were also tried. Doubling the step of SP-SGD reduced the error after $10^6$ samples about threefold with the scalar $L$ on the quadratic and about fourfold with the diagonal $\Lambda_k$ on the Rosenbrock function; with the full $\Lambda_k$ it left the error on the Rosenbrock function about unchanged and increased it about threefold on the quadratic. Tail averaging of the SP-SGD iterates changed the errors after $10^6$ samples by at most a factor of $1.4$; after $10^4$ samples it increased them up to about thirtyfold, since the averaging window still contained the transient.

The step of tail-averaged SGD was not critical on these problems. After $10^6$ samples on the quadratic, all tested steps between $4.6 \cdot 10^{-5}$ and $3.2 \cdot 10^{-3}$ gave errors between $1.7 \cdot 10^{-6}$ and $2.7 \cdot 10^{-6}$; on the Rosenbrock function after $10^6$ samples, steps from a quarter to four times the tuned one changed the error by at most about $50\%$. The tuned step does depend on the budget: on the Rosenbrock function it decreased sixfold from $10^4$ to $10^6$ samples, the step tuned for $10^4$ samples gave a $30$ times larger error after $10^6$ samples, and twice that step diverged in some runs. On these low-dimensional problems a constant step tuned for the budget therefore reaches the noise floor, and the comparison measures what SP-SGD attains with constants fixed in advance.

\subsection{Proximal and Constrained Steps}
\label{subsec:ext_proximal}

\extalg{Proximal SP-SGD}{\label{alg:ext_proximal}}{%
\begin{equation*}
\begin{aligned}
    \algrow G_k &\defeq \oracleG(X_k, \samplesize{k}, \xi_k) \\
    \algrow X_{k+1} &\defeq \operatorname{prox}_{\eta h}\big(X_k - \eta G_k\big) \\
    \algrow \samplesize{k+1} &\defeq \frac{\gamma}{1+\gamma}\Big( \Big\|\frac{X_k - X_{k+1}}{\eta}\Big\|^2 + \samplesize{k} \Big)
\end{aligned}
\end{equation*}
\vspace{0.5mm}
\noindent where
\vspace{1mm}

\hspace{1em}\begin{tabular}{@{}l@{\quad}l}
    $\eta$, $\gamma$, $X_0$, $\samplesize{0}$ & as in Algorithm~\ref{alg:retrospective_control} \\
    $h$ & the nonsmooth part of $F = f + h$, with a computable prox
\end{tabular}}

At a solution of $F = f + h$ the gradient $Df$ need not vanish, so Algorithm~\ref{alg:ext_proximal} drives the tolerance by the squared gradient mapping. As the tolerance decreases, the iteration approaches the deterministic proximal gradient method, which identifies the active structure of a solution, its support or its active constraints, after finitely many steps under the usual nondegeneracy condition. The prox is evaluated once per update, which matters when it is expensive. The step and the prox can be taken in the metric of the matrix $\Lambda_k$ of Algorithm~\ref{alg:ext_curvature}.

\begin{table}[h]
\centering
\small
\begin{tabular}{llcccc}
\toprule
 & & \multicolumn{2}{c}{$\ell_1$-regularized least squares} & \multicolumn{2}{c}{least squares on the sphere} \\
 & tuning & $F - F^*$ & wrong support & $F - F^*$ & $\big|\norm{x} - 1\big|$ \\
\midrule
SP-SGD, prox, estimated scalar $L$ & none & $1.9 \cdot 10^{-6}$ & $0$ & $1.4 \cdot 10^{-5}$ & $< 10^{-16}$ \\
SP-SGD, prox, estimated diagonal $\Lambda_k$ & none & $9.8 \cdot 10^{-7}$ & $0$ & -- & -- \\
prox-SGD, tail-averaged & per budget & \new{$1.5 \cdot 10^{-6}$} & $16$ & \new{$2.2 \cdot 10^{-5}$} & \new{$6.2 \cdot 10^{-7}$} \\
subgradient SGD, tail-averaged & per budget & \new{$1.8 \cdot 10^{-6}$} & $16$ & \new{$3.8 \cdot 10^{-5}$} & \new{$4.2 \cdot 10^{-6}$} \\
RDA & per budget & $1.8 \cdot 10^{-4}$ & $0$ & -- & -- \\
\bottomrule
\end{tabular}
\caption{Proximal steps after $10^6$ samples, mean over $20$ seeds. $\ell_1$: $d = 20$, four nonzero coordinates in the solution; wrong support counts coordinates whose zero pattern differs from the solution. Sphere: $d = 10$, the constraint $\norm{x} = 1$ through the exact penalty $\rho\,\big|\norm{x} - 1\big|$, active at the solution. SP-SGD estimates the curvature with the rule of Algorithm~\ref{alg:ext_curvature} and used $21$ to $49$ prox evaluations, the baselines $10^6$. \new{The baselines use batch size $1$ and a constant step chosen for each budget from a $20$-point logarithmic grid on $10$ seeds separate from the $20$ reported; the chosen steps are inside the grids.}}
\label{tab:ext_proximal}
\end{table}

\subsection{Riemannian Steps}
\label{subsec:ext_riemannian}

\extalg{Riemannian SP-SGD}{\label{alg:ext_riemannian}}{%
\begin{equation*}
\begin{aligned}
    \algrow G_k &\defeq \oracleG(X_k, \samplesize{k}, \xi_k) \in T_{X_k}\mathcal{M} \\
    \algrow X_{k+1} &\defeq R_{X_k}\big(-\eta G_k\big) \\
    \algrow \samplesize{k+1} &\defeq \frac{\gamma}{1+\gamma}\big( \norm{G_k}^2 + \samplesize{k} \big)
\end{aligned}
\end{equation*}
\vspace{0.5mm}
\noindent where
\vspace{1mm}

\hspace{1em}\begin{tabular}{@{}l@{\quad}l}
    $\eta$, $\gamma$, $X_0$, $\samplesize{0}$ & as in Algorithm~\ref{alg:retrospective_control} \\
    $\mathcal{M}$, $R$ & the manifold and a retraction; $\oracleG$ estimates the Riemannian gradient
\end{tabular}}

In Algorithm~\ref{alg:ext_riemannian} the tolerance is driven by the norm of the Riemannian gradient estimate. The curvature estimate of Algorithm~\ref{alg:ext_curvature} carries over with the curvature term of the manifold added to the secant. A retraction is computed once per update, so the cost of an expensive retraction is spread over a batch.

\begin{table}[h]
\centering
\small
\begin{tabular}{llcccc}
\toprule
 & & \multicolumn{2}{c}{Procrustes regression} & \multicolumn{2}{c}{top-$k$ PCA} \\
 & tuning & $10$\,s & $40$\,s & $10$\,s & $40$\,s \\
\midrule
Riemannian SP-SGD, estimated $L$ & none & $8.2 \cdot 10^{-2}$ & $1.7 \cdot 10^{-2}$ & $7.5 \cdot 10^{-3}$ & $1.8 \cdot 10^{-3}$ \\
best mini-batch Riemannian SGD & per budget & $6.8 \cdot 10^{-2}$ & $1.7 \cdot 10^{-2}$ & $1.4 \cdot 10^{-2}$ & $2.7 \cdot 10^{-3}$ \\
plain SGD with periodic projection & per budget & $2.8 \cdot 10^{-1}$ & $7.3 \cdot 10^{-2}$ & -- & -- \\
stochastic power method & per budget & -- & -- & $2.8 \cdot 10^{-2}$ & $6.2 \cdot 10^{-3}$ \\
\bottomrule
\end{tabular}
\caption{Riemannian steps on the Stiefel manifold $\mathrm{St}(1000, 50)$: mean $f - f^*$ after $10$ and $40$ seconds of wall-clock time, single thread, $3$ seeds. Procrustes regression with an active orthogonality constraint; top-$k$ PCA with eigengap $0.6 \to 0.4$. The mini-batch baselines comprise about $50$ configurations per problem (batch sizes from $1$ to $1024$, constant and decreasing steps, step constants), each tuned in two rounds on a separate seed with runs of $10$\,s, or $20$\,s in the first round of top-$k$ PCA; their row gives, in each column, the best of them on the evaluation seeds. The tuning time is not included in the reported times. SP-SGD estimates $L$ with the rule of Algorithm~\ref{alg:ext_curvature}, re-evaluating at most $4096$ samples of each batch, and made about $50$ updates; its time includes the variance and curvature estimates of each batch.}
\label{tab:ext_riemannian}
\end{table}

\subsection{Momentum}
\label{subsec:ext_momentum}

\extalg{SP-SGD with Nesterov momentum}{\label{alg:ext_momentum}}{%
\begin{equation*}
\begin{aligned}
    \algrow Y_k &\defeq X_k + \beta(X_k - X_{k-1}) \\
    \algrow G_k &\defeq \oracleG(Y_k, \samplesize{k}, \xi_k) \\
    \algrow X_{k+1} &\defeq Y_k - \eta G_k \\
    \algrow \samplesize{k+1} &\defeq \frac{\gamma}{1+\gamma}\Big( (1-\beta^2)\Big\|\frac{X_{k+1} - X_k}{\eta}\Big\|^2 + \samplesize{k} \Big)
\end{aligned}
\end{equation*}
\vspace{0.5mm}
\noindent where
\vspace{1mm}

\hspace{1em}\begin{tabular}{@{}l@{\quad}l}
    $\eta$, $\gamma$, $X_0$, $\samplesize{0}$ & as in Algorithm~\ref{alg:retrospective_control} \\
    $\beta \in [0, 1)$ & momentum parameter, $X_{-1} \defeq X_0$
\end{tabular}}

In Algorithm~\ref{alg:ext_momentum} the gradient is estimated at the extrapolated point and the tolerance is driven by the displacement; with curvature adaptation the step is $(1-\gamma)\Lambda_k^{-1}G_k$ and the curvature is measured between $Y_k$ and $X_{k+1}$. With a scalar curvature, momentum compensates for the conditioning: $\beta = 0.9$ reduced the error on the quadratic about $150$-fold, with about seven times fewer updates (Table~\ref{tab:ext_momentum}). With a full $\Lambda_k$, which already compensates for the conditioning, $\beta = 0.9$ was about $1.2$ and $2.2$ times worse on the two quadratics; on the Rosenbrock function it did not reduce the error, and $11$ of $30$ runs diverged. Larger values were worse: with $\beta \in \{0.95, 0.98, 0.99\}$ the error on the quadratics after $10^6$ samples was larger than with $\beta = 0.9$ for every model, and on the Rosenbrock function $10$ to $17$ of $30$ runs diverged with the full $\Lambda_k$. A safeguard that removes the remaining divergences without making the step depend on the current batch is open.

\begin{table}[h]
\centering
\small
\begin{tabular}{llccccc}
\toprule
 & & \multicolumn{2}{c}{quadratic, $\kappa = 100$} & \multicolumn{3}{c}{stochastic Rosenbrock} \\
 & $\beta$ & axis-aligned & rotated & $10^4$ samples & $10^6$ samples & diverged \\
\midrule
SP-SGD, scalar $L$ & $0$ & $5.5 \cdot 10^{-3}$ & $5.5 \cdot 10^{-3}$ & -- & -- & -- \\
 & $0.5$ & $9.9 \cdot 10^{-4}$ & $9.9 \cdot 10^{-4}$ & -- & -- & -- \\
 & $0.9$ & $3.7 \cdot 10^{-5}$ & $3.7 \cdot 10^{-5}$ & -- & -- & -- \\
SP-SGD, adaptive scalar $L_k$ & $0$ & $1.4 \cdot 10^{-3}$ & $1.3 \cdot 10^{-3}$ & -- & -- & -- \\
 & $0.5$ & $4.7 \cdot 10^{-4}$ & $4.4 \cdot 10^{-4}$ & -- & -- & -- \\
 & $0.9$ & $1.8 \cdot 10^{-4}$ & $1.9 \cdot 10^{-4}$ & -- & -- & -- \\
SP-SGD, full $\Lambda_k$ & $0$ & $3.9 \cdot 10^{-6}$ & $4.3 \cdot 10^{-6}$ & $1.8 \cdot 10^{-5}$ & $5.3 \cdot 10^{-8}$ & $0/30$ \\
 & $0.5$ & $3.7 \cdot 10^{-6}$ & $2.7 \cdot 10^{-6}$ & $2.0 \cdot 10^{-5}$ & $4.9 \cdot 10^{-8}$ & $4/30$ \\
 & $0.9$ & $4.7 \cdot 10^{-6}$ & $9.5 \cdot 10^{-6}$ & $1.8 \cdot 10^{-5}$ & $9.9 \cdot 10^{-8}$ & $11/30$ \\
\midrule
SGD, tail-averaged, tuned per budget & -- & $2.4 \cdot 10^{-6}$ & $2.4 \cdot 10^{-6}$ & $1.3 \cdot 10^{-5}$ & $1.1 \cdot 10^{-8}$ & -- \\
AdaGrad, tuned per budget & -- & $2.5 \cdot 10^{-5}$ & $\mathbf{1.5 \cdot 10^{-4}}$ & $1.2 \cdot 10^{-4}$ & $1.5 \cdot 10^{-7}$ & -- \\
Adam, tuned per budget & -- & $3.2 \cdot 10^{-4}$ & $\mathbf{4.0 \cdot 10^{-4}}$ & $4.7 \cdot 10^{-5}$ & \new{$1.9 \cdot 10^{-7}$} & -- \\
\bottomrule
\end{tabular}
\caption{Nesterov momentum: mean $f - f^*$, problems and seeds as in Table~\ref{tab:ext_curvature}, quadratic after $10^6$ samples; $\gamma = 1/2$, no parameter tuned. The adaptive scalar $L_k$ and the full $\Lambda_k$ use the rule of Algorithm~\ref{alg:ext_curvature}. Means on the Rosenbrock function exclude the diverged runs. The baselines are repeated from Table~\ref{tab:ext_curvature}; bold as there.}
\label{tab:ext_momentum}
\end{table}

\subsection{Unknown Variance Bound}
\label{subsec:ext_unknown_variance}

\extalg{SP-SGD with a locally adapted variance level}{\label{alg:ext_variance}}{%
\begin{equation*}
\begin{aligned}
    \algrow B_k &\defeq \lceil M_k/\samplesize{k} \rceil \\
    \algrow (G_k, S_k^2) &\defeq \text{mean and empirical variance of } B_k \text{ samples at } X_k \\
    \algrow X_{k+1} &\defeq X_k - \eta G_k \\
    \algrow \samplesize{k+1} &\defeq \frac{\gamma}{1+\gamma}\big( \norm{G_k}^2 + \samplesize{k} \big) \\
    \algrow M_{k+1} &\defeq M_k + (S_k^2 - M_k)^+ - \beta\,(M_k - S_k^2 - z_k s_k)^+
\end{aligned}
\end{equation*}
\vspace{0.5mm}
\noindent where
\vspace{1mm}

\hspace{1em}\begin{tabular}{@{}l@{\quad}l}
    $\eta$, $\gamma$, $X_0$, $\samplesize{0}$ & as in Algorithm~\ref{alg:retrospective_control} \\
    $M_0 > 0$ & initial variance level \\
    $s_k$ & standard error of $S_k^2$, from the fourth moment of the batch \\
    $z_k > 0$ & confidence factor, $z_k = (2\log((k+1)^2/\delta))^{1/2}$ with $\delta = 0.1$ \\
    $\beta \in (0, 1]$ & fraction of the gap removed by a decrease, $\beta = 1/2$
\end{tabular}}

The analysis uses a known bound $\sigma^2$, but the estimate does not have to be an upper bound. By Remark~\ref{rem:misspecified}, batches formed with $\hat\sigma^2 < \sigma^2$ multiply the oracle variance by $\alpha = \sigma^2/\hat\sigma^2$, and the potential still contracts while $\alpha\gamma < 1$ and $\eta < 2(1 - \alpha\gamma)/L$; for $\eta = (1-\gamma)/L$ the condition is $\gamma(2\alpha - 1) < 1$, so with $\gamma = 1/2$ an underestimate by a factor up to $3/2$ is admissible. The plug-in rule $M_{k+1} = S_k^2$, the empirical variance of the previous batch, therefore usually stays within the range that the analysis with a constant $\sigma^2$ admits locally: its relative error decreases as the inverse square root of the batch size, so it is small once the batches grow. It is used for the batch sizes in all other experiments of this appendix, and it follows a variance that changes along the path, which a global bound cannot do (Table~\ref{tab:ext_variance}). Algorithm~\ref{alg:ext_variance} adds a margin for small batches and heavy-tailed noise, where $S_k^2$ can fall below the admissible range: the working level $M_k$, the variance counterpart of $\Lambda_k$ in Algorithm~\ref{alg:ext_curvature}, is raised to $S_k^2$ whenever that exceeds it and lowered only on evidence, by the fraction $\beta$ of the gap to the upper confidence bound. The plug-in rule is the special case that forgets at once, and a level that is only raised never forgets. An analysis would rely on a local variance function $\sigma^2(x)$ that is bounded away from zero and Lipschitz, so that what is measured remains valid within the distance travelled, and on a fourth-moment bound for the concentration of $S_k^2$, which bounds the probability that the factor $\alpha$ of a step leaves the admissible range.

\begin{table}[h]
\centering
\small
\begin{tabular}{llccc}
\toprule
 & tuning & $10^4$ samples & $10^5$ samples & $10^6$ samples \\
\midrule
known global bound & $\sigma^2$ known & $4.5 \cdot 10^{1}$ & $3.7 \cdot 10^{1}$ & $1.3 \cdot 10^{1}$ \\
level only raised & none & $4.4 \cdot 10^{1}$ & $3.5 \cdot 10^{1}$ & $1.6 \cdot 10^{1}$ \\
plug-in, $M_{k+1} = S_k^2$ & none & $1.6 \cdot 10^{1}$ & $1.2 \cdot 10^{-1}$ & $5.5 \cdot 10^{-3}$ \\
Algorithm~\ref{alg:ext_variance} & none & $2.7 \cdot 10^{1}$ & $6.0 \cdot 10^{-1}$ & $7.9 \cdot 10^{-3}$ \\
\bottomrule
\end{tabular}
\caption{Variance level: mean $f - f^*$ on the axis-aligned quadratic of Table~\ref{tab:ext_curvature}, whose oracle variance falls by orders of magnitude along the path, with the scalar step $(1-\gamma)/L$, $30$ seeds. The global bound is the variance at the starting point, the largest on the path; the level that is only raised starts at $1/300$ of it. Rules that cannot forget the variance of the starting region spend most of their samples there.}
\label{tab:ext_variance}
\end{table}

\subsection{Constrained Problems: Exact Penalty with a Certified Update}
\label{subsec:ext_penalty}

For the problem of minimizing $f$ subject to $c(x) \in K$, with $K$ closed and convex, let $\psi(x) \defeq \inf_{y \in K}\norm{c(x) - y}$ and $\Phi_\rho \defeq f + \rho\psi$. Above an unknown threshold of $\rho$, stationary points of $\Phi_\rho$ are KKT points of the problem.

\extalg{SP-SGD for an exact penalty with a certified update}{\label{alg:ext_penalty}}{%
\begin{equation*}
\begin{aligned}
    \algrow G_k &\defeq \oracleG(X_k, \samplesize{k}, \xi_k) + \rho_k v_k \\
    \algrow T_k &\defeq \ind\{\psi(X_k) > 0 \text{ and } \norm{G_k} + R(\samplesize{k}, \delta_k) \le \varepsilon\} \\
    \algrow \rho_{k+1} &\defeq \rho_k + \kappa\, \psi(X_k)\, T_k \\
    \algrow X_{k+1} &\defeq X_k - \alpha_k G_k \\
    \algrow \samplesize{k+1} &\defeq \frac{\gamma}{1+\gamma}\big( \norm{G_k}^2 + \samplesize{k} \big)
\end{aligned}
\end{equation*}
\vspace{0.5mm}
\noindent where
\vspace{1mm}

\hspace{1em}\begin{tabular}{@{}l@{\quad}l}
    $\gamma$, $X_0$, $\samplesize{0}$ & as in Algorithm~\ref{alg:retrospective_control} \\
    $v_k \in \partial\psi(X_k)$ & a subgradient of the violation \\
    $\rho_0 > 0$, $\kappa > 0$ & initial penalty and ascent step \\
    $\varepsilon > 0$, $\delta \in (0, 1)$ & test threshold and confidence level \\
    $R(\samplesize{k}, \delta_k)$ & confidence radius of an answer with tolerance $\samplesize{k}$ \\
    $\delta_k \defeq \delta/((k+1)(k+2))$ & confidence level at step $k$ \\
    $\alpha_k > 0$ & step sizes
\end{tabular}}

Since $\samplesize{k}$ is fixed before sampling, $G_k$ is unbiased and the test in Algorithm~\ref{alg:ext_penalty} is a statement about one oracle answer with a known tolerance. The test can fire only once $R(\samplesize{k}, \delta_k) \le \varepsilon$. Near infeasible points where $\Phi_{\rho_k}$ is nearly stationary, the points at which $\rho$ has to grow, the observed gradients are small and the tolerance decreases by itself; near the kink of $\Phi_\rho$ at feasible points the observed gradients stay large, the tolerance stays large, and the method takes many cheap subgradient steps.

Since $\partial\Phi_\rho/\partial\rho = \psi$, the update of $\rho$ is a step of gradient ascent on $\Phi_\rho(X_k)$ in $\rho$, taken only when the test indicates an infeasible point at which $\Phi_{\rho_k}$ is nearly stationary. The increase is proportional to the violation, so it shrinks as the iterates approach the feasible set. The rule extends to several constraints $c_i(x) \in K_i$, each with its own violation $\psi_i$ and parameter $\rho_i$: when the terms $\rho_i\psi_i$ are combined into one penalty $\Phi(x; \rho_1, \dots, \rho_m)$ by a smooth function, each $\rho_i$ is increased by $\kappa$ times the partial derivative of $\Phi$ in $\rho_i$ at $X_k$ whenever the test fires, so the parameters of the constraints violated most grow fastest. Only the method with one parameter is run here.

\begin{table}[h]
\centering
\small
\begin{tabular}{llcccccc}
\toprule
 & & \multicolumn{3}{c}{polyhedral constraints} & \multicolumn{3}{c}{sphere constraint} \\
 & tuning & $\rho_K/\bar\rho$ & $\psi(X_K)$ & distance & $\rho_K/\bar\rho$ & $\psi(X_K)$ & distance \\
\midrule
certified update & $\kappa$ & $2.23$ & $0.059$ & $0.16$ & $1.01$ & $7.6 \cdot 10^{-3}$ & $0.016$ \\
update whenever infeasible & $\kappa$ & $4.46$ & $0$ & $0.36$ & $1.02$ & $3.1 \cdot 10^{-3}$ & $0.012$ \\
fixed $\rho = \rho_0$ & none & $0.009$ & $42.9$ & $14.4$ & $0.05$ & $0.95$ & $0.96$ \\
fixed $\rho = 10\bar\rho$ & $\bar\rho$ known & $10$ & $0$ & $0.90$ & $10$ & $3.4 \cdot 10^{-3}$ & $0.019$ \\
\bottomrule
\end{tabular}
\caption{Exact penalty with the self-piloted budget: median final penalty relative to the exactness threshold $\bar\rho$, violation and distance to the solution at the last iterate, $20$ seeds, $\gamma = 1/2$, $\delta = 0.1$. Both updates use the ascent step $\kappa = 0.3$, chosen from $\{0.03, 0.1, 0.3, 1, 3\}$ on four seeds not used in the table as the only value for which $\rho$ ended above $\bar\rho$ on both problems ($\kappa = 0.1$ ended at $0.99\bar\rho$ and $0.86\bar\rho$, $\kappa = 1$ at $7.4\bar\rho$ on the polyhedral problem); $\kappa$ multiplies the violation and depends on its scale. Both use the steps $\alpha_k = 1/(L\sqrt{k+1})$, and batch sizes from the known $\sigma^2$ with $\samplesize{0} = \sigma^2$. ``Update whenever infeasible'' adds $\kappa\psi(X_k)$ to $\rho$ at every infeasible step once $R(\samplesize{k}, \delta_k) \le \varepsilon$. In $200$ further runs with $\delta = 0.5$ per problem, no increase happened at a point whose true penalty gradient exceeded $\varepsilon$; the rule ``update whenever infeasible'' produced such increases in $20$ of $20$ runs on each problem. On an $\ell_1$-constrained logistic regression the test did not fire within $3 \cdot 10^7$ samples and $\rho$ stayed below the threshold; with the steps $\alpha_k = 100/(L(k+100))$ it fired once in each run, at a point with violation $\psi \approx 9.5$, so $\rho$ ended at $23$ times the threshold, with distance $0.016$ to the solution at the last iterate.}
\label{tab:ext_penalty}
\end{table}

\new{\subsection{Plug-in Log-Likelihood of Latent Variable Models}
\label{subsec:ext_plugin}

For a model with observations $y$ and latent variables $z$, the log-likelihood $\log p_x(y) = \log \E_{z \sim q_x}[w_x(y, z)]$, with the importance weight $w_x(y, z) \defeq p_x(y, z)/q_x(z \mid y)$, is usually replaced by a surrogate: the evidence lower bound $\E[\log w_x(y, z)]$, or, with a fixed number $n$ of samples~\cite{burda2016importance}, the bound
\begin{equation*}
    \E\Big[\log\Big(\frac{1}{n}\sum_{i \le n} w_x(y, z_i)\Big)\Big].
\end{equation*}
This is the expectation of the plug-in estimate of $\log p_x(y)$, computed stably with the log-sum-exp. If the weights are positive and have finite moments of all orders, its bias is $-\Var[w_x(y, z)]/(2n\,\E[w_x(y, z)]^2) + O(1/n^2)$ as $n \to \infty$~\cite[Corollary~1]{nowozin2018debiasing}. Its gradient is a ratio of sample means, a self-normalised importance-sampling estimate, and under moment conditions of the same kind its bias is also of order $1/n$; without such conditions neither bias need be of order $1/n$. With a fixed $n$, a stochastic gradient method converges to the maximiser of the bound, not to the maximum likelihood estimate.

\extalg{SP-SGD with a plug-in log-likelihood}{\label{alg:ext_plugin}}{%
\begin{equation*}
\begin{aligned}
    \algrow m_k &\defeq \big\lceil \hat c^{\mathrm{out}}_{k-1}/\samplesize{k} \big\rceil, \qquad n_k \defeq \big\lceil \hat c^{\mathrm{in}}_{k-1}/\samplesize{k} \big\rceil \\
    \algrow \ell_k(x) &\defeq -\frac{1}{m_k}\sum_{j \le m_k}\log\Big(\frac{1}{n_k}\sum_{i \le n_k} w_x\big(y_{kj}, z_x(y_{kj}, \zeta_{kji})\big)\Big) \\
    \algrow G_k &\defeq D\ell_k(X_k) \\
    \algrow X_{k+1} &\defeq X_k - \eta G_k \\
    \algrow \samplesize{k+1} &\defeq \frac{\gamma}{1+\gamma}\big( \norm{G_k}^2 + \samplesize{k} \big)
\end{aligned}
\end{equation*}
\vspace{0.5mm}
\noindent where
\vspace{1mm}

\hspace{1em}\begin{tabular}{@{}l@{\quad}l}
    $\eta$, $\gamma$, $X_0$, $\samplesize{0}$ & as in Algorithm~\ref{alg:retrospective_control} \\
    $y_{kj}$, $j \le m_k$ & observations drawn i.i.d.\ from the data \\
    $\zeta_{kji}$, $i \le n_k$ & i.i.d.\ noise, independent of the observations \\
    $z_x(y, \zeta)$ & a sample of $q_x(\cdot \mid y)$ as a differentiable function of $x$ and the noise $\zeta$ \\
    $\hat c^{\mathrm{out}}_k$, $\hat c^{\mathrm{in}}_k$ & variance constants across observations and across latent samples
\end{tabular}}

In Algorithm~\ref{alg:ext_plugin} the number of samples under the logarithm is the batch size of SP-SGD. Both sizes are set from the tolerance: $m_k$ from the variance across observations, as the batch of Remark~\ref{rem:minibatch_realization}, and $n_k$ so that the bias, of order $1/n_k$, decreases with the tolerance; a larger $m_k$ does not reduce the bias. The test below uses all observations of a finite data set at every step, $m_k = N$. SP-SGD converges by making the gradient estimate more accurate as the iterates approach a solution, and the bias of the plug-in estimator decreases with the number of samples in the same way. One mechanism therefore removes both: the number of samples grows as the gradient vanishes, the surrogate approaches the log-likelihood along the run, and in the limit the method maximises the log-likelihood itself. This can make surrogate objectives for maximum likelihood in latent variable models unnecessary, by changing the optimisation algorithm rather than the objective. The test below uses one model with a known likelihood.

In the test, the variance across latent samples is estimated from the estimates $G_k^{(1)}$ and $G_k^{(2)}$ computed from the two halves of the latent samples,
\begin{equation*}
    \hat c^{\mathrm{in}}_k \defeq \frac{n_k}{4}\norm{G_k^{(1)} - G_k^{(2)}}^2,
\end{equation*}
because the self-normalised variance estimate is zero when one weight dominates, as it does for small $n_k$; with that estimate the number of samples stayed at its minimum and the variance of the latent variable collapsed.

The test model is $z \sim \mathcal{N}(\mu, e^{2a})$, $y \mid z \sim \mathcal{N}(z, s^2)$ with $s^2 = 0.1$, the prior as proposal, parameters $x = (\mu, a)$, and $N = 200$ observations from $\mathcal{N}(1, 1)$. The marginal is $\mathcal{N}(\mu, e^{2a} + s^2)$, so the maximum likelihood estimate and the exact loss $f(x) = -(1/N)\sum_j \log p_x(y_j)$ are known. SP-SGD uses $\gamma = 1/2$, $\eta = (1-\gamma)/L$ with $L = 10$ set by hand, of the order of $1/s^2$, and an initial batch of $8$ samples; the comparison uses a fixed $n \in \{2, 4, 16, 64, 256\}$ with the steps $\eta/(1 + k/100)$, all from $X_0 = (3, \log 3)$ with a budget of $2 \cdot 10^8$ latent samples and $10$ seeds.

SP-SGD reached $f - f^* = 1.2 \cdot 10^{-6}$ on average (between $5.1 \cdot 10^{-7}$ and $2.4 \cdot 10^{-6}$), with both parameters within $10^{-3}$ of the maximum likelihood estimate; the number of samples per observation stayed between $2$ and $8$ far from the solution and grew to about $10^5$ (Figure~\ref{fig:ext_plugin}). With a fixed $n$ the final gaps were $0.36$, $1.6 \cdot 10^{-3}$, $1.2 \cdot 10^{-2}$, $1.7 \cdot 10^{-3}$ and $1.2 \cdot 10^{-4}$ for $n = 2, 4, 16, 64, 256$. They agree to two digits with the gaps of the maximisers of the bounds, computed separately by gradient descent on a fixed sample average, so they measure the bias of each bound and not a lack of convergence. The bias is not monotone in $n$: the estimate of $a$ is too small for $n \le 4$ and too large for $n = 16$, so a fixed $n$ cannot be chosen safely in advance.

\begin{figure}[htbp]
    \centering
    \includegraphics[width=\textwidth]{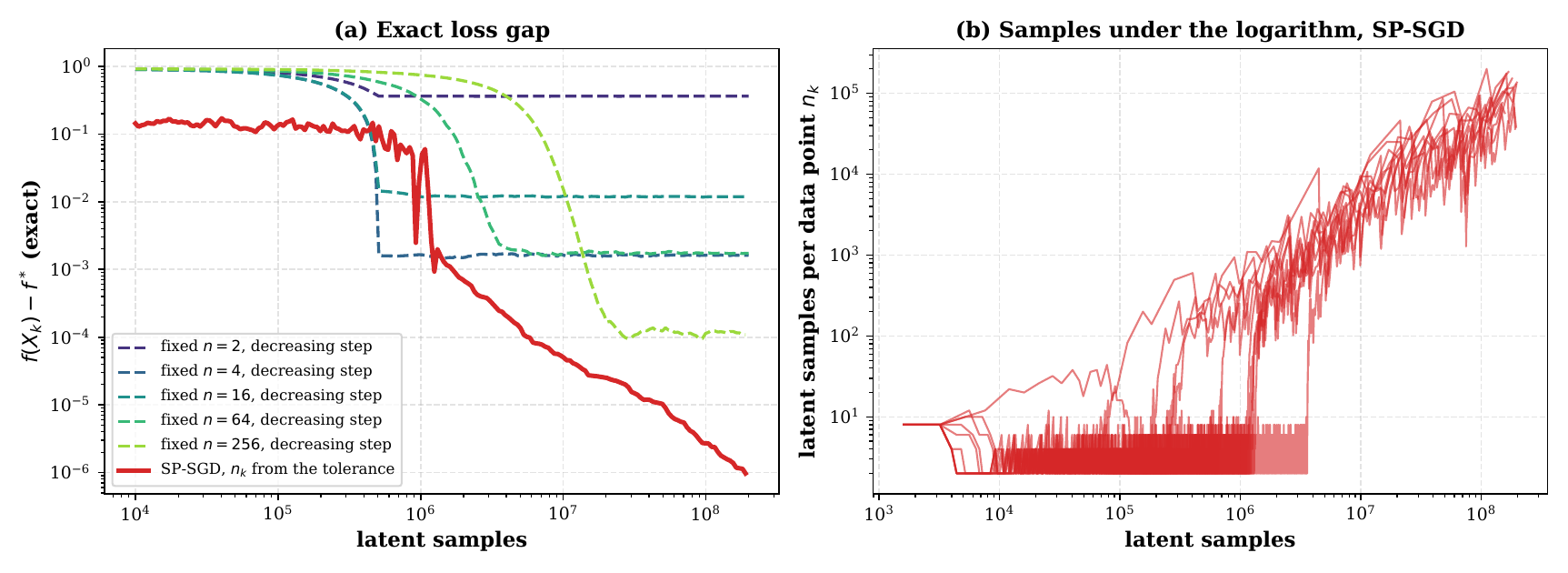}
    \caption{Plug-in log-likelihood, Gaussian latent variable model ($N = 200$, $s^2 = 0.1$, $10$ seeds). \textbf{(a)} Median exact loss gap $f(X_k) - f^*$ against the latent samples drawn, for SP-SGD (Algorithm~\ref{alg:ext_plugin}) and for a fixed number $n$ of samples under the logarithm with decreasing steps. \textbf{(b)} Number of samples per observation $n_k$ of SP-SGD, one line per seed.}
    \label{fig:ext_plugin}
\end{figure}}

\new{\subsection{In-Step Tests with a Floor Set by the Tolerance}
\label{subsec:ext_floor}

An in-step test trades samples for accuracy. A liberal test stops after few samples while the gradient is large, but near a stationary point it passes by chance, which biases the estimate and leaves an error floor (Section~\ref{subsec:selection_bias}); a conservative test leaves a low floor but draws many samples far from the solution. The in-step rules of Figure~\ref{fig:exp_toy_selection_bias_full} share one feature: the standard deviation of their estimate grows with the gradient norm at a slope set by $\theta$ and stays above a floor set by their largest sample size or their error probability. Algorithm~\ref{alg:ext_floor} abstracts this feature as an oracle $\mathcal{O}$ that, at a point $x$ and for a requested floor $a > 0$, returns an estimate $G$ with
\begin{equation}
    \E\big[\norm{G - Df(x)}^2\big] \le a + \theta^2 \norm{Df(x)}^2 .
    \label{eq:ext_floor_oracle}
\end{equation}
The bound is on the mean squared error, since the estimates of in-step rules are biased. With a fixed floor, an in-step rule stalls at an error of the order of the floor. In Algorithm~\ref{alg:ext_floor} the floor requested at step $k$ is a multiple of the tolerance, so it is large while the gradients are large and decreases with them: the oracle may stop early at the start and has to become conservative as the iterates approach a stationary point. Condition~\eqref{eq:ext_floor_oracle} is the property the in-step rules aim at; it is not proved for them, and the analysis of the main text does not cover the algorithm.

\extalg{SP-SGD with an in-step oracle and a floor set by the tolerance}{\label{alg:ext_floor}}{%
\begin{equation*}
\begin{aligned}
    \algrow a_k &\defeq c\, \samplesize{k} \\
    \algrow G_k &\defeq \mathcal{O}(X_k, a_k) \\
    \algrow X_{k+1} &\defeq X_k - \eta G_k \\
    \algrow \samplesize{k+1} &\defeq \frac{\gamma}{1+\gamma}\big( \norm{G_k}^2 + \samplesize{k} \big)
\end{aligned}
\end{equation*}
\vspace{0.5mm}
\noindent where
\vspace{1mm}

\hspace{1em}\begin{tabular}{@{}l@{\quad}l}
    $\eta$, $\gamma$, $X_0$, $\samplesize{0}$ & as in Algorithm~\ref{alg:retrospective_control} \\
    $\mathcal{O}(x, a)$ & an in-step oracle: samples at $x$ until its test passes and returns an \\
     & estimate satisfying~\eqref{eq:ext_floor_oracle} with floor $a$ \\
    $\theta \ge 0$ & slope of the oracle \\
    $c > 0$ & floor factor
\end{tabular}}

The experiments realize $\mathcal{O}$ by a $\chi^2$ test with stages $n_j = m_0 2^j$, $j = 0, 1, 2, \dots$, whose level is set by the requested floor. With $\bar G_{k,n}$ the mean of the first $n$ samples at $X_k$, $S^2_{k-1}$ the empirical variance of the previous batch, $d$ the dimension and $w_j = 6/(\pi^2 (j+1)^2)$, so that $\sum_j w_j = 1$, the test passes at the first stage $j$ with
\begin{equation*}
    \frac{d\, n_j}{S^2_{k-1}} \norm{\bar G_{k,n_j}}^2 \ge \chi^2_{d}(1 - q_{k,j}),
    \qquad
    q_{k,j} \defeq \min\Big(1,\ \frac{w_j\, n_j\, a_k}{S^2_{k-1}}\Big),
\end{equation*}
with $\chi^2_d(p)$ the $p$-quantile of the $\chi^2$ distribution with $d$ degrees of freedom and $\chi^2_d(0) \defeq 0$, and returns $G_k = \bar G_{k, n_j}$. This is the $\chi^2$ test at level $q_{k,j}$ of the hypothesis $Df(X_k) = 0$ for Gaussian samples with covariance $(S^2_{k-1}/d)\,I$~\cite{lehmann2005testing}. Under that model a false pass at stage $j$ has probability at most $q_{k,j}$ and leaves an error of order $S^2_{k-1}/n_j$, so the expected error from false passes is of order
\begin{align*}
    \sum_{j} q_{k,j} \frac{S^2_{k-1}}{n_j}
    &\le \sum_j w_j\, a_k \tag*{(definition of $q_{k,j}$)} \\
    &= a_k, \tag*{($\textstyle\sum_j w_j = 1$)}
\end{align*}
the floor of~\eqref{eq:ext_floor_oracle}; the level also sets the slope, since a pass requires $\norm{\bar G_{k,n_j}}^2$ to exceed the noise level $S^2_{k-1}/n_j$ by the factor $\chi^2_d(1 - q_{k,j})/d$. Samples are not Gaussian, and $S^2_{k-1}$ is measured at the previous point, so for this test~\eqref{eq:ext_floor_oracle} is a heuristic. While $w_0 m_0 a_k \ge S^2_{k-1}$ the level $q_{k,0}$ is $1$, the threshold is zero and the test passes at the initial $m_0$ samples, as SGD with a fixed batch does; as $\samplesize{k} \to 0$ the threshold grows like $2\log(1/\samplesize{k})$. Unlike the norm test~\cite{byrd2012sample}, whose threshold uses the variance of the samples under test and which states no error probability, the threshold is fixed before the samples at $X_k$ are drawn. The estimates are still biased by the test (Section~\ref{subsec:selection_bias}).

Two quadratics with curvatures $(1, 100)$ were used, with scalar $L = 100$, $\gamma = 1/2$, $\eta = (1-\gamma)/L$, $m_0 = 2$, at most $10^6$ samples per step, a budget of $10^7$ samples and $10$ seeds. On the first, the noise is additive Gaussian with per-sample variance $200$ and $X_0 = (100, 30)$, so the variance does not change during the run; the second is the axis-aligned quadratic of Table~\ref{tab:ext_curvature} with $X_0 = (10, 3)$, where the per-sample variance decreases from $1.9 \cdot 10^5$ at $X_0$ to $101$ at the minimum. All methods start from $S^2_0$, the variance at $X_0$, and $\samplesize{0} = S^2_0/m_0$. The comparison uses SP-SGD with the variance of the previous batch, $B_k = \lceil S^2_{k-1}/\samplesize{k} \rceil$ (Section~\ref{subsec:ext_unknown_variance}), and the norm test with fixed $\theta \in \{1, 0.5\}$: \new{the condition (3.9) of~\cite{byrd2012sample}, under which their convergence is proved, enforced at $X_k$ by testing it} at the same stages.

With $c = 10$ the test was liberal at the start, $f - f^* = 5.8 \cdot 10^{-2}$ and $3.5 \cdot 10^{-2}$ after $10^4$ samples against $1.5$ and $18$ for SP-SGD, and it showed no floor: after $10^7$ samples it reached $1.6 \cdot 10^{-3}$ on the first problem, against $1.4 \cdot 10^{-3}$ for SP-SGD, and $1.3 \cdot 10^{-4}$ on the second, against $5.1 \cdot 10^{-4}$ (Table~\ref{tab:ext_floor}). The norm test with $\theta = 1$ is similarly fast at the start but stays at about $4 \cdot 10^{-2}$ on the first problem. With $c = 1$ the test became conservative after a few steps and ended $3.6$ and $1.8$ times above SP-SGD. The budget factor cannot be large. A run that passes at the initial samples keeps $\norm{G_k}^2$ at the noise level of $m_0$ samples, so the tolerance stops decreasing and the threshold stays at zero. With $c = 30$ some runs entered this state (largest final value $7.8 \cdot 10^{-2}$ on the first problem), and with $c = 100$ the test passed at the initial two samples throughout a single run. A confidence sequence~\cite{howard2021time} used in place of the $\chi^2$ test, with the error probability set in the same way or fixed between $0.3$ and $0.9$, was not liberal at the start, since its radius holds for all sample sizes at once, and ended $40$ to $170$ times above SP-SGD.

\begin{table}[h]
\centering
\small
\setlength{\tabcolsep}{3.5pt}
\begin{tabular}{llcccccc}
\toprule
 & & \multicolumn{3}{c}{constant variance} & \multicolumn{3}{c}{decreasing variance} \\
 & & $10^4$ & $10^6$ & $10^7$ & $10^4$ & $10^6$ & $10^7$ \\
\midrule
SP-SGD & -- & $1.5$ & $1.7 \cdot 10^{-2}$ & $1.4 \cdot 10^{-3}$ & $18$ & $6.3 \cdot 10^{-3}$ & $5.1 \cdot 10^{-4}$ \\
\midrule
norm test & $\theta = 1$ & $1.0 \cdot 10^{-1}$ & $4.1 \cdot 10^{-2}$ & $3.9 \cdot 10^{-2}$ & $1.0 \cdot 10^{-1}$ & $6.3 \cdot 10^{-2}$ & $2.3 \cdot 10^{-4}$ \\
 & $\theta = 0.5$ & $2.9$ & $6.0 \cdot 10^{-2}$ & $1.0 \cdot 10^{-3}$ & $2.7 \cdot 10^{2}$ & $7.3 \cdot 10^{-3}$ & $1.2 \cdot 10^{-4}$ \\
\midrule
$\chi^2$ test & $c = 1$ & $2.3$ & $5.2 \cdot 10^{-2}$ & $5.1 \cdot 10^{-3}$ & $31$ & $1.3 \cdot 10^{-2}$ & $9.0 \cdot 10^{-4}$ \\
 & $c = 3$ & $9.1 \cdot 10^{-1}$ & $3.3 \cdot 10^{-2}$ & $3.2 \cdot 10^{-3}$ & $8.2$ & $1.3 \cdot 10^{-2}$ & $3.6 \cdot 10^{-4}$ \\
 & $c = 10$ & $5.8 \cdot 10^{-2}$ & $1.3 \cdot 10^{-2}$ & $1.6 \cdot 10^{-3}$ & $3.5 \cdot 10^{-2}$ & $9.4 \cdot 10^{-3}$ & $1.3 \cdot 10^{-4}$ \\
 & $c = 30$ & $1.1 \cdot 10^{-1}$ & $5.9 \cdot 10^{-3}$ & $3.8 \cdot 10^{-4}$ & $2.6 \cdot 10^{-2}$ & $4.3 \cdot 10^{-2}$ & $1.6 \cdot 10^{-4}$ \\
\bottomrule
\end{tabular}
\caption{Algorithm~\ref{alg:ext_floor} with the $\chi^2$ test and the floor $c\,\samplesize{k}$, SP-SGD with the variance of the previous batch, and the norm test with fixed $\theta$: median $f - f^*$ over $10$ seeds after $10^4$, $10^6$ and $10^7$ samples. Curvatures $(1, 100)$, scalar $L = 100$, $\gamma = 1/2$, $m_0 = 2$. Constant variance: additive Gaussian noise with per-sample variance $200$, $X_0 = (100, 30)$; decreasing variance: the quadratic of Table~\ref{tab:ext_curvature}, per-sample variance from $1.9 \cdot 10^5$ at $X_0 = (10, 3)$ to $101$ at the minimum.}
\label{tab:ext_floor}
\end{table}}

\clearpage
\section{Comprehensive Notation and Glossary}
\label{sec:appendix_notation}

{\small
\subsection{Typographical Conventions}
The following conventions are used throughout. Symbols that are local to one appendix section, such as the penalty parameter $\rho_k$ and its ascent step $\kappa$ in Appendix~\ref{subsec:ext_penalty} or the curvature model $\Lambda_k$ in Appendix~\ref{subsec:ext_curvature}, are defined where they are used and do not carry the meanings listed below.
\begin{itemize}
    \setlength{\itemsep}{0pt}\setlength{\parskip}{0pt}\setlength{\parsep}{0pt}
    \item \textbf{Random Variables \& Stochastic Processes:} Denoted by uppercase Latin letters (e.g., iterates $X_k$, stochastic gradient evaluations $G_k = \oracleG(X_k, \samplesize{k}, \xi_k)$, estimation errors $E_k$, and stopping times $T(\varepsilon)$, $N$).
    \item \textbf{Problem Constants:} Lipschitz smoothness $L$, \PL{} constant $\mu$, condition number $\kappa \defeq L/\mu$, and, for the mini-batch realization, the per-sample variance bound $\sigma^2$.
    \item \textbf{Deterministic Scalars, Parameters, and Realizations:} Denoted by lowercase Latin or Greek letters (e.g., spatial points $x \in \R^d$, step size $\eta$, feedback parameter $\gamma \in (0, 1)$, tolerance $\samplesize{k} \in (0, \infty)$ with precision $1/\samplesize{k}$, and target accuracy $\varepsilon$). The tolerance $\samplesize{k}$ is random, $\filt{k}$-measurable, but is written in lowercase, as is the penalty parameter $\rho_k$ of Appendix~\ref{subsec:ext_penalty}.
\end{itemize}

\subsection{Spaces, Filtrations, and Probability}
\begin{itemize}
    \setlength{\itemsep}{0pt}\setlength{\parskip}{0pt}\setlength{\parsep}{0pt}
    \item $\R^d$: $d$-dimensional Euclidean space equipped with standard inner product $\inner{\cdot}{\cdot}$ and Euclidean norm $\norm{x} \defeq \sqrt{\inner{x}{x}}$.
    \item $(\Omega, \Sigma, \Prob)$: The underlying probability space.
    \item $(\Xi, \mathcal{B})$: Measurable space representing the domain of random data samples.
    \item $\xi : \N \times \Omega \to \Xi$: Sequence of independent and identically distributed (i.i.d.) random variables taking values in $(\Xi, \mathcal{B})$ with $\xi_k \perp \filt{k}$.
    \item $[k] \defeq \{0, \dots, k-1\}$: Discrete index segment for $k \in \N$, with $[0] \defeq \emptyset$.
    \item $\filt{k} \defeq \sigma(\xi_0, \dots, \xi_{k-1})$, with $\filt{0}$ trivial: Natural filtration of the run.
    \item $\E[\,\cdot \mid \filt{k}]$: Conditional expectation operator with respect to the historical filtration $\filt{k}$.
    \item $\mathrm{Cov}(\cdot, \cdot)$: Covariance between random variables.
    \item $\Prob_\mu$, $\E_\mu$, $\mathrm{Cov}_\mu$: Probability, expectation and covariance when the samples have expected value $\mu$ (Proposition~\ref{prop:covariance_bias_identity}); $Y_i$ are the samples, $N$ the stopping time and $G_N$ the sample mean at stopping.
\end{itemize}

\subsection{Objective Function and Smoothness Constants}
\begin{itemize}
    \setlength{\itemsep}{0pt}\setlength{\parskip}{0pt}\setlength{\parsep}{0pt}
    \item $f : \R^d \to \R$: Objective function, continuously differentiable with $L$-Lipschitz continuous gradient ($L$-smooth).
    \item $f^* \defeq \inf_{x \in \R^d} f(x) > -\infty$: Infimal objective value over $\R^d$.
    \item $Df(x) \in \R^d$: Euclidean gradient of $f$ evaluated at $x \in \R^d$.
    \item $\mu > 0$: \PL{} (PL) constant.
    \item $\kappa \defeq L/\mu \ge 1$: Condition number of the $L$-smooth objective under the \PL{} condition.
\end{itemize}

\subsection{Oracle, Noise, and Self-Piloted Precision Allocation}
\begin{itemize}
    \setlength{\itemsep}{0pt}\setlength{\parskip}{0pt}\setlength{\parsep}{0pt}
    \item $\oracleG : \R^d \times (0, \infty) \times \Xi \to \R^d$: Controlled stochastic gradient oracle satisfying Definition~\ref{def:controlled_oracle}.
    \item $E_k \defeq G_k - Df(X_k)$: Oracle estimation error vector at iteration $k$, satisfying $\E[E_k \mid \filt{k}] = 0$ and $\E[\norm{E_k}^2 \mid \filt{k}] \le \samplesize{k}$.
    \item $\tau$, $1/\tau$: Tolerance of an oracle call and its precision; $c(\tau)$: cost characteristic, the cost of a call with tolerance $\tau$; $\bar c(\tau) \defeq \inf\{n\,c(t) \mid n \ge 1,\ t/n \le \tau\}$: the cost characteristic realized by averaging repeated calls (Section~\ref{subsec:precision_cost}); $\bar\tau$: a reference tolerance; $I(x)$: Fisher information per observation, and $\Gamma$ the covariance of Gaussian observations, in the Cram\'er--Rao bound of the same section.
    \item $B_k \defeq \lceil \sigma^2 / \samplesize{k} \rceil$: Mini-batch size at iteration $k$ in the mini-batch realization of the oracle (Remark~\ref{rem:minibatch_realization}).
    \item $\hat\sigma^2$, $\alpha \defeq \sigma^2/\hat\sigma^2$: Estimate of the variance bound used to form batches, and the resulting factor on the oracle variance (Remark~\ref{rem:misspecified}).
    \item $\samplesize{k+1} \defeq (\gamma/(1+\gamma)) \left( \norm{G_k}^2 + \samplesize{k} \right)$: Self-piloted tolerance update with feedback parameter $\gamma \in (0, 1)$ (Algorithm~\ref{alg:retrospective_control}).
    \item $V_k \defeq f(X_k) - f^* + w \samplesize{k}$: tolerance-augmented Lyapunov function (Section~\ref{subsec:potential}): suboptimality plus weighted tolerance; $U_k$ denotes the Lyapunov function of the deterministic method.
    \item $w(\eta)$: Potential weight as a function of the step size, chosen in the proof of Theorem~\ref{thm:composite_descent} so that the tolerance terms cancel and in the proof of Theorem~\ref{thm:pl_convergence} as the root of a quadratic equation that balances the contraction of both parts of the potential.
\end{itemize}

\subsection{Algorithmic Control Variables and Stopping Rules}
\begin{itemize}
    \setlength{\itemsep}{0pt}\setlength{\parskip}{0pt}\setlength{\parsep}{0pt}
    \item $X_k \in \R^d$: Iterate at iteration $k$, $\filt{k}$-measurable ($X_{k+1} \defeq X_k - \eta G_k$).
    \item $\optstep \defeq (1 - \gamma)/L$: $\mu$-agnostic step size.
    \item $\optstep(\mu)$: Exact known-$\mu$ optimal step size (Equation~\eqref{eq:pl_optimal_eta}).
    \item $\rho < 1$: Linear contraction factor under the \PL{} inequality (Theorem~\ref{thm:pl_convergence}).
    \item $K$: Number of updates (ergodic bound) or the first update reaching a prescribed accuracy (Corollaries~\ref{cor:updates_smooth} and~\ref{cor:updates_pl}).
    \item $\varepsilon > 0$: Target accuracy of the stopping rules (Section~\ref{sec:adaptive_stopping}).
    \item $T(\varepsilon) \defeq \inf\{k \in \N \mid \samplesize{k+1} \le \varepsilon\}$, $\bar T(\varepsilon) \defeq \inf\{k \in \N \mid \samplesize{k+1} \le \varepsilon/(k+1)^2\}$: stopping rules with constant and decreasing threshold~\eqref{eq:stopping_time_def}; under the \PL{} condition both stop almost surely (Corollary~\ref{prop:termination}) and bound the expected accuracy at stopping (Theorem~\ref{thm:adaptive_stopping}).
    \item $S \defeq \inf\{k \in \N \mid \samplesize{k+1} \le \varepsilon_k\}$: Threshold rule with positive deterministic thresholds $\varepsilon_k$ (Lemma~\ref{lem:threshold_certificate}); $T(\varepsilon)$ and $\bar T(\varepsilon)$ are the cases $\varepsilon_k = \varepsilon$ and $\varepsilon_k = \varepsilon/(k+1)^2$.
    \item $\mathcal{A}_k \defeq \{S \ge k\} \cap \{\samplesize{k} \le ((1+\gamma)/\gamma)\varepsilon_k\}$: $\filt{k}$-measurable event containing the terminal event $\{S = k\}$ of a threshold rule (proof of Lemma~\ref{lem:threshold_certificate}).
    \item $\ind\{\cdot\}$: Indicator function, styled without a subscript, e.g.\ $\ind\{T(\varepsilon)=k\}$.
    \item $m_\theta$, $e_\theta(x) \defeq m_\theta(x) - \inf m_\theta$, $\theta_0$: Family of subproblems, its value gap and the parameter whose subproblem is minimized at the starting point (Appendix~\ref{subsec:subroutine_appendix}).
\end{itemize}
}

\end{document}